\documentclass[11pt,a4paper,reqno]{amsart}
\usepackage{amsmath,amsfonts,amssymb,amsthm,mathrsfs,mathtools}
\usepackage{microtype,enumitem,comment}
\usepackage[dvipsnames]{xcolor}
\usepackage{tabularray}   
\UseTblrLibrary{booktabs} 
\usepackage{tikz}  
\usetikzlibrary{arrows.meta,positioning,calc}
\usepackage[pagebackref=true,colorlinks=true,unicode=true,bookmarksnumbered=true]{hyperref}
\hypersetup{linkcolor=blue,citecolor=blue,urlcolor=blue,filecolor=blue,linktoc=all,bookmarksopen=true,
pdfborder={0 0 0},
pdftitle={Mixed-norm estimates for directional operators and rough singular integrals with variable kernels}}
\renewcommand*{\backref}[1]{}

\renewcommand*{\backrefalt}[4]{\ifnum#1>0\relax\space{\footnotesize#2}\fi}
\numberwithin{equation}{section}
\makeatletter

\renewcommand{\thmhead@plain}[3]{%
\thmname{#1}\thmnumber{\@ifnotempty{#1}{ }\@upn{#2}}%
\thmnote{ {\the\thm@notefont#3}}}
\let\thmhead\thmhead@plain
\makeatother
\theoremstyle{plain}
\newtheorem{theorem}{Theorem}[section]
\newtheorem{lemma}[theorem]{Lemma}
\newtheorem{proposition}[theorem]{Proposition}
\newtheorem{corollary}[theorem]{Corollary}

\newtheorem{conjecture}{Conjecture}
\newtheorem{alphatheorem}{Theorem}

\newtheorem{remark}[theorem]{Remark}
\theoremstyle{definition}

\newcommand{\R}{\mathbb R}
\newcommand{\Sph}{\mathbb S^{n-1}}
\newcommand{\dd}{\mathrm d}

\newcommand{\arxiv}[1]{\href{https://arxiv.org/abs/#1}{arXiv:\nolinkurl{#1}}}
\DeclareRobustCommand{\Thmref}[1]{\mbox{\hyperref[#1]{Theorem~\ref*{#1}}}}
\DeclareRobustCommand{\Probref}[1]{\mbox{\hyperref[#1]{Problem~\ref*{#1}}}}
\DeclareRobustCommand{\Lemref}[1]{\mbox{\hyperref[#1]{Lemma~\ref*{#1}}}}
\DeclareRobustCommand{\Propref}[1]{\mbox{\hyperref[#1]{Proposition~\ref*{#1}}}}
\DeclareRobustCommand{\Corref}[1]{\mbox{\hyperref[#1]{Corollary~\ref*{#1}}}}
\DeclareRobustCommand{\Remref}[1]{\mbox{\hyperref[#1]{Remark~\ref*{#1}}}}
\DeclareRobustCommand{\Secref}[1]{\mbox{\hyperref[#1]{Section~\ref*{#1}}}}
\renewcommand*{\eqref}[1]{\mbox{\hyperref[#1]{(\ref*{#1})}}}
\renewcommand{\qedsymbol}{\ensuremath{\square}}
\DeclareRobustCommand{\pubcite}[2]{\mbox{\cite[#1]{#2}}}

\newcommand{\ind}{\mathbf1}
\newcommand{\esssup}{\operatorname*{ess\,sup}}
\newcommand{\E}{\mathcal E}

\newcommand{\mx}[3]{\|#1\|_{#2,#3}}
\newcommand{\CC}{\mathbb C}
\newcommand{\dist}{\operatorname{dist}}
\newcommand{\HH}{\mathcal H}

\newcommand{\supp}{\operatorname{supp}}
\newcommand{\D}{\mathcal D}
\newcommand{\W}{\mathcal W}
\newcommand{\M}{\mathcal M}
\newcommand{\B}{\mathcal B}
\newcommand{\G}{\mathcal G}

\newcommand{\A}{\mathcal A}
\newcommand{\Nn}{\mathcal N}

\newcommand{\Ck}{\mathbb C_k}
\newcommand{\Torus}{\mathbb T_{100}^n}
\newcommand{\Rea}{\operatorname{Re}}
\newcommand{\tr}{\operatorname{tr}}
\newcommand{\fib}{\mathrm{fib}}
\newcommand{\Om}{\Omega}
\newcommand{\U}{\mathcal U}
\newcommand{\Hess}{\mathcal H}
\newcommand{\wt}{\widetilde}
\newcommand{\ZZ}{\mathbb Z}
\newcommand{\F}{\mathcal F}

\newcommand{\op}{\mathrm{op}}
\newcommand{\Ci}{\mathbb C_i}
\newcommand{\divv}{\operatorname{div}}
\newcommand{\Imk}{\operatorname{Im}_k}

\newcommand{\cC}{\mathcal C}
\newcommand{\cP}{\mathcal P}
\newcommand{\cE}{\mathcal E}

\newcommand{\cK}{\mathcal K}

\allowdisplaybreaks[2]

\title[Rough singular integrals with variable kernels]{\bfseries Mixed-norm estimates for directional operators and rough singular integrals with variable kernels}
\author[Y. Chen]{Yanping Chen}
\address{Department of Mathematics\\
Northeastern University\\
Shenyang 110004, China}
\email{yanpingch@126.com}
\author[P. Lu]{Pengfei Lu}
\address{Department of Mathematics\\
Northeastern University\\
Shenyang 110004, China}
\email{pflumath@gmail.com}
\thanks{Corresponding author: Yanping Chen, Email: yanpingch@126.com}

\date{}

\AtBeginDocument{\begingroup\sbox0{\small$x$}\endgroup}
\makeatletter
\let\rsp@uncoloredtagform\tagform@
\renewcommand{\tagform@}[1]{{\normalcolor\rsp@uncoloredtagform{#1}}}
\newcommand{\attachQEDtoEquationTag}{%
\let\rsp@original@tagform\tagform@
\def\tagform@##1{\hbox{\rsp@original@tagform{##1}\quad\qedsymbol}}%
}
\makeatother
\begin{document}
\pagenumbering{arabic}

\begin{abstract}
This paper proves the conjecture of Christ, Duoandikoetxea, and Rubio de Francia on singular integrals with rough variable kernels. Let $n \ge 2$, and let $\Omega$ be a jointly measurable complex-valued function on $\mathbb{R}^n \times \mathbb{S}^{n-1}$ with zero spherical mean for almost every $x$. For $1 < p < \infty$ and
$\max \{ {(n-1)p'}/{n}, 1 \} < r \le \infty,$
we prove
\begin{align*}
\|T_\Omega f\|_p + \|T_\Omega^* f\|_p \le C_{n,p,r} \operatorname*{ess\,sup}_{x \in \mathbb{R}^n} \|\Omega(x, \cdot)\|_{L^r(\mathbb{S}^{n-1})} \|f\|_p,
\end{align*}
where $p'$ is the conjugate exponent of $p$. The above range of $r$ is optimal for both estimates to hold simultaneously. For any $f \in L^p(\mathbb{R}^n)$, the principal value exists almost everywhere, and the truncated integrals converge in $L^p$ to this principal value. We prove a critical Nikodym estimate, and prove that the directional maximal function, the directional Hilbert transform, and its maximal truncation are bounded operators from $L^p(\mathbb{R}^n)$ to $L^p(\mathbb{R}^n, L^q(\mathbb{S}^{n-1}))$ if and only if
$1 \le q < \infty, 1 + {(n-1)}/{q} > {n}/{p}$.
\end{abstract}
\maketitle

\section{Introduction}\label{sec:introduction}

\subsection{Background}\label{ssec:background}~~

Let $n \ge 2$ and $1 < r \le \infty$. For a measurable kernel function $\Omega\colon\R^n \times \Sph \to \CC$, denote
\begin{align}\label{eqdf:kernel_norm}
\mx{\Omega}{\infty}{r} \coloneqq \operatorname*{ess\,sup}_{x \in \R^n} \|\Omega(x,\cdot)\|_{L^r(\Sph)}.
\end{align}
Assume that $\mx{\Omega}{\infty}{r} < \infty$ and for almost every $x \in \R^n$,
\begin{align}\label{eq:kernel_conditions}
\int_{\Sph} \Omega(x,\theta)\,\dd\sigma(\theta) = 0,
\end{align}
where $\sigma$ denotes the surface measure on the unit sphere $\Sph$.
For $\varepsilon > 0$, define the truncated operator
\begin{align}\label{eqdf:truncated_operator}
T_{\Omega,\varepsilon}f(x) \coloneqq \int_{|y|>\varepsilon} \frac{\Omega(x,y/|y|)}{|y|^n}f(x-y)\,\dd y.
\end{align}
When the corresponding limit exists, define the principal value $T_\Omega f(x)$. The principal value and maximal truncation are denoted, respectively, by
\begin{align*}
T_\Omega f(x) \coloneqq \lim_{\varepsilon \to 0^+} T_{\Omega,\varepsilon}f(x), \qquad T_\Omega^*f(x) \coloneqq \sup_{\varepsilon > 0} |T_{\Omega,\varepsilon}f(x)|.
\end{align*}
By \eqref{eq:kernel_conditions}, if $f \in C_c^\infty(\R^n)$, then the principal value $T_\Omega f$ exists almost everywhere. Given $1 < p < \infty$, under what condition on $r$ can this conclusion be extended to all $f \in L^p(\R^n)$, and can one ensure that both $T_\Omega$ and $T_\Omega^*$ are bounded on $L^p(\R^n)$?


In 1986, Christ, Duoandikoetxea and Rubio de Francia~\cite{CDR} posed the following conjecture, where $p'\coloneqq p/(p-1)$.
\begin{conjecture}[\pubcite{p.~200}{CDR}]
Let $1<p<\infty$ and $\max\{1,(n-1)p'/n\}<r\le\infty$.
Suppose that $\Omega$ satisfies \eqref{eq:kernel_conditions} and  $\mx{\Omega}{\infty}{r}<\infty$.
Then for every $f\in L^p(\R^n)$, the principal value $T_\Omega f$ exists almost everywhere and
\begin{align*}
\|T_\Omega f\|_{L^p(\R^n)}+\|T_\Omega^*f\|_{L^p(\R^n)}\le C_{n,p,r}\mx{\Omega}{\infty}{r}\|f\|_{L^p(\R^n)}.
\end{align*}
\end{conjecture}


The $L^2$ boundedness problem for singular integrals with variable kernels was first raised by Mikhlin~\cite{Mihlin1948,Mihlin1953}. When $p = 2$, the exponent condition in \hyperlink{conjecture.1}{Conjecture~1} reduces to $r > 2(n - 1)/n$. In 1955, Calder\'on and Zygmund~\pubcite{Theorems~2 and~3}{CZ1955} proved that, under this condition, the truncated integrals converge in $L^2$ and the limiting operator is bounded on $L^2$. They also proved the optimality of this condition.
In 1980, Aguilera and Harboure~\pubcite{Theorem~1.2}{AguileraHarboure} proved that the maximal truncation operator is bounded on $L^2$ when $r > 4(n - 1)/(2n - 1)$. 
In 1985, Cowling and Mauceri~\pubcite{Theorem~4.1}{CowlingMauceri} extended this estimate to $r > 2(n - 1)/n$ and proved the almost everywhere convergence of the truncated integrals. Thus, all conclusions of \hyperlink{conjecture.1}{Conjecture~1} for $p = 2$ have now been established.

The same exponent condition also appears in $L^2$ estimates for other rough variable-kernel operators. Ding, Lin, and Shao~\cite{DingLinShao} proved the boundedness of Marcinkiewicz integral operators. For $b \in \mathrm{BMO}(\R^n)$, Chen and Ding~\cite{ChenDing}, and Chen, Ding, and Li~\cite{ChenDingLi} proved the boundedness of higher-order commutators of $T_\Omega$ and of their maximal truncation operators, respectively. For Calder\'on-type commutators under additional vanishing conditions, as well as jump and variation inequalities for averaging operators, see \cite{ChenNiuWang,ChenWang2018} and~\cite{GongChenTao}, respectively.


For $L^p$ estimates of singular integrals with variable kernels, Calder\'on and Zygmund
~\cite{CZ1978} proved that when $1 < p \le 2$ and $r > (n - 1)p'/n$, the principal value operator satisfies the $L^p$ estimate on $C_c^\infty(\R^n)$. In 1986, Christ, Duoandikoetxea, and Rubio de Francia~\cite{CDR} used the rotation method and mixed-norm estimates for directional operators to prove the $L^p$ boundedness of the principal value operator and the maximal truncation operator. When $n \ge 4$, they further extended these two estimates to the case $2 < p \le (n + 1)/2$. We restate their results below using the notation of this paper.
\begin{alphatheorem}[\pubcite{Corollary~4.2}{CDR}]\label{thm:previous_range}
Let $\Omega$ satisfy \eqref{eq:kernel_conditions}, and let $\mx{\Omega}{\infty}{r} < \infty$. If $1 < p \le \max\{2, (n+1)/2\}$ and $r > (n-1)p'/n$, then for any $f \in L^p(\R^n)$, the principal value $T_\Omega f$ exists almost everywhere, and both $T_\Omega$ and $T_\Omega^*$ are bounded on $L^p(\R^n)$.
\end{alphatheorem}

When $n=2$,
\Thmref{thm:previous_range} combined with interpolation yields all the conclusions of \hyperlink{conjecture.1}{Conjecture~1}. When $n \ge 3$, \Thmref{thm:previous_range} already resolves the case $1 < p \le (n+1)/2$. For $p > (n+1)/2$, interpolating \Thmref{thm:previous_range} with the estimate for $r > p'$ shows that the above conclusion holds for $r > 2p/(2p-1)$; see \pubcite{p.~200}{CDR} and \pubcite{Corollary~12}{Duo1991}. Therefore, the range not yet covered by this interpolation method in \hyperlink{conjecture.1}{Conjecture~1} is $\max\{1, (n-1)p'/n\} < r \le 2p/(2p-1)$.
In particular, when $p = n \ge 3$, it remains to prove that the above conclusion holds for $1 < r \le 2n/(2n-1)$. 


To fill in the above exponent range, we examine mixed-norm estimates for the three directional operators. For $\theta \in \Sph$, define the directional maximal operator
\begin{align*}
M_\theta f(x) \coloneqq \sup_{a>0}\frac{1}{2a}\int_{-a}^a |f(x-t\theta)|\,\dd t.
\end{align*}
For $\varepsilon > 0$, define the truncated directional Hilbert transform
\begin{align*}
H_{\theta,\varepsilon}f(x) \coloneqq \frac{1}{\pi}\int_{|t|>\varepsilon} f(x-t\theta)\frac{\dd t}{t}.
\end{align*}
When the limit exists, denote by $H_\theta f(x)$ the principal value of the directional Hilbert transform, and denote by $H_\theta^*f(x)$ its maximal truncation, namely
\begin{align*}
H_\theta f(x) \coloneqq \lim_{\varepsilon\to0^+} H_{\theta,\varepsilon}f(x), \qquad
H_\theta^*f(x) \coloneqq \sup_{\varepsilon>0}|H_{\theta,\varepsilon}f(x)|.
\end{align*}
For odd kernels, the Calder\'on--Zygmund rotation method~\cite{CZ} reduces the $L^p$ estimate for $T_\Omega^*$ to mixed-norm estimates for $H_\theta^*$. For even kernels, Riesz transforms are further used to reduce the problem to the odd-kernel case, and $M_\theta$ is used to control the remainder terms arising from truncation. See \pubcite{pp.~305--306}{CZ} and \pubcite{pp.~198--200}{CDR}.
Here take $q = r'$, first taking the $L^q$ norm in the directional variable $\theta$, and then the $L^p$ norm in the spatial variable $x$. For a measurable function $f$ defined on $\R^n \times \Sph$, denote
\begin{align*}
\mx{f}{p}{q} \coloneqq \big\|\|f(x,\cdot)\|_{L^q(\Sph)}\big\|_{L^p(\R^n)}.
\end{align*}
Christ, Duoandikoetxea, and Rubio de Francia~\cite{CDR} proposed the following conjecture for mixed-norm estimates of these three directional operators.

\begin{conjecture}[\pubcite{p.~190}{CDR}]\label{conj:directional}
Let $1 < p < \infty$, $1 \le q < \infty$, and $1 + (n - 1)/q > n/p$. Then for any $f \in L^p(\R^n)$ and each $S_\theta \in \{M_\theta, H_\theta, H_\theta^*\}$, we have
\begin{align*}
\mx{S_\theta f}{p}{q} \le C_{n,p,q}\|f\|_{L^p(\R^n)}.
\end{align*}
\end{conjecture}

When $q = r'$, the identity $1 + (n - 1)/q - n/p = n/p' - (n - 1)/r$ shows that the exponent ranges in \hyperlink{conjecture.1}{Conjecture~1} and \hyperref[conj:directional]{Conjecture~\ref*{conj:directional}} correspond exactly. In particular, when $n = p = 3$, the range $1 < r \le 6/5$ not yet covered by the preceding interpolation method corresponds to $6 \le q < \infty$.
This paper proves these two conjectures, and uses the rotation method and Riesz transforms to deduce \hyperlink{conjecture.1}{Conjecture~1} from \hyperref[conj:directional]{Conjecture~\ref*{conj:directional}}.

Following Fefferman's~\cite{Fefferman} study of the case $q = 2$, Christ, Duoandikoetxea, and Rubio de Francia~\pubcite{Theorem~1}{CDR}, using estimates for the $X$-ray transform~\cite{Christ1984,Drury}, proved that \hyperref[conj:directional]{Conjecture~\ref*{conj:directional}} holds for all three directional operators when $n \ge 3$ and $1 < p \le (n + 1)/2$. The two-dimensional case can be completely resolved by interpolation.
For radial functions, Duoandikoetxea~\pubcite{Theorem~5.3}{Duo} proved that \hyperref[conj:directional]{Conjecture~\ref*{conj:directional}} holds for $M_\theta$ and $H_\theta$. For related results on radial functions, see also \cite{DuoNaiboOruetxebarria,DuoVargas}. These methods are also used to study variable-kernel Littlewood--Paley operators and maximal averaging operators~\cite{ChenDingFan,ChenDingLi}. For further studies on directional maximal operators, non-isotropic dilations, and radial variable substitutions, see \cite{Luor,Bez,XueYabuta}.
For general functions, when $n \ge 3$ and $p > (n + 1)/2$, the range obtained by interpolation from the above results is $q < 2p$~\cite{CDR,Duo}. Therefore, what remains to be resolved in \hyperref[conj:directional]{Conjecture~\ref*{conj:directional}} is the case $q \ge 2p$ and $1 + (n - 1)/q > n/p$.

When $p=n\ge 3$, the preceding interpolation yields only $q<2n$~\cite{CDR,Duo}. If the supremum is taken over all directions, then the operator $f\mapsto\sup_\theta M_\theta f$ is unbounded on $L^n$. Therefore, the range remaining to be resolved in \hyperref[conj:directional]{Conjecture~\ref*{conj:directional}} in this case is $2n\le q<\infty$.
Christ, Duoandikoetxea, and Rubio de Francia~\pubcite{Corollary~3.5}{CDR} used mixed-norm estimates for directional maximal operators to control maximal averages over star-shaped sets with bounded eccentricity. Duoandikoetxea~\pubcite{Section~2.4}{Duo} further pointed out that when $p=n$, controlling the growth of the constants in the mixed-norm estimates with respect to $q$ yields estimates for the Kakeya maximal operator.

We consider the converse problem. After frequency localization and scale normalization, smooth averages along unit line segments can be estimated by averages over the $\delta$-neighborhoods of these segments. Taking the supremum over all unit line segments passing through $x$ yields the Nikodym maximal function $N_\delta f(x)$.

\textbf{Can the critical $L^n$ estimate for $N_\delta$ be used to extend the mixed-norm estimates for $M_\theta$ at $p=n$ to all finite $q\ge 1$?}

This paper gives an affirmative answer. We first prove the critical Kakeya maximal estimate, and then use Tao's projective transformation~\pubcite{Section~4}{Tao} to obtain that the $L^n$ operator norm of $N_\delta$ grows at most as a power of $\log(2/\delta)$. For each finite $q>n$, we use interpolation in the directional variable to obtain frequency decay sufficient to cancel this logarithmic loss. This yields the mixed-norm estimates for $M_\theta$ at $p=n$ for all finite $q\ge 1$.

For related progress on Kakeya maximal functions, multilinear Kakeya estimates, and the Kakeya set conjecture in three dimensions, see \cite{Cordoba,Wolff1995}, \cite{BennettCarberyTao}, and \cite{WangZahl}, respectively. For the connection between Kakeya and Nikodym maximal estimates on manifolds, see \cite{GaoLiuXi}.

\subsection{Main results}\label{ssec:main_results}~~

The following two theorems together prove \hyperlink{conjecture.1}{Conjecture~1}.
\begin{theorem}\label{thm:principal_value}
Let $n\ge 2$, $1<p<\infty$, and $\max\{1,(n-1)p'/n\}<r\le\infty$. Let $\Omega$ be a measurable function satisfying \eqref{eq:kernel_conditions} and $\mx{\Omega}{\infty}{r}<\infty$. Then for any $f\in L^p(\R^n)$, the principal value $T_\Omega f$ exists almost everywhere, and
\begin{align}\label{eq:principal_value_bound}
\|T_\Omega f\|_{L^p(\R^n)}\le C_{n,p,r}\mx{\Omega}{\infty}{r}\|f\|_{L^p(\R^n)},
\end{align}
where the constant $C_{n,p,r}$ depends only on $n,p,r$.
\end{theorem}

\begin{theorem}\label{thm:maximal_truncation}
Under the assumptions of \Thmref{thm:principal_value}, for any $f\in L^p(\R^n)$, the maximal truncation operator satisfies
\begin{align}\label{eq:maximal_bound}
\|T_\Omega^* f\|_{L^p(\R^n)}\le C_{n,p,r}\mx{\Omega}{\infty}{r}\|f\|_{L^p(\R^n)},
\end{align}
where the constant $C_{n,p,r}$ depends only on $n,p,r$.
\end{theorem}

\begin{remark}\label{rem:optimal_range}
Theorems~\ref{thm:principal_value} and~\ref{thm:maximal_truncation} give the optimal range of the exponent $r$ for the simultaneous $L^p(\R^n)$-boundedness of the principal value operator and the maximal truncation operator.

When $1<p<n$ and $1<r\le (n-1)p'/n$, there exist an odd kernel $\Omega$ satisfying \eqref{eq:kernel_conditions} and $\mx{\Omega}{\infty}{r}<\infty$, and a function $f\in C_c^\infty(\R^n)$, such that neither $T_\Omega f$ nor $T_\Omega^* f$ belongs to $L^p(\R^n)$. At the critical value $r=(n-1)p'/n$, the integrals of $|T_\Omega f|^p$ and $|T_\Omega^* f|^p$ over the far field both diverge logarithmically.

When $r=1$, Weiss and Zygmund~\cite{WeissZygmund} constructed an even convolution kernel $\Omega$ satisfying \eqref{eq:kernel_conditions} and $\mx{\Omega}{\infty}{1}<\infty$, such that for some $f\in L^1(\R^n)\cap L^\infty(\R^n)$, the principal value $T_\Omega f$ fails to exist almost everywhere, and $T_\Omega^* f$ is infinite almost everywhere.
\end{remark}

\begin{remark}\label{rem:truncation_convergence}
Under the assumptions of \Thmref{thm:principal_value}, the truncated integrals also have the following continuity and convergence properties. Given $f\in L^p(\R^n)$, for almost every $x\in\R^n$, the integral in \eqref{eqdf:truncated_operator} converges absolutely for all $\varepsilon>0$, and the map $\varepsilon\mapsto T_{\Omega,\varepsilon}f(x)$ is continuous on $(0,\infty)$. For each such $x$, as $\varepsilon\to0^+$, $T_{\Omega,\varepsilon}f(x)$ tends to $T_\Omega f(x)$; as $\varepsilon\to\infty$, $T_{\Omega,\varepsilon}f(x)$ tends to $0$.

The above two limits also hold in $L^p(\R^n)$. Furthermore, if one first takes the supremum over the truncation radius and then takes the $L^p$ norm, we have
\begin{align}\label{eq:truncation_limits}
\lim_{\tau\to0^+}\Bigl\|\sup_{0<\varepsilon<\tau}|T_{\Omega,\varepsilon}f-T_\Omega f|\Bigr\|_p=0,
\qquad
\lim_{L\to\infty}\Bigl\|\sup_{\varepsilon>L}|T_{\Omega,\varepsilon}f|\Bigr\|_p=0.
\end{align}
\end{remark}

For \hyperref[conj:directional]{Conjecture~\ref*{conj:directional}}, we further prove that its exponent condition is necessary for the mixed-norm estimates of each of the three directional operators.
\begin{theorem}\label{thm:mixed_norm_criterion}
Let $n\ge 2$, $1<p<\infty$, and $1\le q\le\infty$. Take any $S_\theta\in\{M_\theta,H_\theta,H_\theta^*\}$. There exists a constant $C_{n,p,q}$ depending only on $n,p,q$ such that for all $f\in L^p(\R^n)$,
\begin{align*}
\mx{S_\theta f}{p}{q}\le C_{n,p,q}\|f\|_{L^p(\R^n)},
\end{align*}
if and only if $q<\infty$ and $1+(n-1)/q>n/p$.
\end{theorem}

\subsection{Proof strategy and organization of the paper}\label{ssec:proof_outline}~~

\Secref{sec:preliminaries} introduces the directional operators and the Kakeya and Nikodym maximal functions, states the integral estimates along rays, and deduces the mixed-norm criterion (\Thmref{thm:mixed_norm_criterion}) from \Thmref{thm:directional_bounds}. The following diagram displays the logical dependencies among the sections.

\par\addvspace{.6\baselineskip}
\noindent\makebox[\linewidth][c]{%
\begin{tikzpicture}[
x=1mm, y=1mm,
every node/.style={align=center, text=black, font=\footnotesize,
inner sep=0pt, outer sep=0pt},
box/.style={draw=black!45, fill=black!2, rounded corners=1mm,
line width=.45pt, minimum width=46mm, minimum height=16mm},
wide/.style={box, minimum width=56mm},
result/.style={wide, draw=blue!45!black, fill=blue!4},
arrow/.style={draw=black!70, line width=.65pt,
-{Latex[length=1.9mm,width=1.35mm]}}
]

\node[box] (dirichlet) at (23,0)
{{\small\bfseries\hyperref[sec:periodic_dirichlet]{Appendix~\ref*{sec:periodic_dirichlet}}}\\[.8mm]
Periodic quaternionic\\Dirichlet problem};

\node[box] (wave) at (75,0)
{{\small\bfseries Sections~\ref{ssec:energy_identity}--\ref{ssec:periodic_wave}}\\[.8mm]
Energy estimates and the\\periodic wave estimate};

\node[box] (kakeya) at (127,0)
{{\small\bfseries\Secref{ssec:kakeya_proof}}\\[.8mm]
Spherical Fourier extension\\and critical Kakeya estimate};

\draw[arrow] (dirichlet.east) -- (wave.west);
\draw[arrow] (wave.east) -- (kakeya.west);

\node[wide] (maximal) at (122,-30)
{{\small\bfseries Sections~\ref{ssec:critical_maximal_estimate}--\ref{ssec:interpolation}}\\[.8mm]
Mixed-norm estimates for $M_\theta$\\at $p=n$ and for other exponents};

\node[wide] (hilbert) at (28,-30)
{{\small\bfseries\Secref{ssec:directional_hilbert_transforms}}\\[.8mm]
Mixed-norm estimates for\\$H_\theta$ and $H_\theta^*$};

\draw[arrow] (kakeya.south) -- (127,-22)
node[midway, left=2mm, align=right]
{Critical Nikodym estimate (\Secref{ssec:projective_comparison})\\
via Tao's projective transformation};

\draw[arrow] (maximal.west) -- (hilbert.east)
node[midway, above=1.5mm] {One-dimensional\\weighted estimate};

\node[box] (criterion) at (23,-57)
{{\small\bfseries\Thmref{thm:mixed_norm_criterion}}\\[.8mm]
Mixed-norm criterion};

\node[box] (bounds) at (75,-57)
{{\small\bfseries\Thmref{thm:directional_bounds}}\\[.8mm]
Mixed-norm estimates for\\$M_\theta$, $H_\theta$ and $H_\theta^*$};

\node[box] (rays) at (127,-57)
{{\small\bfseries\Corref{cor:half_ray_estimates}}\\[.8mm]
Integral estimates along rays\\(\Secref{ssec:half_ray_proof})};

\draw[arrow] (45,-38) -- (45,-43.5) -| (63,-49);
\draw[arrow] (105,-38) -- (105,-43.5) -| (87,-49);
\draw[arrow] (127,-38) -- (rays.north);
\draw[arrow] (bounds.west) -- (criterion.east);

\node[box, minimum width=126mm, minimum height=14mm] (kernels) at (75,-82)
{{\small\bfseries Sections~\ref{ssec:rotations_riesz}--\ref{ssec:principal_value}}\\[.8mm]
The rotation method for odd kernels and Riesz transforms for even kernels};

\draw[arrow] (bounds.south) -- (kernels.north);
\draw[arrow] (rays.south) -- (127,-75)
node[midway, left=1.5mm] {Absolute convergence};

\node[result] (principal) at (28,-107)
{{\small\bfseries\Thmref{thm:principal_value}}\\[.8mm]
Existence of principal values\\and $L^p$ boundedness};

\node[result] (truncation) at (122,-107)
{{\small\bfseries\Thmref{thm:maximal_truncation}}\\[.8mm]
$L^p$ boundedness of the\\maximal truncation operator};

\draw[arrow] (28,-89) -- (principal.north);
\draw[arrow] (122,-89) -- (truncation.north)
node[midway, left=1.5mm] {Truncation error estimate};

\draw[arrow] (principal.east) -- (truncation.west)
node[midway, above=1.2mm] {Principal value estimate};

\end{tikzpicture}%
}
\par\addvspace{.6\baselineskip}

\Secref{sec:main_proofs} proves \Thmref{thm:principal_value} and \Thmref{thm:maximal_truncation}. For odd kernels, we use the rotation method to express the truncated integrals as weighted averages of the truncated Hilbert integrals in each direction. For even kernels, we use Riesz transforms to reduce the problem to the odd-kernel case, and use the directional maximal function to control the remainder terms.

\Secref{sec:directional_proof} proves \Thmref{thm:directional_bounds} and \Corref{cor:half_ray_estimates}. We first use the critical Nikodym estimate of \Secref{sec:critical_kakeya} to prove the mixed-norm estimate for the directional maximal function at $p = n$, and then combine interpolation with the one-dimensional estimate to treat the remaining exponents and the directional Hilbert transform. Sections~\ref{ssec:kernel_sharpness} and~\ref{ssec:directional_sharpness} discuss the optimality of the exponents in the variable-kernel estimates and the mixed-norm estimates, respectively.

\Secref{sec:critical_kakeya} uses the solution of the periodic quaternionic Dirichlet problem in \hyperref[sec:periodic_dirichlet]{Appendix~\ref*{sec:periodic_dirichlet}} to establish the periodic wave estimate, thereby obtaining the spherical Fourier extension estimate and the critical Kakeya maximal estimate. Finally, Tao's projective transformation is used to deduce the critical Nikodym estimate.

\subsection{Notation}\label{ssec:notation}~~

\begin{itemize}[leftmargin=*,label={$\bullet$},topsep=3pt,itemsep=2pt,parsep=0pt,partopsep=0pt]
\item Denote $d \coloneqq n - 1$. For $1 \le p \le \infty$, denote the Hölder conjugate exponent of $p$ by $p'$, i.e. $1/p + 1/p' = 1$, with the convention $1/\infty = 0$.

\item If there exists a constant $C > 0$ such that $A \le CB$, we write $A \lesssim B$. If $A \lesssim B$ and $B \lesssim A$, we write $A \eqsim B$. Subscripts indicate the parameters on which the implicit constants may depend. 

\item Denote $B(x,r) \coloneqq \{y \in \R^n : |y - x| < r\}$. For a measurable set $E$, denote by $|E|$ its Lebesgue measure and by $\ind_E$ its indicator function. For a finite set $F$, denote by $\#F$ its cardinality.

\item The Lebesgue measure is used on Euclidean space. Denote by $\sigma_k$ the unnormalized surface measure on $\mathbb S^k$, and write $\sigma \coloneqq \sigma_{n-1}$.

\item When the domain $X$ of a function is clear, write $\|f\|_p \coloneqq \|f\|_{L^p(X)}$. For a measurable function $F$ on $\R^n \times \Sph$ and $1 \le p,q \le \infty$, denote
\begin{align*}
\mx{F}{p}{q} \coloneqq \bigl\|\|F(x,\cdot)\|_{L^q(\Sph)}\bigr\|_{L^p(\R^n)}.
\end{align*}

\item For a function $g$ on $\Sph$, extend it as a homogeneous function of degree zero when needed by
\begin{align*}
g(y) \coloneqq g\Bigl(\frac{y}{|y|}\Bigr), \qquad y \in \R^n \setminus \{0\}.
\end{align*}

\item For Schwartz functions $f$ and $g$ on $\R^m$, the Fourier transform and its inverse are defined respectively by
\begin{align*}
\widehat f(\xi) \coloneqq \int_{\R^m} e^{-ix\cdot\xi} f(x)\,\dd x, \qquad
\check g(x) \coloneqq (2\pi)^{-m} \int_{\R^m} e^{ix\cdot\xi} g(\xi)\,\dd\xi.
\end{align*}
\end{itemize}

\section{Preliminaries}\label{sec:preliminaries}

\subsection{Directional operators}\label{ssec:directional_operators}~~

{\color{Orchid}

}

For $f\in L^p(\R^n)$, $1<p<\infty$, and $\theta\in\Sph$, define
\begin{align*}
M_\theta f(x)\coloneqq\sup_{a>0}\frac{1}{2a}\int_{-a}^a|f(x-t\theta)|\,\dd t,
\end{align*}
For $\varepsilon>0$, set
\begin{align*}
H_{\theta,\varepsilon}f(x)\coloneqq\frac{1}{\pi}\int_{|t|>\varepsilon}f(x-t\theta)\frac{\dd t}{t}.
\end{align*}
Whenever the limit exists, write $H_\theta f(x)\coloneqq\lim_{\varepsilon\to0^+}H_{\theta,\varepsilon}f(x)$. The corresponding maximal truncation is $H_\theta^*f(x)\coloneqq\sup_{\varepsilon>0}|H_{\theta,\varepsilon}f(x)|$.
For a measurable function $F$ on $\R^n\times\Sph$, write
\begin{align*}
\mx{F}{p}{q}\coloneqq\big\|\|F(x,\cdot)\|_{L^q(\Sph)}\big\|_{L^p(\R^n)}.
\end{align*}
For $q=\infty$ the inner norm is the essential supremum. We denote by $D_n(p,q)$, $\HH_n(p,q)$ and $\HH_n^*(p,q)$ the operator norms of $M_\theta$, $H_\theta$ and $H_\theta^*$, respectively, from $L^p(\R^n)$ to this mixed-norm space.

For the one-sided maximal function $M_\theta^+$ in \cite{Duo}, we have
\begin{align*}
M_\theta^+\le2M_\theta,\qquad M_\theta\le\tfrac12(M_\theta^++M_{-\theta}^+).
\end{align*}
The two maximal functions thus have equivalent mixed-norm estimates by the invariance of $\sigma$ under $\theta\mapsto-\theta$.

\subsection{Kakeya and Nikodym maximal functions}\label{ssec:tube_maximal_functions}~~

For a segment $I$ of length one and $0<\delta\le1$, write
\begin{align*}
T_\delta(I)\coloneqq\{y\in\R^n:\dist(y,I)<\delta\}.
\end{align*}
Write $\kappa_k\coloneqq |B_{\R^k}(0,1)|$. The cylinder and the two end caps give
\begin{align*}
V_\delta\coloneqq|T_\delta(I)|=\kappa_d\delta^d+\kappa_n\delta^n\eqsim_n\delta^d.
\end{align*}
In the following suprema, $I$ ranges over all unit line segments in $\R^n$. Define the Kakeya and Nikodym maximal functions by
\begin{align*}
K_\delta f(\theta)
\coloneqq
\sup_{I\parallel\theta}\frac{1}{V_\delta}\int_{T_\delta(I)}|f(y)|\,\dd y,
\quad
N_\delta f(x)
\coloneqq
\sup_{x\in I}\frac{1}{V_\delta}\int_{T_\delta(I)}|f(y)|\,\dd y.
\end{align*}
Set $G_n(\delta)\coloneqq\|N_\delta\|_{L^n(\R^n)\to L^n(\R^n)}$.

\begin{proposition}\label{pro:projective_comparison}
For $0<\delta\le1$,
\begin{align}\label{eq:projective_bound}
G_n(\delta)\le C_n\|K_\delta\|_{L^n(\R^n)\to L^n(\Sph)}.
\end{align}
\end{proposition}

We prove \Propref{pro:projective_comparison} in Subsection~\ref{ssec:projective_comparison}. Combining \eqref{eq:projective_bound} and \eqref{eq:critical_kakeya} gives the critical Nikodym estimate for $0<\delta\le1$
\begin{align}\label{eq:critical_nikodym}
G_n(\delta)\le C_n\|K_\delta\|_{L^n(\R^n)\to L^n(\Sph)}\le C_n[\log(2/\delta)]^{2d/n}.
\end{align}

By \eqref{eq:critical_nikodym}, for $\eta>0$ and $0<\delta\le1$,
\begin{align*}
\delta^\eta G_n(\delta)\le C_n\delta^\eta[\log(2/\delta)]^{2d/n}\le C_{n,\eta}.
\end{align*}
Thus, for every $\eta>0$ and $0<\delta\le1$,
\begin{align}\label{eq:nikodym_growth}
G_n(\delta)\le C_{n,\eta}\delta^{-\eta}.
\end{align}

\subsection{Mixed-norm estimates}\label{ssec:mixed_norm_estimates}~~

Let $\Delta\coloneqq 1+d/q-n/p$.

\begin{theorem}\label{thm:directional_bounds}
Assume \eqref{eq:nikodym_growth}. Let $1<p<\infty$ and $1\le q<\infty$. Then
\begin{align*}
D_n(p,q)+\HH_n(p,q)+\HH_n^*(p,q)<\infty\quad\Longleftrightarrow\quad\Delta>0.
\end{align*}
The condition is necessary for each of the three operators separately. All three are unbounded from $L^p(\R^n)$ into $L^p_xL^\infty_\theta$ for finite $p>1$.

Let $f\in L^p(\R^n)$. For almost every $(x,\theta)$ the integrals defining $H_{\theta,\varepsilon}f(x)$ converge absolutely for all $\varepsilon>0$ and the principal value exists. If $\Delta>0$, then
\begin{align}\label{eq:directional_limits}
\lim_{\tau\to0^+}\mx{\sup_{0<\varepsilon<\tau} |H_{\theta,\varepsilon}f-H_\theta f|}{p}{q}=\lim_{R\to\infty}\mx{\sup_{\varepsilon>R}|H_{\theta,\varepsilon}f|}{p}{q}=0.
\end{align}
For almost every $x$, there is an antipodally invariant set of directions of full measure on which $\varepsilon\mapsto H_{\theta,\varepsilon}f(x)$ is continuous on $(0,\infty)$ with limits $H_\theta f(x)$ at zero and $0$ at infinity.
If $\Delta>0$, the same continuity and convergence hold in $L^q_\theta$ for almost every $x$.
\end{theorem}

In \eqref{eq:directional_limits} the supremum over radii is taken before both norms. For $q\le p$ the bounds depend only on $n,p,q$. For $q>p$ and $\Delta>0$ set
\begin{align*}
Q&\coloneqq
\begin{cases}
d/\Delta,&p<n,\\
nq/p,&p\ge n.
\end{cases}
\end{align*}
The bound for $M_\theta$ uses $\Gamma_n(1/(2Q))$, where $\Gamma_n(\eta)\coloneqq\sup_{0<\delta\le1}\delta^\eta G_n(\delta)$. The Hilbert transform estimates use the corresponding value of $\Gamma_n$ with $q$ replaced by $q_0$ from \eqref{eqdf:auxiliary_exponent}. By \eqref{eq:critical_nikodym} all these constants depend only on $n,p,q$.

\begin{proof}[Proof of \Thmref{thm:mixed_norm_criterion}]
By \eqref{eq:nikodym_growth}, the hypothesis of \Thmref{thm:directional_bounds} is satisfied.
For $1\le q<\infty$, that theorem gives the desired estimate for each of the three operators if and only if $1+(n-1)/q>n/p$.
For $q=\infty$, all three estimates fail.
\end{proof}

\subsection{Integrals along half-lines}\label{ssec:half_ray_integrals}~~

For $q>p$ and $\Delta>0$, define
\begin{align}\label{eqdf:auxiliary_exponent}
q_0\coloneqq\frac{2}{1/q+\max\{0,(n/p-1)/d\}}.
\end{align}
The condition $\Delta>0$ gives $q<q_0\le2q$. In fact,
\begin{align*}
1+\frac d{q_0}-\frac np=
\begin{cases}
\Delta/2,&p<n,\\
1-n/p+d/(2q),&p\ge n,
\end{cases}
\end{align*}
so $1+d/q_0>n/p$. With $s\coloneqq(q_0-p)/(q_0/q-1)>p$, we have
\begin{align}\label{eq:exponent_identities}
\frac1q=\frac1s+\frac{1-p/s}{q_0},\qquad\frac1p=\frac1s+\frac{1-p/s}{p}.
\end{align}

We use the following estimates for the absolute convergence of the integrals in \Secref{sec:main_proofs}. See Subsection~\ref{ssec:half_ray_proof} for the proof.

\begin{corollary}\label{cor:half_ray_estimates}
Assume \eqref{eq:nikodym_growth}. Let $1<p<\infty$, $1\le q<\infty$ and $\Delta>0$. For every $f\in L^p(\R^n)$ and every $\varepsilon>0$, let
\begin{align*}
U_\varepsilon f(x,\theta)\coloneqq\int_\varepsilon^\infty|f(x-t\theta)|\,\frac{\dd t}{t}.
\end{align*}
If $q\le p$, then for every $x\in\R^n$,
\begin{align}\label{eq:short_exponent_tail}
\|U_\varepsilon f(x,\cdot)\|_{L^q(\Sph)}\le C_{n,p,q}\varepsilon^{-n/p}\|f\|_p.
\end{align}
If $q>p$, take $q_0$ and $s$ as in \eqref{eqdf:auxiliary_exponent} and \eqref{eq:exponent_identities}. For almost every $x$,
\begin{align}\label{eq:large_exponent_tail}
\|U_\varepsilon f(x,\cdot)\|_{L^q(\Sph)}\le C_{n,p,q}\varepsilon^{-n/s}\|f\|_p^{p/s} \|M_\cdot f(x)\|_{L^{q_0}(\Sph)}^{1-p/s}.
\end{align}
On a common set of full measure, the norm $\|U_\varepsilon f(x,\cdot)\|_{L^q(\Sph)}$ is finite for every $\varepsilon>0$ and tends to zero as $\varepsilon\to\infty$. For $q>p$ and $v\coloneqq ps/(s-p)$,
\begin{align*}
\mx{U_\varepsilon f}{v}{q}\le C_{n,p,q}\varepsilon^{-n/s}\|f\|_p.
\end{align*}
For $q>p$ the last estimate uses $D_n(p,q_0)$ from \Thmref{thm:directional_bounds}. The constants in \eqref{eq:short_exponent_tail} and \eqref{eq:large_exponent_tail} depend only on $n,p,q$.
\end{corollary}

\section{Proofs of Theorems~\ref{thm:principal_value} and~\ref{thm:maximal_truncation}}\label{sec:main_proofs}

Let $p$ and $r$ be as in \Thmref{thm:principal_value}. For $1<r<\infty$, set $q=r'$. Then
\begin{align*}
\Delta=1+\frac{d}{q}-\frac np=\frac n{p'}-\frac{d}{r}>0.
\end{align*}
\Thmref{thm:directional_bounds} and \Corref{cor:half_ray_estimates} therefore apply by \eqref{eq:nikodym_growth}. For $r=\infty$ we use the case $r=p'$.

We use rotations for odd kernels and Riesz transforms for even kernels, as in \pubcite{pp.~305--306}{CZ} and \pubcite{pp.~198--200}{CDR}.

\subsection{Rotations and Riesz transforms}\label{ssec:rotations_riesz}~~

\noindent\textbf{Odd kernels.}

For a measurable function $g$ on $\Sph$, write $K_g(y)\coloneqq |y|^{-n}g(y/|y|)$ for $y\ne0$. Given $h\in L^p(\R^n)$ and $\varepsilon>0$, define the truncation wherever the integral converges absolutely by
\begin{align*}
T_{g,\varepsilon}h(x)\coloneqq\int_{|y|>\varepsilon}K_g(y)h(x-y)\,\dd y.
\end{align*}
For $g\in L^r(\Sph)$, \Corref{cor:half_ray_estimates} gives, for almost every $x$ and all $\varepsilon>0$,
\begin{align*}
\|U_\varepsilon h(x,\cdot)\|_q<\infty,\qquad\lim_{\varepsilon\to\infty}\|U_\varepsilon h(x,\cdot)\|_q=0.
\end{align*}
Fix such an $x$. For every $g\in L^r(\Sph)$ and $\varepsilon>0$, polar coordinates and H\"older's inequality give
\begin{align}\label{eq:polar_absolute}
\int_{|y|>\varepsilon}|K_g(y)h(x-y)|\,\dd y &= \int_{\Sph}|g(\theta)|U_\varepsilon h(x,\theta)\,\dd\sigma(\theta) \le \|g\|_r\|U_\varepsilon h(x,\cdot)\|_q<\infty.
\end{align}
Hence Fubini's theorem gives
\begin{align}\label{eq:polar_pairing}
T_{g,\varepsilon}h(x)=\int_{\Sph}g(\theta) \left(\int_\varepsilon^\infty h(x-t\theta)\,\frac{\dd t}{t}\right)\dd\sigma(\theta).
\end{align}
Thus $g\mapsto T_{g,\varepsilon}h(x)$ is a bounded linear functional on $L^r(\Sph)$ of norm at most $\|U_\varepsilon h(x,\cdot)\|_q$.

For odd $g$, average \eqref{eq:polar_pairing} with the identity obtained by $\theta\mapsto-\theta$. By the definition of $H_{\theta,\varepsilon}$,
\begin{align}\label{eq:odd_rotation}
T_{g,\varepsilon}h(x)
&=
\frac12\int_{\Sph}g(\theta)\int_\varepsilon^\infty\bigl(h(x-t\theta)-h(x+t\theta)\bigr)\,\frac{\dd t}{t}\,\dd\sigma(\theta)\notag
\\&=
\frac\pi2\int_{\Sph}g(\theta)H_{\theta,\varepsilon}h(x)\,\dd\sigma(\theta).
\end{align}
If $\|H_\cdot^*h(x)\|_q<\infty$, then for every $\varepsilon>0$, \eqref{eq:odd_rotation} and H\"older's inequality give
\begin{align}\label{eq:odd_kernel_bound}
|T_{g,\varepsilon}h(x)| &\le \frac\pi2\int_{\Sph}|g(\theta)|H_\theta^*h(x)\,\dd\sigma(\theta) \le \frac\pi2\|g\|_r\|H_\cdot^*h(x)\|_q.
\end{align}

\medskip
\noindent\textbf{Riesz transforms.}

For $j=1,\ldots,n$, let
\begin{align*}
J_j(y)\coloneqq c_n\frac{y_j}{|y|^{n+1}},\qquad c_n\coloneqq\frac{\Gamma((n+1)/2)}{\pi^{(n+1)/2}}.
\end{align*}
Let $R_j$ be the Riesz transform with multiplier $-i\xi_j/|\xi|$ on $L^2(\R^n)$. We recall its rotation formula \pubcite{\S\S~5.1.4, 5.2.3--5.2.5}{Grafakos}.
For $\xi\ne0$, rotation invariance and projection of the hemispheres onto the unit ball in $\R^{n-1}$ give
\begin{align*}
\int_{\Sph}\theta\,\operatorname{sgn}(\theta\cdot\xi)\,\dd\sigma(\theta)
=
\frac{\xi}{|\xi|}\int_{\Sph}|\theta_1|\,\dd\sigma(\theta)
=
2\kappa_{n-1}\frac{\xi}{|\xi|}
=
\frac{2}{\pi c_n}\frac{\xi}{|\xi|}.
\end{align*}
Since the Fourier multiplier of $H_\theta$ is $-i\operatorname{sgn}(\theta\cdot\xi)$, in $L^2$ we have
\begin{align}\label{eq:riesz_rotation}
R_j h = \frac{\pi c_n}{2}\int_{\Sph} \theta_j H_\theta h\,\dd\sigma(\theta).
\end{align}
For $1 < s < \infty$ and $h \in L^2 \cap L^s$, using Minkowski's inequality and the one-dimensional Hilbert transform estimate along lines parallel to $\theta$, we obtain
\begin{align*}
\|R_j h\|_s \le \frac{\pi c_n}{2}\int_{\Sph} |\theta_j|\|H_\theta h\|_s\,\dd\sigma(\theta) \lesssim_s \|h\|_s.
\end{align*}
For $h \in L^s$, the above Minkowski estimate applies equally to the integral over the sphere $\Sph$ in \eqref{eq:riesz_rotation}.
Density of $L^2\cap L^s$ in $L^s$ thus extends both $R_j$ and the identity to $L^s$. The extensions agree on intersections by approximation in both norms.

Let $R_{j,\varepsilon}h\coloneqq(\ind_{\{|y|>\varepsilon\}}J_j)*h$. For $h\in L^s$, the convolution converges absolutely at every $x$ since $\ind_{\{|y|>\varepsilon\}}J_j\in L^{s'}$. Using $g(\theta)=c_n\theta_j$ in the calculation of \eqref{eq:odd_rotation} gives, for almost every $x$,
\begin{align}\label{eq:truncated_rotation}
R_{j,\varepsilon}h(x)=\frac{\pi c_n}{2}\int_{\Sph}\theta_jH_{\theta,\varepsilon}h(x)\,\dd\sigma(\theta).
\end{align}
For fixed $\theta$, the one-dimensional principal value theorem shows that $H_{\theta,\varepsilon}h \to H_\theta h$ almost everywhere as $\varepsilon \to 0^+$. By the maximal inequality along lines parallel to $\theta$, we obtain
\begin{align*}
|H_{\theta,\varepsilon}h - H_\theta h| \le 2H_\theta^* h, \qquad \|H_\theta^* h\|_s \lesssim_s \|h\|_s.
\end{align*}
Applying the dominated convergence theorem in the variable $x$ gives $\|H_{\theta,\varepsilon}h - H_\theta h\|_s \to 0$. By \eqref{eq:riesz_rotation}, \eqref{eq:truncated_rotation}, and Minkowski's inequality, we obtain
\begin{align}\label{eq:riesz_limit}
\|R_{j,\varepsilon}h - R_j h\|_s
\le \frac{\pi c_n}{2}\int_{\Sph} |\theta_j|\|H_{\theta,\varepsilon}h - H_\theta h\|_s\,\dd\sigma(\theta) \to 0,
\end{align}
where the last limit follows by applying the dominated convergence theorem in the variable $\theta$.

For Schwartz functions $v,w$, the odd multiplier gives the bilinear identity
\begin{align*}
\int_{\R^n}(R_jv)w\,\dd y=(2\pi)^{-n}\int_{\R^n}\frac{-i\xi_j}{|\xi|}\widehat v(\xi)\widehat w(-\xi)\,\dd\xi=-\int_{\R^n}v(R_jw)\,\dd y.
\end{align*}
By density and H\"older's inequality, for $v\in L^s$ and $w\in L^{s'}$,
\begin{align}\label{eq:riesz_pairing}
\int_{\R^n}(R_jv)w\,\dd y=-\int_{\R^n}v(R_jw)\,\dd y.
\end{align}
From the Fourier multipliers, it follows that $R_j$ commutes with translation operators and, on $L^s$,
\begin{align}\label{eq:riesz_squares}
\sum_{j=1}^n R_j^2 = -I.
\end{align}
For $\rho > 0$, these multipliers also yield
\begin{align}\label{eq:riesz_covariance}
R_j(h(-\cdot)) = -(R_j h)(-\cdot), \qquad R_j(h(\rho\,\cdot))(y) = (R_j h)(\rho y).
\end{align}

For $1 < s < \infty$, let
\begin{align*}
\E_s^+ \coloneqq \biggl\{g \in L^s(\Sph) : g(-\theta) = g(\theta) \text{ almost everywhere},\quad \int_{\Sph} g \,\dd\sigma = 0\biggr\}.
\end{align*}
For $0 < a < b < \infty$, let
\begin{align*}
K_{g;a,b} \coloneqq \ind_{\{a < |y| < b\}} K_g \in L^1 \cap L^s(\R^n).
\end{align*}
\begin{lemma}\label{lem:riesz_angular_map}
For $1 < s < \infty$, there exists a bounded linear map
\begin{align*}
P_j \colon \E_s^+ \to L^s(\Sph),
\end{align*}
whose values are odd functions, and the maps corresponding to different $s$ coincide on the intersection of their respective domains. For $g \in \E_s^+$, when $a \to 0^+$ and $b \to \infty$ approach their respective limits independently, we have
\begin{align}\label{eq:angular_riesz_limit}
R_j K_{g;a,b} \to K_{P_jg}, \qquad \|P_jg\|_s \le C_{n,s}\|g\|_s.
\end{align}
The above convergence holds in $L^s$ on every compact annulus.
\end{lemma}

\begin{proof}
Let $A \coloneqq \{1 < |y| < 2\}$, and take $0 < a < 1/2$ and $b > 4$. By the boundedness of $R_j$ on $L^s$, combined with the change to polar coordinates, we obtain
\begin{align*}
\|R_j(\ind_{\{1/2 \le |z| \le 4\}}K_g)\|_{L^s(A)} &\lesssim_s \|g\|_s \biggl( \int_{1/2}^4 t^{n-1-ns}\,\dd t \biggr)^{1/s} \lesssim_{n,s} \|g\|_s.
\end{align*}

Restricting $K_g$ respectively to $a < |z| < 1/2$ and $4 < |z| < b$, the supports of the two resulting functions are both at a positive distance from $A$.
By \eqref{eq:riesz_limit}, their Riesz transforms agree almost everywhere on $A$ with convolution by $J_j$.

The kernel satisfies $|D^kJ_j(w)|\le C_{n,k}|w|^{-n-k}$ for $w\ne0$. By the mean zero and evenness of $g$,
\begin{align}\label{eq:spherical_cancellations}
\int_{\Sph}g(\omega)\,\dd\sigma(\omega)=0,\qquad\int_{\Sph}\omega\,g(\omega)\,\dd\sigma(\omega)=0.
\end{align}
For $y\in A$ and $0<t<1/2$, the segment from $y$ to $y-t\omega$ stays outside $B(0,1/2)$.
By \eqref{eq:spherical_cancellations} and Taylor's formula,
\begin{align*}
\left|\int_{\Sph}J_j(y-t\omega)g(\omega)\,\dd\sigma(\omega)\right|
&=
\left|\int_{\Sph}\bigl(J_j(y-t\omega)-J_j(y) +t\nabla J_j(y)\cdot\omega\bigr)g(\omega)\,\dd\sigma(\omega)\right|
\\&\lesssim_n
t^2\|g\|_1.
\end{align*}
For $y\in A$ and $t>4$, the segment from $-t\omega$ to $y-t\omega$ stays outside $B(0,t/2)$. Since $g$ is even and $J_j$ is odd, the gradient bound gives
\begin{align*}
\left|\int_{\Sph}J_j(y-t\omega)g(\omega)\,\dd\sigma(\omega)\right|
=
\left|\int_{\Sph}\bigl(J_j(y-t\omega)-J_j(-t\omega)\bigr) g(\omega)\,\dd\sigma(\omega)\right|
\lesssim_n
t^{-n-1}\|g\|_1.
\end{align*}
Both estimates are integrable against $\dd t/t$ on their respective ranges. 
On $A$, the sum of the discarded integrals at the two ends can be controlled by
\begin{align*}
C_n\|g\|_1 \biggl(\int_0^a t\,\dd t + \int_b^\infty t^{-n-2}\,\dd t\biggr) \lesssim_n (a^2 + b^{-n-1})\|g\|_1.
\end{align*}
Therefore, $R_j K_{g;a,b}$ converges in $L^s(A)$ to a function with norm not exceeding $C_{n,s}\|g\|_s$. By \eqref{eq:riesz_covariance}, for any $\rho > 0$,
\begin{align}\label{eq:annular_dilation}
(R_j K_{g;a,b})(\rho y) = \rho^{-n}(R_j K_{g;a/\rho,b/\rho})(y).
\end{align}
By \eqref{eq:annular_dilation}, the above convergence holds on every annulus $\{\rho < |y| < 2\rho\}$. Any compact annulus can be covered by finitely many such annuli.
The limits agree on overlaps, giving $U\in L^s_{\rm loc}(\R^n\setminus\{0\})$. By \eqref{eq:riesz_covariance} and \eqref{eq:annular_dilation}, for each $\rho>0$ and almost every $y$,
\begin{align*}
U(-y)=-U(y),\qquad U(\rho y)=\rho^{-n}U(y).
\end{align*}
Choose a Borel representative of $U$ and set $W(t,\theta)\coloneqq e^{nt}U(e^t\theta)$. Then $W\in L^s_{\rm loc}(\R\times\Sph)$ and, for each $h\in\R$, $W(t+h,\theta)=W(t,\theta)$ for almost every $(t,\theta)$.
By Fubini and the change of variables $v=t+h$, for almost every $(v,t,\theta)$,
\begin{align*}
W(v,\theta)=W(t,\theta).
\end{align*}
Thus $W(\cdot,\theta)$ is almost everywhere constant for almost every $\theta$. 
Define
\begin{align*}
(P_jg)(\theta) \coloneqq \frac{1}{\log 2}\int_0^{\log 2} W(t,\theta)\,\dd t.
\end{align*}
Then $U = K_{P_jg}$ holds almost everywhere. By Jensen's inequality and the change of variables $y = e^t\theta$, we obtain
\begin{align*}
\|P_jg\|_s^s
\le \frac{1}{\log 2}\int_{\Sph}\int_0^{\log 2} |W(t,\theta)|^s\,\dd t\,\dd\sigma(\theta)
= \frac{1}{\log 2}\int_A |U(y)|^s|y|^{n(s-1)}\,\dd y
\lesssim_{n,s} \|g\|_s^s.
\end{align*}
The limits on the individual annuli imply that $P_j$ is linear and that $P_jg$ is odd. If $g \in \E_s^+ \cap \E_{s_1}^+$, then, by the uniqueness of the limit in measure on each annulus, the functions $P_jg$ defined using these two exponents coincide almost everywhere.
\end{proof}

\subsection{Sharp truncation identities}\label{ssec:sharp_truncations}~~

Fix a smooth radial cutoff function $0 \le \chi \le 1$ such that $\chi = 0$ when $|y| \le 1$ and $\chi = 1$ when $|y| \ge 2$. Since the specific form of $\chi$ is independent of the given data, we absorb the constant $C_{n,\chi}$ into $C_n$. For $g \in \E_s^+$, define
\begin{align}\label{eqdf:radial_commutator}
E_{j,\chi} \coloneqq R_j(\chi K_g) - \chi K_{P_jg}.
\end{align}
Since $\chi$ vanishes identically near the origin and $ns > n$, both $\chi K_g$ and $\chi K_{P_jg}$ belong to $L^s(\R^n)$.
\begin{lemma}\label{lem:radial_commutator}
For $u\coloneqq |y|>0$, define
\begin{align}\label{eqdf:subtracted_kernel}
Q_j(y,z)\coloneqq J_j(y-z)-\ind_{\{|z|\le u/2\}}\bigl(J_j(y)-\nabla J_j(y)\cdot z\bigr)-\ind_{\{|z|\ge2u\}}J_j(-z).
\end{align}
For almost every $y$, the commutator has the absolutely convergent representation
\begin{align}\label{eq:commutator_formula}
E_{j,\chi}(y)=\int_{\R^n}(\chi(z)-\chi(y))Q_j(y,z)K_g(z)\,\dd z.
\end{align}
There is a nonnegative $B_g\in L^s(\Sph)$ with $\|B_g\|_s\le C_{n,s}\|g\|_s$ such that for almost every $\theta$ and every $u>0$,
\begin{align}\label{eq:commutator_bound}
\int_{\R^n}|(\chi(z)-\chi(u\theta))Q_j(u\theta,z)K_g(z)|\,\dd z\le C_{n,\chi} B_g(\theta)\,u(1+u)^{-n-3}.
\end{align}
In particular, $E_{j,\chi}\in L^1\cap L^s(\R^n)$ and is odd. The representations are compatible on intersections of the spaces $\E_s^+$.
\end{lemma}

\begin{proof}
For $\rho>0$, truncating both terms at $|y-z|>\rho$ gives
\begin{align}\label{eq:truncated_commutator}
R_{j,\rho}(\chi K_{g;a,b})(y)-\chi(y)R_{j,\rho}K_{g;a,b}(y)=\int_{|y-z|>\rho}(\chi(z)-\chi(y))J_j(y-z)K_{g;a,b}(z)\,\dd z.
\end{align}
Since $\chi$ is Lipschitz, $|(\chi(z)-\chi(y))J_j(y-z)|\le C_{n,\chi}|y-z|^{1-n}$.
For each compact $K\subseteq\R^n$, Tonelli's theorem gives
\begin{align*}
\int_K\int_{\R^n}|(\chi(z)-\chi(y))J_j(y-z)K_{g;a,b}(z)|\,\dd z\,\dd y
&\le
C_{n,\chi}\int_{\R^n}|K_{g;a,b}(z)|\int_K|y-z|^{1-n}\,\dd y\,\dd z
\\&\le
C_{K,n,\chi}\|K_{g;a,b}\|_1.
\end{align*}
As $\rho\to0^+$, the integral in \eqref{eq:truncated_commutator} converges in $L^1(K)$ by dominated convergence. The left side converges in $L^s$ by \eqref{eq:riesz_limit}, so the limits agree almost everywhere.

With $z=t\omega$, the factors $\chi(t\omega)-\chi(y)$ and $\ind_{\{a<t<b\}}$ are independent of $\omega$.
The subtractions in \eqref{eqdf:subtracted_kernel} integrate to zero by \eqref{eq:spherical_cancellations} for $t\le u/2$ and by the oddness of $J_j(-t\omega)$ for $t\ge2u$. Thus for almost every $y$,
\begin{align}\label{eq:annular_commutator}
R_j(\chi K_{g;a,b})(y)-\chi(y)R_jK_{g;a,b}(y)=\int_{\R^n}(\chi(z)-\chi(y))Q_j(y,z)K_{g;a,b}(z)\,\dd z.
\end{align}

Write $y=u\theta$ and $z=t\omega$. For $t\le u/2$, the segment from $y$ to $y-z$ stays outside $B(0,u/2)$. Taylor's formula in \eqref{eqdf:subtracted_kernel} gives
\begin{align}\label{eq:inner_taylor}
|Q_j(y,z)|\lesssim_n u^{-n-2}t^2.
\end{align}
For $t\ge2u$, the segment from $-z$ to $y-z$ stays outside $B(0,t/2)$, so
\begin{align}\label{eq:outer_taylor}
|Q_j(y,z)|\lesssim_n u t^{-n-1}.
\end{align}
For $u\le1/2$, only $t>1$ contributes. Since $t\ge2u$, \eqref{eq:outer_taylor} bounds the integral in \eqref{eq:commutator_bound} by
\begin{align*}
C_n\|g\|_1 u\int_1^\infty t^{-n-1}\,\frac{\dd t}{t}\lesssim_n u\|g\|_1.
\end{align*}
For $u\ge4$, only $t<2$ contributes. Since $t\le u/2$, \eqref{eq:inner_taylor} gives the bound
\begin{align*}
C_n\|g\|_1 u^{-n-2}\int_0^2 t^2\,\frac{\dd t}{t}\lesssim_n u^{-n-2}\|g\|_1.
\end{align*}
For $1/2<u<4$, \eqref{eq:inner_taylor} and \eqref{eq:outer_taylor} bound the two outer contributions by $C_n\|g\|_1$, since
\begin{align*}
u^{-n-2}\int_0^{u/2}t^2\,\frac{\dd t}{t}\le C_n,\qquad u\int_{2u}^\infty t^{-n-1}\,\frac{\dd t}{t}\le C_n.
\end{align*}
For $u/2<t<2u$, we have $Q_j(u\theta,t\omega)=J_j(u\theta-t\omega)$ and
\begin{align*}
|\chi(t\omega)-\chi(u\theta)|\le C_\chi|t-u|,\qquad|u\theta-t\omega|^2=(t-u)^2+ut|\theta-\omega|^2.
\end{align*}
Since $1/4<t<8$ and $ut\ge1/8$, the substitution $v=t-u$ gives, for $h\coloneqq|\theta-\omega|>0$,
\begin{align}\label{eq:middle_radius}
\int_{u/2}^{2u}|\chi(t\omega)-\chi(u\theta)|\,|J_j(u\theta-t\omega)|\,\frac{\dd t}{t}
&\lesssim_{n,\chi}
\int_{-8}^8\frac{|v|\,\dd v}{(v^2+h^2/8)^{n/2}}.
\end{align}
The integral in \eqref{eq:middle_radius} equals
\begin{align*}
\begin{cases}
\log\bigl(1+512/h^2\bigr),&n=2,\\[2pt]
\dfrac{2}{n-2}\bigl[(h^2/8)^{1-n/2}-(64+h^2/8)^{1-n/2}\bigr],&n\ge3.
\end{cases}
\end{align*}
For $0<h\le2$, the integral is at most $C_nG(h)$, where $G(0)\coloneqq\infty$ and
\begin{align}\label{eqdf:spherical_kernel}
G(h)\coloneqq\begin{cases}
1+\log^+(1/h),&n=2,\\
1+h^{2-n},&n\ge3,
\end{cases}.
\end{align}
Set
\begin{align}\label{eqdf:commutator_envelope}
B_g(\theta)\coloneqq\|g\|_1+\int_{\Sph}G(|\theta-\omega|)|g(\omega)|\,\dd\sigma(\omega).
\end{align}
By \eqref{eq:middle_radius} and \eqref{eqdf:spherical_kernel}, the integral in \eqref{eq:commutator_bound} is at most $C_{n,\chi}B_g(\theta)$ for $1/2<u<4$. By $\sigma\{\omega:|\theta-\omega|<t\}\le C_nt^d$ for $0<t\le1$, the integral of $G(|\theta-\omega|)$ over $2^{-m-1}\le|\theta-\omega|<2^{-m}$ is bounded by
\begin{align*}
\begin{cases}
C(m+1)2^{-m},&n=2,\\
C_n(1+2^{(m+1)(n-2)})2^{-md},&n\ge3.
\end{cases}
\end{align*}
Both bounds are summable since $d=n-1$, and $G$ is bounded for $h\ge1$. By symmetry,
\begin{align}\label{eq:spherical_integrability}
\sup_\theta\int_{\Sph}G(|\theta-\omega|)\,\dd\sigma(\omega) +\sup_\omega\int_{\Sph}G(|\theta-\omega|)\,\dd\sigma(\theta)\le C_n.
\end{align}
By \eqref{eqdf:commutator_envelope}, H\"older's inequality for the measure $G(|\theta-\omega|)\,\dd\sigma(\omega)$ and Tonelli's theorem,
\begin{align*}
\|B_g\|_s^s
&\lesssim_{n,s}
\|g\|_1^s+C_{n,s}\int_{\Sph}\left(\int_{\Sph}G(|\theta-\omega|)|g(\omega)|\,\dd\sigma(\omega)\right)^s\dd\sigma(\theta)
\\&\lesssim_{n,s}
\|g\|_s^s+C_{n,s}\int_{\Sph}\int_{\Sph}G(|\theta-\omega|)|g(\omega)|^s\,\dd\sigma(\omega)\,\dd\sigma(\theta)
\\&\lesssim_{n,s}
\|g\|_s^s,
\end{align*}
where the last two inequalities use \eqref{eq:spherical_integrability} and $\|g\|_1\le\sigma(\Sph)^{1-1/s}\|g\|_s$. For every $\theta$ with $B_g(\theta)<\infty$, the three radial estimates give \eqref{eq:commutator_bound} since
\begin{align*}
u(1+u)^{-n-3}\eqsim_n
\begin{cases}
u,&0<u\le1/2,\\
1,&1/2<u<4,\\
u^{-n-2},&u\ge4.
\end{cases}
\end{align*}
The majorant in \eqref{eq:commutator_bound} belongs to $L^1\cap L^s(\R^n)$ by polar coordinates.

As $a\to0^+$ and $b\to\infty$, \eqref{eq:commutator_bound} gives convergence of the right side of \eqref{eq:annular_commutator} by dominated convergence in $z$ and then in $L^s(\R^n)$. Since $\chi K_{g;a,b}\to\chi K_g$ in $L^s(\R^n)$, the $L^s$ bound for $R_j$ and \eqref{eq:angular_riesz_limit} give, on compact annuli,
\begin{align*}
R_j(\chi K_{g;a,b})\to R_j(\chi K_g),\qquad\chi R_jK_{g;a,b}\to\chi K_{P_jg}.
\end{align*}
Hence \eqref{eq:annular_commutator} gives \eqref{eq:commutator_formula}. We take its right-hand side as the representative of $E_{j,\chi}(u\theta)$ for every $u>0$ when $B_g(\theta)<\infty$, and set it equal to zero on the remaining directions. Oddness follows from \eqref{eq:riesz_covariance} and \Lemref{lem:riesz_angular_map}. The integral in \eqref{eq:commutator_formula} is linear in $g$ and independent of $s$.
\end{proof}

\medskip
\noindent\textbf{Even kernels.}

Let $d_\chi\coloneqq\ind_{\{|y|>1\}}-\chi$, a bounded radial function supported on $1\le|y|\le2$. For $g\in\E_s^+$ and $\varepsilon>0$, take $1\le j\le n$ in the first line and $0\le j\le n$ in the second. Define
\begin{align}\label{eqdf:remainder_kernels}
\begin{aligned}
D_{0,g}
&\coloneqq
d_\chi K_g,\qquad D_{j,g}\coloneqq d_\chi K_{P_jg}-E_{j,\chi},
\\D_{j,g,\varepsilon}(y)
&\coloneqq
\varepsilon^{-n}D_{j,g}(y/\varepsilon).
\end{aligned}
\end{align}
Let $R_0\coloneqq I$ and define
\begin{align}\label{eqdf:kernel_envelope}
N_g(\theta)\coloneqq B_g(\theta)+|g(\theta)|+\sum_{j=1}^n|P_jg(\theta)|.
\end{align}
By \eqref{eqdf:kernel_envelope}, \Lemref{lem:radial_commutator} and \eqref{eq:angular_riesz_limit},
\enlargethispage{-2.5\baselineskip}
\begin{align}\label{eq:envelope_norm}
\|N_g\|_s
\le
\|B_g\|_s+\|g\|_s+\sum_{j=1}^n\|P_jg\|_s
\lesssim_{n,s}
\|g\|_s.
\end{align}
With finite representatives of $g$ and $P_jg$, by \eqref{eq:commutator_bound} and the support of $d_\chi$, for $0\le j\le n$, almost every $\theta$ and every $u>0$,
\begin{align}\label{eq:remainder_kernel}
|D_{j,g}(u\theta)|\le C_{n,\chi}N_g(\theta)u(1+u)^{-n-3}.
\end{align}
Thus $D_{j,g}\in L^1\cap L^s(\R^n)$. For $j=0$ the spherical mean of $g$ vanishes, and for $j\ge1$ the kernel is odd. Hence for every $\varepsilon>0$,
\begin{align}\label{eq:remainder_cancellation}
\int_{\R^n}D_{j,g,\varepsilon}(y)\,\dd y=\int_{\R^n}D_{j,g}(y)\,\dd y=0.
\end{align}
The kernels depend linearly on $g$ and agree on intersections of the spaces $\E_s^+$.

\begin{proposition}\label{pro:sharp_truncation_identity}
Let $1<p<\infty$ and $f\in L^p(\R^n)$. For every $g\in\E_{p'}^+$, $x\in\R^n$ and $\varepsilon>0$, the following identity holds with absolutely convergent integrals.
\begin{align}\label{eq:sharp_truncation_identity}
T_{g,\varepsilon}f(x)+\sum_{j=1}^n T_{P_jg,\varepsilon}(R_jf)(x)=\sum_{j=0}^n(D_{j,g,\varepsilon}*R_jf)(x).
\end{align}
\end{proposition}

\begin{proof}
Fix $x$ and choose representatives of $f,R_1f,\ldots,R_nf$. Set $h_{x,j}(y)\coloneqq(R_jf)(x-y)$ for $0\le j\le n$.
By translation invariance, \eqref{eq:riesz_covariance} and \eqref{eq:riesz_squares}, in $L^p_y$ we have
\begin{align*}
R_jh_{x,0}=-h_{x,j},\qquad\sum_{j=1}^nR_jh_{x,j}=-\sum_{j=1}^nR_j^2h_{x,0}=h_{x,0}.
\end{align*}
For $g\in\E_{p'}^+$, polar coordinates give
\begin{align*}
\|\ind_{\{|y|>\varepsilon\}}K_g\|_{p'}^{p'}
&=
\frac{\varepsilon^{-n(p'-1)}}{n(p'-1)}\|g\|_{p'}^{p'}.
\end{align*}
The same formula holds for $P_jg$. Also $D_{j,g,\varepsilon}\in L^{p'}$ by \eqref{eq:remainder_kernel} and \eqref{eqdf:remainder_kernels}. Thus H\"older's inequality gives absolute convergence for every $x$ and $\varepsilon>0$.
By \eqref{eq:riesz_pairing},
\begin{align*}
\int\chi(y/\varepsilon)K_g(y)h_{x,0}(y)\,\dd y
&=
\sum_{j=1}^n\int\chi(y/\varepsilon)K_g(y)(R_jh_{x,j})(y)\,\dd y
\\&=
-\sum_{j=1}^n\int R_j(\chi(\cdot/\varepsilon)K_g)(y)h_{x,j}(y)\,\dd y.
\end{align*}
By homogeneity, \eqref{eq:riesz_covariance} and \eqref{eqdf:radial_commutator}, for almost every $y$,
\begin{align*}
R_j(\chi(\cdot/\varepsilon)K_g)(y)
=
\varepsilon^{-n}(R_j(\chi K_g))(y/\varepsilon)
=
\chi(y/\varepsilon)K_{P_jg}(y)+\varepsilon^{-n}E_{j,\chi}(y/\varepsilon).
\end{align*}
Substitute the dilation formula into the bilinear pairing and use $\ind_{\{|y|>\varepsilon\}}=\chi(y/\varepsilon)+d_\chi(y/\varepsilon)$ in each truncation.
Then
\begin{align*}
&T_{g,\varepsilon}f(x)+\sum_{j=1}^n T_{P_jg,\varepsilon}(R_jf)(x)
\\&\quad=
\int_{\R^n}d_\chi(y/\varepsilon)K_g(y)h_{x,0}(y)\,\dd y
\\&\qquad+
\sum_{j=1}^n\int_{\R^n}\bigl[d_\chi(y/\varepsilon)K_{P_jg}(y)-\varepsilon^{-n}E_{j,\chi}(y/\varepsilon)\bigr]h_{x,j}(y)\,\dd y
\\&\quad=
\sum_{j=0}^n(D_{j,g,\varepsilon}*R_jf)(x),
\end{align*}
where the last equality follows from \eqref{eqdf:remainder_kernels} and the homogeneity of $K_g$ and $K_{P_jg}$.
\end{proof}

\subsection{Proof of \Thmref{thm:principal_value}}\label{ssec:principal_value}~~

Fix $1<r<\infty$ and $f\in L^p(\R^n)$. Choose finite Borel representatives $h_j\coloneqq R_jf$ for $0\le j\le n$, with $h_0=f$. Define
\begin{align}\label{eqdf:directional_majorant}
W_f(x)\coloneqq\sum_{j=0}^n \bigl(\|H_\cdot^*h_j(x)\|_q+\|M_\cdot h_j(x)\|_q\bigr).
\end{align}
By \Thmref{thm:directional_bounds} and the $L^p$ bounds for $R_j$,
\begin{align}\label{eq:majorant_norm}
\|W_f\|_p
\le
\bigl(\HH_n^*(p,q)+D_n(p,q)\bigr)\sum_{j=0}^n\|h_j\|_p
\lesssim_{n,p,r}
\|f\|_p.
\end{align}

By \Corref{cor:half_ray_estimates} and \Thmref{thm:directional_bounds}, there is a measurable set $X_f\subseteq\R^n$ of full measure independent of $g$.
For every $x \in X_f$, we have $W_f(x) < \infty$, and for $0 \le j \le n$ and any $\varepsilon > 0$,
\begin{align}\label{eq:half_ray_limits}
\|U_\varepsilon h_j(x,\cdot)\|_q < \infty, \qquad \lim_{L\to\infty}\|U_L h_j(x,\cdot)\|_q = 0.
\end{align}
Retaining the notation $\G_{h_j}$ from \Secref{ssec:directional_hilbert_transforms}, by Fubini's theorem we may require that, for every $x \in X_f$,
\begin{align*}
\sigma\biggl(\Bigl\{\theta : (x,\theta) \notin \bigcap_{j=0}^n \G_{h_j}\Bigr\}\biggr) = 0.
\end{align*}
For every direction in this common set of directions, the restriction of each function to the corresponding line belongs to $L^p$, the principal values all exist, and the truncated integrals are continuous with respect to the truncation radius at every positive radius. Using the one-dimensional differentiation theorem on the line $z + \R\theta$ ($z \in \theta^\perp$) and Fubini's theorem, we may further require that, for all the above $(x,\theta)$ and all $j$,
\begin{align}\label{eq:line_differentiation}
\lim_{a\to 0^+}\frac{1}{2a}\int_{-a}^a |h_j(x-v\theta)-h_j(x)|\,\dd v = 0.
\end{align}
On each line where the restriction of the function is locally integrable, the above average is continuous with respect to the radius $a > 0$. Therefore, in \eqref{eq:line_differentiation} it suffices to consider rational radii, and this condition is measurable in $(x,\theta)$.

By \eqref{eq:half_ray_limits} and \eqref{eq:polar_absolute}, for every $x \in X_f$, any $g \in L^r(\Sph)$, and any $\varepsilon > 0$, all the truncated integrals $T_{g,\varepsilon}h_j(x)$ converge absolutely.

\begin{lemma}\label{lem:truncation_remainder}
Let $g\in\E_r^+$, $0\le j\le n$ and $h\in\{h_0,\ldots,h_n\}$.
For each $x\in X_f$ and $\varepsilon>0$,
\begin{align}\label{eq:remainder_bound}
\int_{\R^n}|D_{j,g,\varepsilon}(y)h(x-y)|\,\dd y\le C_{n,r}\|g\|_r\|M_\cdot h(x)\|_q.
\end{align}
In particular, $(D_{j,g,\varepsilon}*h)(x)$ is a continuous linear functional of $g$ on $\E_r^+$.
\end{lemma}

\begin{proof}
For $0<u\le4$, the radial weight $u^n/(1+u)^{n+3}$ is bounded and
\begin{align*}
\int_0^4|h(x-\varepsilon u\theta)|\,\dd u=\varepsilon^{-1}\int_0^{4\varepsilon}|h(x-v\theta)|\,\dd v\le8M_\theta h(x).
\end{align*}
For $2^k<u\le2^{k+1}$, $k\ge2$, the weight is at most $2^{-3k}$. Hence
\begin{align*}
\int_{2^k}^{2^{k+1}}\frac{u^n|h(x-\varepsilon u\theta)|}{(1+u)^{n+3}}\,\dd u &\le \frac{2^{-3k}}{\varepsilon} \int_{-2^{k+1}\varepsilon}^{2^{k+1}\varepsilon}|h(x-v\theta)|\,\dd v \le C2^{-2k}M_\theta h(x).
\end{align*}
By \eqref{eq:remainder_kernel} and the change of variables $y=\varepsilon u\theta$,
\begin{align}\label{eq:polar_remainder}
\begin{aligned}
\int_{\R^n}|D_{j,g,\varepsilon}(y)h(x-y)|\,\dd y
&\lesssim_n
\int_{\Sph}N_g(\theta)\int_0^\infty\frac{u^n|h(x-\varepsilon u\theta)|}{(1+u)^{n+3}}\,\dd u\,\dd\sigma(\theta)
\\&\lesssim_n
\int_{\Sph}N_g(\theta)M_\theta h(x)\,\dd\sigma(\theta)
\\&\lesssim_n
\|N_g\|_r\|M_\cdot h(x)\|_q
\\&\lesssim_{n,r}
\|g\|_r\|M_\cdot h(x)\|_q,
\end{aligned}
\end{align}
where the second inequality sums the two radial estimates and the last two use H\"older's inequality and \eqref{eq:envelope_norm}. This gives \eqref{eq:remainder_bound}. Linearity follows from \eqref{eqdf:remainder_kernels}.
\end{proof}

\begin{proposition}\label{pro:uniform_identity}
For every $x\in X_f$, every $\varepsilon>0$ and every $g\in\E_r^+$,
\begin{align}\label{eq:uniform_identity}
T_{g,\varepsilon}f(x)+\sum_{j=1}^n T_{P_jg,\varepsilon}h_j(x)=\sum_{j=0}^n(D_{j,g,\varepsilon}*h_j)(x).
\end{align}
\end{proposition}

\begin{proof}
Fix $x\in X_f$ and $\varepsilon>0$. By \eqref{eq:polar_absolute}, \eqref{eq:angular_riesz_limit} and \eqref{eq:remainder_bound},
\begin{align*}
|T_{g,\varepsilon}f(x)|+\sum_{j=1}^n|T_{P_jg,\varepsilon}h_j(x)|
&\lesssim_{n,r}
\|g\|_r\sum_{j=0}^n\|U_\varepsilon h_j(x,\cdot)\|_q,
\\\sum_{j=0}^n|(D_{j,g,\varepsilon}*h_j)(x)|
&\lesssim_{n,r}
\|g\|_r\sum_{j=0}^n\|M_\cdot h_j(x)\|_q.
\end{align*}
Hence both sides of \eqref{eq:uniform_identity} are continuous in $g$ on $\E_r^+$. For $g\in\E_r^+$, define
\begin{align*}
g_m\coloneqq g\ind_{\{|g|\le m\}}-\frac{1}{\sigma(\Sph)}\int_{\Sph}g\ind_{\{|g|\le m\}}\,\dd\sigma.
\end{align*}
Since $\int_{\Sph}g\,\dd\sigma=0$, as $m\to\infty$ we have
\begin{align*}
\|g_m-g\|_r\le2\|g\ind_{\{|g|>m\}}\|_r\to0.
\end{align*}
Since $g_m\in\E_r^+\cap\E_{p'}^+$, \Propref{pro:sharp_truncation_identity} applies. The maps $P_j$ and $g\mapsto D_{j,g}$ agree on the intersection, so passing to the limit in \eqref{eq:sharp_truncation_identity} gives \eqref{eq:uniform_identity}.
\end{proof}

For $h=h_j$, $0\le j\le n$, and $t>0$, define
\begin{align*}
L_t h(x,\theta)\coloneqq\sup_{0<a\le t}\frac1{2a}\int_{-a}^a|h(x-v\theta)-h(x)|\,\dd v.
\end{align*}
Rational radii suffice for measurability by continuity of the averages on locally integrable lines. By \eqref{eq:line_differentiation} and the triangle inequality, for each $x\in X_f$ and almost every $\theta$,
\begin{align*}
\lim_{t\to0^+}L_t h(x,\theta)=0,\qquad|h(x)|\le M_\theta h(x),\qquad L_t h(x,\theta)\le2M_\theta h(x).
\end{align*}
Let $A_t(h)(x)\coloneqq\|L_t h(x,\cdot)\|_q$. 
Since $q < \infty$, by the dominated convergence theorem, as $t \to 0^+$,
\begin{align*}
A_t(h)(x) \to 0, \qquad A_t(h)(x) \le 2\|M_\cdot h(x)\|_q.
\end{align*}

For $g \in \E_r^+$, \eqref{eq:remainder_cancellation} yields
\begin{align*}
(D_{j,g,\varepsilon} * h)(x) = \int_{\R^n} D_{j,g,\varepsilon}(y)\bigl(h(x-y) - h(x)\bigr)\,\dd y.
\end{align*}
By \eqref{eq:remainder_bound} and $D_{j,g,\varepsilon} \in L^1$, the above integral converges absolutely. When $0 < \varepsilon < \tau$, apply the first inequality in \eqref{eq:polar_remainder} to the difference $h(x-y) - h(x)$.
On $0<u\le4$,
\begin{align*}
\int_0^4|h(x-\varepsilon u\theta)-h(x)|\,\dd u\le8L_{4\tau}h(x,\theta).
\end{align*}
For $2^k<u\le2^{k+1}$ and $k\ge2$,
\begin{align*}
\int_{2^k}^{2^{k+1}}\frac{u^n|h(x-\varepsilon u\theta)-h(x)|}{(1+u)^{n+3}}\,\dd u &\le \frac{2^{-3k}}{\varepsilon} \int_{-2^{k+1}\varepsilon}^{2^{k+1}\varepsilon}|h(x-v\theta)-h(x)|\,\dd v \le C2^{-2k}L_{2^{k+1}\tau}h(x,\theta).
\end{align*}
Define
\begin{align*}
B_\tau(h)(x)\coloneqq A_{4\tau}(h)(x)+\sum_{k\ge2}2^{-2k}A_{2^{k+1}\tau}(h)(x).
\end{align*}
Summing the radial bounds and using H\"older's inequality and \eqref{eq:envelope_norm} yields
\begin{align}\label{eq:small_truncations}
\sup_{0<\varepsilon<\tau}|(D_{j,g,\varepsilon}*h)(x)|\lesssim_{n,r}\|g\|_r B_\tau(h)(x).
\end{align}
Since $A_t(h)(x) \to 0$ as $t \to 0^+$ and $\sum_{k \ge 2} 2^{-2k} < \infty$, applying the dominated convergence theorem to the series yields
\begin{align}\label{eq:remainder_limits}
\lim_{\tau \to 0^+} B_\tau(h)(x) = 0, \qquad B_\tau(h)(x) \lesssim \|M_\cdot h(x)\|_q.
\end{align}

For the directional Hilbert transform, define
\begin{align*}
C_\tau(h)(x) \coloneqq \Bigl\|\sup_{0 < \varepsilon < \tau} |H_{\theta,\varepsilon}h(x) - H_\theta h(x)|\Bigr\|_q.
\end{align*}
By the continuity with respect to $\varepsilon$ in \Thmref{thm:directional_bounds}, it suffices to take the supremum over rational radii. For each $x \in X_f$ and almost every $\theta$, as $\tau \to 0^+$ the above supremum tends to zero and is bounded above by $2H_\theta^* h(x)$. By the dominated convergence theorem, we obtain
\begin{align}\label{eq:oscillation_limits}
\lim_{\tau \to 0^+} C_\tau(h)(x) = 0, \qquad C_\tau(h)(x) \le 2\|H_\cdot^* h(x)\|_q.
\end{align}
Now let $g \in L^r(\Sph)$ have zero mean, and denote
\begin{align*}
g^\pm(\theta) \coloneqq \frac{1}{2}(g(\theta) \pm g(-\theta)).
\end{align*}
Then $\|g^\pm\|_r \le \|g\|_r$, and $g^+ \in \E_r^+$. Let $g_0 \coloneqq g^-$, and for $1 \le j \le n$, let $g_j \coloneqq -P_j g^+$. By \Lemref{lem:riesz_angular_map}, each $g_j$ is an odd function and $\|g_j\|_r \le C_{n,r}\|g\|_r$. For $x \in X_f$, define
\begin{align}\label{eqdf:principal_value_formula}
\mathcal T_x(g) \coloneqq \frac{\pi}{2}\sum_{j=0}^n \int_{\Sph} g_j(\theta)H_\theta h_j(x)\,\dd\sigma(\theta).
\end{align}
Since $|H_\theta h_j| \le H_\theta^* h_j$, by H\"older's inequality the above integral converges absolutely, and
\begin{align}\label{eq:angular_pv_bound}
|\mathcal T_x(g)| \le \frac{\pi}{2}\sum_{j=0}^n \|g_j\|_r\|H_\cdot^* h_j(x)\|_q \lesssim_{n,r} \|g\|_r W_f(x).
\end{align}
Applying \eqref{eq:uniform_identity} to $g^+$ and \eqref{eq:odd_rotation} to $g^-$ and each $P_j g^+$, for every $\varepsilon > 0$ we obtain
\begin{align*}
T_{g,\varepsilon}f(x) = \frac{\pi}{2}\sum_{j=0}^n \int_{\Sph} g_j(\theta)H_{\theta,\varepsilon}h_j(x)\,\dd\sigma(\theta) + \sum_{j=0}^n (D_{j,g^+,\varepsilon} * h_j)(x).
\end{align*}
Subtracting \eqref{eqdf:principal_value_formula} gives
\begin{align*}
T_{g,\varepsilon}f(x)-\mathcal T_x(g)=\frac\pi2\sum_{j=0}^n\int_{\Sph}g_j(\theta)(H_{\theta,\varepsilon}-H_\theta)h_j(x)\,\dd\sigma(\theta)+\sum_{j=0}^n(D_{j,g^+,\varepsilon}*h_j)(x).
\end{align*}
For $\tau>0$, define
\begin{align}\label{eqdf:truncation_error}
E_\tau\coloneqq C_{n,r}\sum_{j=0}^n\bigl(B_\tau(h_j)+C_\tau(h_j)\bigr).
\end{align}
Extend $E_\tau$ by zero off $X_f$. The countable suprema over rational radii, parameter integration and the series defining $B_\tau$ give measurability.
By Hölder's inequality and \eqref{eq:small_truncations}, we obtain
\begin{align}\label{eq:principal_value_error}
\sup_{0<\varepsilon<\tau} |T_{g,\varepsilon}f(x)-\mathcal{T}_x(g)|
&\le \frac{\pi}{2}\sum_{j=0}^n \|g_j\|_r C_\tau(h_j)(x)+C_{n,r}\|g^+\|_r \sum_{j=0}^n B_\tau(h_j)(x)\notag\\
&\le \|g\|_r E_\tau(x)\notag\\
&\le C_{n,r}\|g\|_r W_f(x),
\end{align}
where the second inequality uses $\|g_j\|_r \le C_{n,r}\|g\|_r$ and \eqref{eqdf:truncation_error}, and the last inequality uses \eqref{eq:remainder_limits} and \eqref{eq:oscillation_limits}. By \eqref{eq:majorant_norm}, for any $\tau>0$, we have
\begin{align}\label{eq:uniform_error}
E_\tau(x)\le C_{n,r}W_f(x),\qquad \|E_\tau\|_p\le C_{n,p,r}\|f\|_p.
\end{align}
By \eqref{eq:remainder_limits} and \eqref{eq:oscillation_limits}, $E_\tau(x)\to 0$ on $X_f$. Combining this with \eqref{eq:uniform_error} and applying the dominated convergence theorem yields
\begin{align}\label{eq:error_limits}
\lim_{\tau\to0^+} E_\tau(x)=0,\qquad \lim_{\tau\to0^+}\|E_\tau\|_p=0.
\end{align}
Choose a Borel measurable representative of $\Omega$. By the measurability of integrals depending on a parameter, the set of points $x$ satisfying $\|\Omega(x,\cdot)\|_r>\mx{\Omega}{\infty}{r}$ or having a nonzero mean of the cross-section $\Omega(x,\cdot)$ is measurable. By \eqref{eqdf:kernel_norm} and \eqref{eq:kernel_conditions}, this set is a null set. Set these cross-sections to zero. For $x\in X_f$, write $g_x\coloneqq\Omega(x,\cdot)$. Then $\|g_x\|_r\le\mx{\Omega}{\infty}{r}$.
By \eqref{eq:polar_absolute}, for any $\varepsilon>0$, the integral in \eqref{eqdf:truncated_operator} converges absolutely, and $T_{\Omega,\varepsilon}f(x)=T_{g_x,\varepsilon}f(x)$. Taking $g=g_x$ in \eqref{eq:principal_value_error} and then using \eqref{eq:error_limits} yields $T_\Omega f(x)=\mathcal{T}_x(g_x)$. Therefore, by \eqref{eq:angular_pv_bound} we obtain
\begin{align}\label{eq:variable_pv_bound}
|T_\Omega f(x)|\le C_{n,r}\mx{\Omega}{\infty}{r}W_f(x).
\end{align}
For each $\varepsilon>0$, by the measurability of the parameter-dependent integral in \eqref{eqdf:truncated_operator}, $T_{\Omega,\varepsilon}f$ is a measurable function on $X_f$. Extend it by zero outside $X_f$.
For fixed $x\in X_f$ and $\varepsilon_0>0$, the integrands for $\varepsilon>\varepsilon_0/2$ are bounded in modulus by
\begin{align*}
\ind_{\{|y|>\varepsilon_0/2\}}|K_{g_x}(y)f(x-y)|,
\end{align*}
which is integrable by \eqref{eq:polar_absolute}. Since $\{|y|=\varepsilon_0\}$ is null, dominated convergence gives
\begin{align}\label{eq:truncation_continuity}
\lim_{\varepsilon\to\varepsilon_0}T_{\Omega,\varepsilon}f(x)=T_{\Omega,\varepsilon_0}f(x).
\end{align}
By \eqref{eq:truncation_continuity}, for every open interval $I\subseteq(0,\infty)$ and every $c\in\mathbb C$,
\begin{align}\label{eq:radius_suprema}
\sup_{\varepsilon\in I}|T_{\Omega,\varepsilon}f(x)-c|=\sup_{\varepsilon\in I\cap\mathbb Q}|T_{\Omega,\varepsilon}f(x)-c|.
\end{align}
Therefore, $T_\Omega f = \lim_{m \to \infty} T_{\Omega,1/m}f$ is measurable. Taking $I = (0,\infty)$ and $c = 0$ in \eqref{eq:radius_suprema} yields the measurable function
\begin{align*}
T_\Omega^* f(x) = \sup_{\varepsilon \in \mathbb Q,\ \varepsilon > 0} |T_{\Omega,\varepsilon}f(x)|.
\end{align*}

Let $\Omega_1$ and $\Omega_2$ be two representatives of $\Omega$ that are equal almost everywhere. By Fubini's theorem and the change to polar coordinates, for almost every $x$ and almost every $y$,
\begin{align*}
\Omega_1(x,y/|y|) = \Omega_2(x,y/|y|).
\end{align*}
If $f_1 = f_2$ almost everywhere, then for each fixed $x$, $f_1(x-y) = f_2(x-y)$ for almost every $y$. Therefore, on the same set of full measure, the corresponding truncated integrals coincide for all truncation radii. Hence both operators are well-defined on equivalence classes.

Taking the $L^p$ norm of both sides of \eqref{eq:variable_pv_bound} and using \eqref{eq:majorant_norm} yields \eqref{eq:principal_value_bound}. Taking $c = T_\Omega f(x)$ and $c = 0$, respectively, in \eqref{eq:radius_suprema} shows that both suprema in \eqref{eq:truncation_limits} are measurable functions. As $\tau \to 0^+$, \eqref{eq:principal_value_error} and \eqref{eq:error_limits} yield
\begin{align*}
\Bigl\|\sup_{0 < \varepsilon < \tau} |T_{\Omega,\varepsilon}f - T_\Omega f|\Bigr\|_p \le \mx{\Omega}{\infty}{r}\|E_\tau\|_p \to 0.
\end{align*}

By \eqref{eq:polar_absolute}, the monotonicity of $U_\varepsilon f$ with respect to $\varepsilon$, and \eqref{eq:half_ray_limits}, for every $x \in X_f$, as $L \to \infty$,
\begin{align*}
\sup_{\varepsilon > L} |T_{\Omega,\varepsilon}f(x)| \le \mx{\Omega}{\infty}{r}\|U_L f(x,\cdot)\|_q \to 0.
\end{align*}
By \eqref{eq:principal_value_error} with $\tau=2\varepsilon$, \eqref{eq:uniform_error} and \eqref{eq:variable_pv_bound},
\begin{align*}
|T_{\Omega,\varepsilon}f(x)|\le|T_\Omega f(x)|+\mx{\Omega}{\infty}{r}E_{2\varepsilon}(x)\le C_{n,r}\mx{\Omega}{\infty}{r}W_f(x).
\end{align*}
By \eqref{eq:majorant_norm}, $W_f\in L^p$. Hence dominated convergence gives, as $L\to\infty$,
\begin{align*}
\Bigl\|\sup_{\varepsilon>L}|T_{\Omega,\varepsilon}f|\Bigr\|_p\to0,
\end{align*}
completing the proof of \eqref{eq:truncation_limits}.

For $r=\infty$, we have $p'>\max\{dp'/n,1\}$ and
\begin{align}\label{eq:bounded_kernel}
A_{p'}(\Omega)\le\sigma(\Sph)^{1/p'}A_\infty(\Omega).
\end{align}
Applying the case $r=p'$ gives the pointwise conclusions, \eqref{eq:principal_value_bound} and \eqref{eq:truncation_limits}.

Taking limits on a common set of full measure for $f,h$ and $af+bh$ gives
\begin{align*}
T_\Omega(af+bh)=aT_\Omega f+bT_\Omega h.
\end{align*}
By \eqref{eq:principal_value_bound} and density, $T_\Omega$ is the unique continuous extension of its restriction to $C_c^\infty(\R^n)$. 
\hfill\qedsymbol

\subsection{Proof of \Thmref{thm:maximal_truncation}}\label{ssec:maximal_truncation}~~

Let $1 < r < \infty$. For $x \in X_f$ and $\tau > 0$, taking $g = g_x$ in \eqref{eq:principal_value_error} yields
\begin{align*}
\sup_{0<\varepsilon<\tau} |T_{\Omega,\varepsilon}f(x)| \le |T_\Omega f(x)| + \mx{\Omega}{\infty}{r} E_\tau(x).
\end{align*}
By \eqref{eq:radius_suprema}, the above supremum is a measurable function. From \eqref{eq:principal_value_bound} and \eqref{eq:uniform_error}, we obtain
\begin{align*}
\Bigl\| \sup_{0<\varepsilon<\tau} |T_{\Omega,\varepsilon}f| \Bigr\|_p \le \|T_\Omega f\|_p + \mx{\Omega}{\infty}{r}\|E_\tau\|_p \le C_{n,p,r}\mx{\Omega}{\infty}{r}\|f\|_p.
\end{align*}
As $\tau \to \infty$, the above supremum increases monotonically and tends to $T_\Omega^* f$.
Monotone convergence gives \eqref{eq:maximal_bound}. For $r=\infty$, use \eqref{eq:bounded_kernel} and the case $r=p'$.

Linearity of the truncations gives absolute homogeneity and subadditivity of $T_\Omega^*$.
On a common set of full measure for $f,h,f-h\in L^p$,
\begin{align*}
|T_\Omega^*f-T_\Omega^*h|\le T_\Omega^*(f-h).
\end{align*}
By \eqref{eq:maximal_bound} and density, $T_\Omega^*$ is the unique continuous extension from $C_c^\infty(\R^n)$. \hfill\qedsymbol

\subsection{Sharpness and endpoint remarks}\label{ssec:kernel_sharpness}~~

Suppose $1<p<n$ and $1<r\le dp'/n$.
We modify the examples in \pubcite{p.~306}{CZ} and \pubcite{p.~200}{CDR} as follows.

Take a nonnegative, nonzero function $f \in C_c^\infty(\R^n)$ whose support is contained in $B(0,1)$. When $R \coloneqq |x| > 10$, let
\begin{align*}
C_x^\pm \coloneqq \{\theta \in \Sph : |\theta \mp x/R| < 4/R\}, \qquad
\Omega(x,\theta) \coloneqq R^{d/r}\bigl(\ind_{C_x^+}(\theta) - \ind_{C_x^-}(\theta)\bigr).
\end{align*}
When $|x| \le 10$, set $\Omega(x,\theta) = 0$. The two spherical caps $C_x^\pm$ are disjoint and have equal measure, satisfying $\sigma(C_x^\pm) \eqsim_n R^{-d}$. The kernel $\Omega$ is jointly measurable in $(x,\theta)$ and is odd in $\theta$, and hence satisfies the cancellation condition \eqref{eq:kernel_conditions}.
For $R>10$,
\begin{align*}
\|\Omega(x,\cdot)\|_r^r=2R^d\sigma(C_x^+)\le C_n.
\end{align*}
Thus $\mx{\Omega}{\infty}{r}<\infty$. For $z\in B(0,1)$,
\begin{align*}
\left|\frac{x-z}{|x-z|}-x/R\right|\le\frac{2|z|}{R-|z|}<\frac4R,\qquad R-1<|x-z|<R+1.
\end{align*}
Hence $(x-z)/|x-z|\in C_x^+$. For $0<\varepsilon<R-1$, the integral is independent of $\varepsilon$ and
\begin{align*}
T_{\Omega,\varepsilon}f(x) &= R^{d/r}\int_{B(0,1)}|x-z|^{-n}f(z)\,\dd z \ge c_n R^{-n+d/r}\int_{\R^n}f(z)\,\dd z.
\end{align*}
For $R>10$, the integrand is nonnegative and $|x-z|>R-1$ on the support of $f$. Hence
\begin{align*}
T_\Omega^* f(x)=T_\Omega f(x)\le R^{d/r}(R-1)^{-n}\|f\|_1.
\end{align*}
Since $p(n-d/r)\le n$, polar coordinates give
\begin{align*}
\|T_\Omega^*f\|_p^p &\ge \|T_\Omega f\|_p^p \ge c_{n,p,f}\int_{10}^\infty R^{n-1-p(n-d/r)}\,\dd R = \infty.
\end{align*}
At $r=dp'/n$, the two pointwise bounds give logarithmic divergence for both integrals.

At $r=1$, Weiss and Zygmund \cite{WeissZygmund} constructed a mean-zero convolution kernel in $L^1(\Sph)$ and a continuous $f\in L^1\cap L^\infty(\R^n)$ such that
\begin{align*}
\limsup_{\varepsilon\to0^+}|T_{\Omega,\varepsilon}f(x)|=\infty
\end{align*}
for almost every $x$. 
Therefore, the principal value fails to exist almost everywhere, and the maximal truncation is infinite almost everywhere. See also Grafakos and Stefanov \pubcite{Theorem~1}{GrafakosStefanov} and the note (i) after Theorem 1.1 of Zheng, Fan, and Jiang \cite{Zheng}.

\textbf{Uniform $L\log L$ condition.}

Zheng, Fan, and Jiang \pubcite{Theorem~1.2}{Zheng} constructed a smooth even kernel with zero mean whose cross-sections have uniformly bounded $L\log L(\Sph)$ norms, but for which the weak-type $(p,p)$ estimate fails for every finite $p$. Their positive result uses
$
\bigl\| \esssup_x |\Omega(x,\cdot)| \bigr\|_r \ge \mx{\Omega}{\infty}{r}.
$
We verify that their counterexample has $\mx{\Omega}{\infty}{r}=\infty$ for every $r>1$.

In the notation of \pubcite{version~2, pp.~12--15}{Zheng}, take a nonnegative, nonzero $\beta\in C_c^\infty((1,2))$. For sufficiently large $k$, the kernels in \pubcite{(3.4)}{Zheng} are given by
\begin{align*}
\widetilde b_k(\theta)\coloneqq\frac{e^k}{k}\beta(e^k|\theta_1|)-\overline q_k,\qquad
b_k\coloneqq\frac{\widetilde b_k}{m_{\widetilde b_k}(e_1)},
\end{align*}
where $\overline q_k=O(k^{-1})$ is the spherical average of the first term and $m_{\widetilde b_k}$ is the multiplier of $T_{\widetilde b_k}$. The limit of $m_{\widetilde b_k}(e_1)$ is positive, so the normalizing factors are bounded above and away from zero. Choose $[a,b]\subseteq(1,2)$ with $\beta\ge c_\beta>0$ on $[a,b]$.
For large $k$, the latitude density is bounded above and below on $ae^{-k}\le|\theta_1|\le be^{-k}$, where $|b_k(\theta)|\ge c_{n,\beta}e^k/k$. Hence for $1<r<\infty$,
\begin{align}\label{eq:kernel_growth}
\|b_k\|_r &\ge c_{n,r,\beta}\frac{e^k}{k}\bigl((b-a)e^{-k}\bigr)^{1/r} \ge c_{n,r,\beta}\frac{e^{k/r'}}{k}.
\end{align}

Suppose $\mx{\Omega}{\infty}{r}<\infty$ for the kernel in \pubcite{(3.9)}{Zheng}. For each nonempty $K_{m,i}$ at depth $m$, take $z_m\coloneqq3me_1$ and $k=k(m,i)$. On $z_m+K_{m,i}$ the section is $m^{-1/4}b_k$. 
The supports of the truncated functions after translation are pairwise disjoint, and the truncated function corresponding to this set is at least $1/2$ on some open neighborhood. On this neighborhood,
\begin{align*}
\|\Omega(x,\cdot)\|_r \ge \frac{1}{2}m^{-1/4}\|b_k\|_r.
\end{align*}
Since this neighborhood has positive measure, \eqref{eq:kernel_growth} implies that for sufficiently large $k$,
\begin{align*}
c_{n,r,\beta}\frac{e^{k/r'}}{k} \le \|b_k\|_r \le 2m^{1/4}\mx{\Omega}{\infty}{r}.
\end{align*}
Taking logarithms of both sides, and using $\log k \le k/(2r') + C_r$, yields $k \le C(1+\log m)$, where $C$ depends only on $n,r,\beta$, and $\mx{\Omega}{\infty}{r}$. Enlarge the constant appropriately so that this estimate also applies to bounded $k$. Denote by $\mathcal{I}_m$ the set of all distinct indices $k(m,i)$ satisfying $K_{m,i} \ne \varnothing$; then
\begin{align*}
\#\mathcal{I}_m \le C(1+\log m).
\end{align*}

By \pubcite{(3.4) and Theorem~1.1(i)}{Zheng}, the operators $T_{b_k}$ are uniformly bounded on $L^2$. Moreover, \pubcite{Lemma~3.2}{Zheng} gives $\|f_m\|_2 \le C\sqrt{m}$, hence
\begin{align*}
\Bigl\| \max_{k \in \mathcal{I}_m} |T_{b_k} f_m| \Bigr\|_2
&\le \Biggl( \sum_{k \in \mathcal{I}_m} \|T_{b_k} f_m\|_2^2 \Biggr)^{1/2} \\
&\lesssim (\#\mathcal{I}_m)^{1/2}\|f_m\|_2 \le C\sqrt{m(1+\log m)}.
\end{align*}
For the untranslated test function $f_m$, by \pubcite{Lemma~3.2}{Zheng} and the selection of compact sets in \pubcite{(3.9)}{Zheng}, the union of the sets $K_{m,i}$ has measure at least $c > 0$, and on $K_{m,i}$ we have
\begin{align*}
|T_{b_{k(m,i)}}f_m| \ge cm.
\end{align*}
Therefore,
\begin{align*}
\Bigl\| \max_{k \in \mathcal{I}_m} |T_{b_k} f_m| \Bigr\|_2 \ge c'm.
\end{align*}
Letting $m \to \infty$ yields a contradiction. Hence, for every finite $r > 1$, we have $\mx{\Omega}{\infty}{r} = \infty$. Since the spherical measure is finite, this conclusion also holds when $r = \infty$.

When $p = 1$, even for a fixed smooth odd kernel, the corresponding operator may fail to be of strong type $(1,1)$. Take $\Omega(x,\theta) = \theta_1$, and take the nonnegative function $f$ used at the beginning of this section. When $x_1 > |x|/2$ and $|x| > 10$,
\begin{align*}
T_\Omega^* f(x) \ge T_\Omega f(x) = \int_{B(0,1)} \frac{x_1-z_1}{|x-z|^{n+1}} f(z)\,\dd z \gtrsim_n |x|^{-n}\|f\|_1.
\end{align*}
The rightmost expression has infinite integral over this conical region.

For mean-zero convolution kernels in $L\log L(\Sph)$, Seeger \pubcite{Proposition in Section~1}{Seeger} and Lai \pubcite{Theorem~1.1}{Lai} proved weak type $(1,1)$ for $T_\Omega$ and $T_\Omega^*$, respectively. For variable kernels, Wang \pubcite{Corollary~5.1}{Wang} obtained weak type $(1,1)$ for $T_\Omega$ for $\Omega\in\mathrm{Din}^r_\beta(\Sph)$ with $0<\beta\le1$ and $r>2(n-1)/n$. For a jointly Borel kernel satisfying a local $L^1$-Dini condition, Zheng, Fan and Jiang \pubcite{Theorem~1.3}{Zheng} proved weighted weak type $(1,1)$ for both operators with $A_1$ weights. They also constructed smooth variable kernels of either parity with $|\Omega|\le1$ for which both weak type estimates fail \pubcite{Theorem~1.4 and the following remark}{Zheng}.

\section{Proofs of \Thmref{thm:directional_bounds} and \Corref{cor:half_ray_estimates}}\label{sec:directional_proof}

The key step in proving \Thmref{thm:directional_bounds} is the estimate for $M_\theta$ at $p = n$ in \Propref{pro:critical_maximal_bound}. The estimates for the remaining exponents follow from interpolation and Jensen's inequality. Subsequently, we extend these estimates to $H_\theta$ and $H_\theta^*$, and prove \Corref{cor:half_ray_estimates}.

\subsection{The critical maximal estimate}\label{ssec:critical_maximal_estimate}~~

Fix $\theta$, and write $x = z + t\theta$, where $z \in \theta^\perp$. By the one-dimensional Hardy--Littlewood maximal function theorem, we obtain
\begin{align*}
\int_{\R^n} |M_\theta f(x)|^p \,\dd x \le C_p \int_{\theta^\perp} \int_{\R} |f(z + t\theta)|^p \,\dd t\,\dd z = C_p\|f\|_p^p.
\end{align*}
The above averages are jointly measurable in all variables, and on each line where the restriction of $f$ is locally integrable, the average is continuous with respect to the radius. Therefore, taking the supremum only over positive rational radii yields a measurable representative. When $1 \le q \le p$, using Hölder's inequality on the sphere $\Sph$ and Fubini's theorem, we obtain
\begin{align*}
\mx{M_\theta f}{p}{q} \le \sigma(\Sph)^{1/q-1/p}\mx{M_\theta f}{p}{p} \lesssim_{n,p,q} \|f\|_p.
\end{align*}
Therefore,
\begin{align}\label{eq:low_exponent_bound}
D_n(p,q) \le C_{n,p,q}.
\end{align}
We will use the strong-type maximal inequality and Fourier transform estimates in \cite{Grafakos}.

By \eqref{eq:nikodym_growth}, for any $\eta > 0$, we have $\Gamma_n(\eta) < \infty$. We next consider the case $p = n$ and $q > n$.
\begin{proposition}\label{pro:critical_maximal_bound}
For $n<q<\infty$ and $\lambda\coloneqq 1-n/q$ one has
\begin{align}\label{eq:critical_maximal_bound}
D_n(n,q)\le C_n q^{\lambda/n}\Gamma_n(1/(2q))^\lambda.
\end{align}
In particular, \eqref{eq:nikodym_growth} implies boundedness for every $1\le q<\infty$ at $p=n$.
\end{proposition}

\begin{proof}
At scale $2^k$ we group the frequencies into bands $2^a\le2^k|\xi|\le2^{b+1}$. The two estimates for a single band will give decay in $a$ and a factor depending on the Nikodym norm at width $2^{-b-1}$.

Choose a fixed nonnegative $\phi\in C_c^\infty(\R)$, supported in $[-1,1]$, with a positive lower bound on $[-1/2,1/2]$. For $k\in\mathbb Z$, let
\begin{align*}
B_{k,\theta}f(x)\coloneqq\int_\R\phi(t)f(x-2^kt\theta)\,\dd t.
\end{align*}
For $2^{k-2}<a\le2^{k-1}$ the lower bound for $\phi$ gives
\begin{align*}
\frac{1}{2a}\int_{-a}^a |f(x-u\theta)|\,\dd u\le C2^{-k}\int_{\R}\phi(2^{-k}u)|f(x-u\theta)|\,\dd u=C B_{k,\theta}|f|(x).
\end{align*}
\begin{align}\label{eq:smooth_averages}
M_\theta f(x)\le C\sup_{k\in\mathbb Z} B_{k,\theta}|f|(x).
\end{align}
It suffices to estimate $\sup_k|B_{k,\theta}g|$ and then take $g=|f|$.

First let $f$ be a Schwartz function. Choose a smooth radial function $\chi$ supported in $B(0,2)$ and equal to one on $B(0,1)$. For $l\in\mathbb Z$, define
\begin{align*}
\widehat{S_l f}(\xi)\coloneqq\chi(2^{-l}\xi)\widehat f(\xi).
\end{align*}
The convolution kernel of $S_l$ is $2^{ln}\check{\chi}(2^l y)$. We have
\begin{align*}
\widehat{B_{k,\theta}f}(\xi) = \widehat{\phi}(2^k\theta\cdot\xi)\widehat{f}(\xi).
\end{align*}
After scaling a line segment of length $2^k$ to unit length, the truncation operator $S_{j-k}$ corresponds to a tube width of $2^{-j}$.

\textbf{Averages over tubes.}

For any $h > 0$, retain the definition of $N_h$ using all unit line segments passing through a given point, where $V_h = \kappa_d h^d + \kappa_n h^n$. When $0 < \delta \le 1$ and $h \ge \delta$,
\begin{align}\label{eq:tube_comparison}
N_h f(x) \lesssim_n \frac{1}{|B(0,3h)|}\int_{B(0,3h)} N_\delta f(x+w)\,\dd w.
\end{align}
Fix a unit line segment $I$ passing through $x$. For $y \in T_h(I)$, choose $z \in I$ such that $|y-z| < h$. The length of the interval $I \cap B(z,h/2)$ is at least $\min(h,1)/2$. For any $z' \in I \cap B(z,h/2)$ and any vector $v \in B(0,\delta)$ perpendicular to $I$, the translation vector $w \coloneqq y - z' + v$ satisfies
\begin{align*}
|w| < h + h/2 + \delta \le 5h/2, \qquad y - (z'+w) = -v.
\end{align*}
In orthogonal coordinates, the absolute value of the Jacobian determinant of the map $(z',v) \mapsto w$ is $1$. Therefore,
\begin{align*}
|\{w \in B(0,3h) : y \in T_\delta(I+w)\}| \ge \tfrac12\kappa_d\delta^d\min(h,1).
\end{align*}

Multiplying both sides of the above inequality by $|f(y)|$ and integrating over $T_h(I)$, and then using Tonelli's theorem and $x+w \in I+w$, we obtain
\begin{align*}
\tfrac12\kappa_d\delta^d\min(h,1)\int_{T_h(I)} |f(y)|\,\dd y &\le \int_{B(0,3h)}\int_{T_\delta(I+w)} |f(y)|\,\dd y\,\dd w \le V_\delta \int_{B(0,3h)} N_\delta f(x+w)\,\dd w.
\end{align*}
By the exact volume formula for a tube capped by hemispheres at both ends, when $0 < \delta \le 1$ and $h > 0$,
\begin{align*}
V_\delta \eqsim_n \delta^d, \qquad \min(h,1)V_h \eqsim_n h^n.
\end{align*}
Dividing both sides by $\tfrac12\kappa_d\delta^d\min(h,1)V_h$, and then taking the supremum over $I$, yields \eqref{eq:tube_comparison}.

For $\delta\le h\le1$, Young's inequality in \eqref{eq:tube_comparison} gives
\begin{align}\label{eq:width_comparison}
G_n(h)\le C_nG_n(\delta).
\end{align}
Fix $0<\delta\le1$. Since $T_\delta(I)\subseteq B(x,2)$ whenever $x\in I$, we have $N_\delta f\le C_n\delta^{-d}M_n f$, where $M_n$ is the centered ball maximal operator. For $f=\ind_{B(0,3)}$ we have $N_\delta f=1$ on $B(0,1)$. Therefore
\begin{align}\label{eq:nikodym_lower_bound}
c_n\le G_n(\delta)\lesssim_n\delta^{-d},\qquad\Gamma_n(\eta)\ge G_n(1)\ge c_n.
\end{align}

The kernel of $B_{k,\theta}S_{j-k}$ is
\begin{align*}
2^{(j-k)n}\int_\R\phi(t)\check\chi\big(2^{j-k}y-2^jt\theta\big)\,\dd t.
\end{align*}
For $j=-1$ or $j=0$, the support of $\phi$ and the rapid decay of $\check\chi$ bound this kernel in modulus by
\begin{align*}
C_n2^{-kn}(1+2^{-k}|y|)^{-n-2}.
\end{align*}
For $j=-1,0$, decompose $\R^n$ into $|y|<2^k$ and the annuli $2^{k+m-1}\le|y|<2^{k+m}$, $m\ge1$. Then
\begin{align*}
|B_{k,\theta}S_{j-k}f(x)| &\lesssim_n \sum_{m\ge0}2^{-kn-m(n+2)}\int_{|y|<2^{k+m}}|f(x-y)|\,\dd y \lesssim_n \sum_{m\ge0}2^{-2m}M_n f(x) \lesssim_n M_n f(x).
\end{align*}
Taking the supremum over $k,\theta$ yields
\begin{align}\label{eq:low_frequency}
\sup_{k,\theta}|B_{k,\theta}S_{j-k}f|\le C_n M_n f.
\end{align}

\par\smallskip\noindent\textbf{High-frequency averages.}\par\nobreak

For $k=0$ and $j\ge1$, write $R\coloneqq 2^j$ and $D(y)\coloneqq \dist(y,[-1,1]\theta)$. The kernel of $B_{0,\theta}S_j$ is
\begin{align*}
K_{R,\theta}(y)\coloneqq R^n\int_\R\phi(t)\check\chi(R(y-t\theta))\,\dd t.
\end{align*}
On the support of $\phi$,
\begin{align*}
|y-t\theta|\ge\max\{D(y),|y\cdot\theta-t|\}.
\end{align*}
By the decay of $\check\chi$ of order $n+4$,
\begin{align}\label{eq:kernel_decay}
|K_{R,\theta}(y)| &\lesssim_n R^n(1+RD(y))^{-n-2}\int_\R(1+R|y\cdot\theta-t|)^{-2}\,\dd t \lesssim_n R^d(1+RD(y))^{-n-2},
\end{align}
where the integral in $t$ equals $2/R$.

For $m\ge0$, set $h_m\coloneqq 2^m/R$. Decompose $\R^n$ into $\{D<h_0\}$ and $\{h_{m-1}\le D<h_m\}$ for $m\ge1$.
Using \eqref{eq:kernel_decay} on each region and covering $x+[-1,1]\theta$ by the unit segments $x+[-1,0]\theta$ and $x+[0,1]\theta$, we obtain
\begin{align}\label{eq:pointwise_bound}
\begin{aligned}
\sup_\theta|B_{0,\theta}S_jg(x)|
&\lesssim_n
\sum_{m\ge0}2^{-m(n+2)}R^dV_{h_m}N_{h_m}g(x)
\\&\lesssim_n
\sum_{m\ge0}2^{-2m}N_{h_m}g(x)
\\&\lesssim_n
M_n(N_{R^{-1}}g)(x),
\end{aligned}
\end{align}
where the second inequality uses $2^{-m(n+2)}R^dV_{h_m}=2^{-3m}(\kappa_d+\kappa_n2^m/R)$ and the last follows from \eqref{eq:tube_comparison} with $\delta=R^{-1}\le h_m$ and $\sum_{m\ge0}2^{-2m}<\infty$.

For $g_k(u)\coloneqq g(2^ku)$, a change of variables gives
\begin{align*}
B_{k,\theta}S_{j-k}g(2^ku)=B_{0,\theta}S_jg_k(u).
\end{align*}
From \eqref{eq:pointwise_bound} and the $L^n$ boundedness of $M_n$, we obtain
\begin{align}\label{eq:angular_supremum}
\begin{aligned}
\mx{B_{k,\theta}S_{j-k}g}{n}{\infty}
&= 2^k\mx{B_{0,\theta}S_jg_k}{n}{\infty} \\
&\lesssim_n 2^k\|M_n(N_{2^{-j}}g_k)\|_n \\
&\lesssim_n 2^k G_n(2^{-j})\|g_k\|_n \\
&= G_n(2^{-j})\|g\|_n,
\end{aligned}
\end{align}
where $\|g_k\|_n = 2^{-k}\|g\|_n$.

\noindent\textbf{Frequency bands.}

For integers $0 \le a < b$, let $L \coloneqq b - a$, and define
\begin{align*}
U_{k,a,b} \coloneqq (S_{b-k} - S_{a-k})f.
\end{align*}
The Fourier transform of $U_{k,a,b}$ can be nonzero only on the region $2^a \le 2^k|\xi| \le 2^{b+1}$.
For fixed $\xi\ne0$ there are at most $L+2$ such integers $k$.
By Plancherel and Tonelli,
\begin{align}\label{eq:band_overlap_l2}
\sum_k\|U_{k,a,b}\|_2^2 &= (2\pi)^{-n}\int_{\R^n}\sum_k |\chi(2^{k-b}\xi)-\chi(2^{k-a}\xi)|^2 |\widehat f(\xi)|^2\,\dd\xi \lesssim_n L\|f\|_2^2.
\end{align}
For a finite set of integers $k$, the map $f\mapsto(U_{k,a,b})_k$ is linear into functions on $\R^n\times\mathbb Z$ with counting measure in $k$.
Interpolating \eqref{eq:band_overlap_l2} with the estimate $\sup_k \|U_{k,a,b}\|_\infty \le 2\|\check\chi\|_1\|f\|_\infty$, and then using the monotone convergence theorem, we obtain
\begin{align}\label{eq:band_overlap}
\biggl(\sum_k \|U_{k,a,b}\|_n^n\biggr)^{1/n} \lesssim_n L^{1/n}\|f\|_n.
\end{align}

\noindent\textbf{Estimate for a single frequency band.}

Let $V_k \coloneqq B_{k,\theta}U_{k,a,b}$, and define
\begin{align*}
T_k g \coloneqq B_{k,\theta}(S_{b+1-k} - S_{a-1-k})g.
\end{align*}
After enlarging the frequency band, both estimates below can be carried out for the same linear operator $T_k$. On the support of $\widehat U_{k,a,b}$, the multiplier of $S_{b+1-k}$ is identically equal to $1$, while the multiplier of $S_{a-1-k}$ is identically equal to $0$. Therefore,
\begin{align*}
V_k = T_k U_{k,a,b}.
\end{align*}
Taking $j = b+1$ in \eqref{eq:angular_supremum}, and when $a \ge 2$, also taking $j = a-1$. In the latter case, \eqref{eq:width_comparison} gives $G_n(2^{1-a}) \lesssim_n G_n(2^{-b-1})$. When $a = 0,1$, use \eqref{eq:low_frequency} and \eqref{eq:nikodym_lower_bound}. Therefore,
\begin{align}\label{eq:band_supremum}
\mx{T_kg}{n}{\infty} \le C_n G_n(2^{-b-1})\|g\|_n.
\end{align}

For a unit vector $e$ and $T \ge 1$, we have
\begin{align}\label{eq:spherical_fourier}
\int_{\Sph} |\widehat\phi(T\theta\cdot e)|^2 \,\dd\sigma(\theta) \le C_n T^{-1}.
\end{align}
Let $v \coloneqq \theta\cdot e$; then the integral in \eqref{eq:spherical_fourier} equals
\begin{align*}
|\mathbb S^{n-2}| \int_{-1}^1 |\widehat\phi(Tv)|^2(1-v^2)^{(n-3)/2}\,\dd v.
\end{align*}
When $|v| \le 1/2$, the weight function is bounded. Making the change of variables $u = Tv$ yields
\begin{align*}
\int_{-1/2}^{1/2} |\widehat\phi(Tv)|^2(1-v^2)^{(n-3)/2}\,\dd v \le C_n T^{-1}\|\widehat\phi\|_2^2.
\end{align*}
When $|v| > 1/2$, the rapid decay of $\widehat\phi$ yields $|\widehat\phi(Tv)|^2 \le CT^{-2}$. Even when $n = 2$, this weight function is integrable.

Denote $m_k(\xi) \coloneqq \chi(2^{k-b-1}\xi) - \chi(2^{k-a+1}\xi)$. This function is bounded, and vanishes identically when $2^k|\xi| < 2^{a-1}$.
By Plancherel in $x$ and Tonelli,
\begin{align}\label{eq:band_plancherel}
\|T_k g\|_{L^2_{x,\theta}}^2 &= (2\pi)^{-n}\int_{\R^n}|m_k(\xi)|^2|\widehat g(\xi)|^2\int_{\Sph}|\widehat\phi(2^k\theta\cdot\xi)|^2\,\dd\sigma(\theta)\,\dd\xi \le C_n2^{-a}\|g\|_2^2,
\end{align}
where we use \eqref{eq:spherical_fourier} with $T=2^k|\xi|$ and $e=\xi/|\xi|$ when $a\ge1$, and $\|\widehat\phi\|_\infty\le\|\phi\|_1$ when $a=0$.

Since $\|T_kg\|_{L^\infty_{x,\theta}}\le2\|\phi\|_1\|\check\chi\|_1\|g\|_\infty$, interpolation with \eqref{eq:band_plancherel} on $\R^n\times\Sph$ gives
\begin{align}\label{eq:band_diagonal}
\mx{T_kg}{n}{n}\le C_n2^{-a/n}\|g\|_n.
\end{align}

For $q>n$, we have $\lambda=1-n/q\in(0,1)$. Interpolating the $L^n$ and $L^\infty$ norms on $\Sph$ at each $x$ and then applying H\"older's inequality in $x$ gives
\begin{align*}
\mx{F}{n}{q}\le\mx{F}{n}{n}^{\,1-\lambda} \mx{F}{n}{\infty}^{\,\lambda}.
\end{align*}
Taking $F=V_k=T_k U_{k,a,b}$ and using \eqref{eq:band_supremum} and \eqref{eq:band_diagonal}, we obtain
\begin{align}\label{eq:single_band}
\begin{aligned}
\mx{V_k}{n}{q}
\lesssim_n
(2^{-a/n})^{1-\lambda}G_n(2^{-b-1})^\lambda\|U_{k,a,b}\|_n
=
2^{-a/q}G_n(2^{-b-1})^\lambda\|U_{k,a,b}\|_n.
\end{aligned}
\end{align}

\noindent\textbf{The supremum over scales.}

For finite $\mathcal I\subseteq\mathbb Z$, since $q/n>1$,
\begin{align*}
\biggl\|\sup_{k\in\mathcal I}|V_k(x,\cdot)|\biggr\|_{L^q}^n
\le
\biggl\|\sum_{k\in\mathcal I}|V_k(x,\cdot)|^n\biggr\|_{L^{q/n}}
\le
\sum_{k\in\mathcal I}\|V_k(x,\cdot)\|_{L^q}^n.
\end{align*}
Integrating in $x$ and using monotone convergence, \eqref{eq:single_band} and \eqref{eq:band_overlap}, we obtain
\begin{align}\label{eq:scale_supremum}
\begin{aligned}
\mx{\sup_k|V_k|}{n}{q}
&\le
\Bigl(\sum_k\mx{V_k}{n}{q}^{\,n}\Bigr)^{1/n}
\\&\lesssim_n
2^{-a/q}G_n(2^{-b-1})^\lambda\Bigl(\sum_k\|U_{k,a,b}\|_n^n\Bigr)^{1/n}
\\&\lesssim_n
2^{-a/q}G_n(2^{-b-1})^\lambda L^{1/n}\|f\|_n.
\end{aligned}
\end{align}

\noindent\textbf{Summing the bands.}

In \eqref{eq:scale_supremum} the decay at $a=mL$ is $2^{-mL/q}$, while the overlap of the bands costs a factor $L^{1/n}$. 
Taking $L = \lceil q\rceil$, we have $2^{-mL/q} \le 2^{-m}$ and $L^{1/n} \le (2q)^{1/n}$. For each $k$ and any integer $M \ge 1$,
\begin{align*}
S_{-k}f + \sum_{m=0}^{M-1}\bigl(S_{(m+1)L-k} - S_{mL-k}\bigr)f = S_{ML-k}f.
\end{align*}
By the Fourier inversion formula and $\widehat f \in L^1(\R^n)$, $S_{ML-k}f$ converges uniformly to $f$ as $M \to \infty$. Therefore,
\begin{align*}
|B_{k,\theta}f| \le |B_{k,\theta}S_{-k}f| + \sum_{m \ge 0} |B_{k,\theta}U_{k,mL,(m+1)L}|.
\end{align*}
Taking the supremum over $k$ and using the mixed-norm triangle inequality, \eqref{eq:low_frequency} and \eqref{eq:scale_supremum}, we obtain
\begin{align}\label{eq:band_sum}
\begin{aligned}
\mx{\sup_k|B_{k,\theta}f|}{n}{q}
&\le
\mx{\sup_k|B_{k,\theta}S_{-k}f|}{n}{q}+\sum_{m\ge0}\mx{\sup_k|B_{k,\theta}U_{k,mL,(m+1)L}|}{n}{q}
\\&\lesssim_n
\Biggl(1+\sum_{m\ge0}2^{-mL/q}L^{1/n}G_n(2^{-(m+1)L-1})^\lambda\Biggr)\|f\|_n,
\end{aligned}
\end{align}
where $\sigma(\Sph)^{1/q}\le C_n$ for $q>n$.

For $\eta\coloneqq1/(2q)$, the definition of $\Gamma_n(\eta)$ gives
\begin{align*}
2^{-mL/q}G_n(2^{-(m+1)L-1})^\lambda &\le 2^{-(1-\lambda/2)mL/q}2^{\lambda(L+1)/(2q)}\Gamma_n(\eta)^\lambda \le C2^{-m/2}\Gamma_n(\eta)^\lambda,
\end{align*}
since $q\le L<q+1$ and $0<\lambda<1$. Substituting into \eqref{eq:band_sum} yields
\begin{align}\label{eq:smooth_maximal_bound}
\begin{aligned}
\mx{\sup_k|B_{k,\theta}f|}{n}{q}
\lesssim_n
\bigl(1+L^{1/n}\Gamma_n(\eta)^\lambda\bigr)\|f\|_n
\lesssim_n
q^{\lambda/n}\Gamma_n(1/(2q))^\lambda\|f\|_n,
\end{aligned}
\end{align}
where the last step uses \eqref{eq:nikodym_lower_bound} and $L^{1/n}=L^{\lambda/n}L^{1/q}\le C_n q^{\lambda/n}$.

\par\smallskip\noindent\textbf{Approximation in $L^n$.}\par\nobreak

For $g\in L^n(\R^n)$, choose Schwartz functions $g_i$ with $\sum_i\|g_i-g\|_n^n<\infty$. For each $k$, Minkowski's inequality and translation invariance give
\begin{align*}
\sum_i\|B_{k,\theta}(g_i-g)\|_{L^n_{x,\theta}}^n\le\sigma(\Sph)\|\phi\|_1^n\sum_i\|g_i-g\|_n^n<\infty.
\end{align*}
Hence $B_{k,\theta}g_i(x)\to B_{k,\theta}g(x)$ almost everywhere. Taking the intersection over $k\in\mathbb Z$, we obtain, for almost every $(x,\theta)$,
\begin{align*}
\sup_k|B_{k,\theta}g(x)|\le\liminf_{i\to\infty}\sup_k|B_{k,\theta}g_i(x)|.
\end{align*}
Fatou's lemma, first in $\theta$ and then in $x$, yields
\begin{align*}
\mx{\sup_k|B_{k,\theta}g|}{n}{q}
\le
\liminf_{i\to\infty}\mx{\sup_k|B_{k,\theta}g_i|}{n}{q}
\le
C_nq^{\lambda/n}\Gamma_n(1/(2q))^\lambda\|g\|_n
\end{align*}
by \eqref{eq:smooth_maximal_bound}. Taking $g=|f|$ and applying \eqref{eq:smooth_averages} gives \eqref{eq:critical_maximal_bound}.
\end{proof}

Suppose $G_n(\delta)\le C_{n,\beta}[\log(2/\delta)]^\beta$ for $0<\delta\le1$ and some $\beta\ge0$. For $n<q<\infty$, the substitution $u=\log(1/\delta)$ gives
\begin{align*}
\Gamma_n(1/(2q))
\lesssim_{n,\beta}
\sup_{u\ge0}e^{-u/(2q)}(u+\log2)^\beta
\le
C_{n,\beta}q^\beta,
\end{align*}
where the second inequality follows from the substitution $u=qv$ and the boundedness of $e^{-v/2}(1+v)^\beta$ on $[0,\infty)$. By \eqref{eq:critical_maximal_bound},
\begin{align*}
D_n(n,q)\le C_{n,\beta}q^{(\beta+1/n)\lambda}.
\end{align*}
Taking $\beta=2d/n$ in \eqref{eq:critical_nikodym} gives
\begin{align*}
D_n(n,q)\le C_nq^{(2d/n+1/n)\lambda}.
\end{align*}

\subsection{Interpolation}\label{ssec:interpolation}~~

Let $0<\rho<1$ and suppose that
\begin{align*}
\frac1p=\frac{1-\rho}{u_0}+\frac{\rho}{u_1},\qquad\frac1q=\frac{1-\rho}{v_0}+\frac{\rho}{v_1},
\end{align*}
where $1<u_0,u_1<\infty$ and $1\le v_0,v_1<\infty$. Set $f_i\coloneqq |f|^{p/u_i}$, $i=0,1$. The first relation implies $|f|=f_0^{1-\rho}f_1^\rho$. H\"older's inequality for the normalized interval measure $(2a)^{-1}\dd t$, followed by the supremum over its radius, gives
\begin{align*}
M_\theta f\le(M_\theta f_0)^{1-\rho} (M_\theta f_1)^\rho.
\end{align*}
Applying H\"older's inequality first on $\Sph$ and then in $\R^n$, we have
\begin{align*}
\mx{M_\theta f}{p}{q}
\le
\mx{M_\theta f_0}{u_0}{v_0}^{\,1-\rho}\mx{M_\theta f_1}{u_1}{v_1}^{\,\rho}
\le
D_n(u_0,v_0)^{1-\rho}D_n(u_1,v_1)^\rho\|f\|_p,
\end{align*}
where $\|f_i\|_{u_i}=\|f\|_p^{p/u_i}$ and $(1-\rho)/u_0+\rho/u_1=1/p$. Hence
\begin{align}\label{eq:mixed_interpolation}
D_n(p,q)\le D_n(u_0,v_0)^{1-\rho}D_n(u_1,v_1)^\rho.
\end{align}

Assume $\Delta>0$. By \eqref{eq:low_exponent_bound} it remains to consider $q>p$. For $1<p<n$ we have $0<\Delta<1-1/p<d/n$. On the line $1+d/q-n/p=\Delta$ in the $(1/p,1/q)$ plane, take the diagonal pair $(a,a)$ and the critical pair $(n,Q)$ with $a\coloneqq(1-\Delta)^{-1}$ and $Q\coloneqq d/\Delta$. Since $1<a<p<n$ and $Q>n$, there is a unique $0<\rho<1$ such that $1/p=(1-\rho)/a+\rho/n$.
We have
\begin{align*}
1 + \frac{d}{a} - \frac{n}{a} = 1 - \frac{1}{a} = \Delta, \qquad 1 + \frac{d}{Q} - \frac{n}{n} = \frac{d}{Q} = \Delta.
\end{align*}
Substituting $1/p = (1-\rho)/a + \rho/n$ yields
\begin{align*}
1 + d\Bigl(\frac{1-\rho}{a} + \frac{\rho}{Q}\Bigr) - \frac{n}{p} = (1-\rho)\Delta + \rho\Delta = \Delta,
\end{align*}
hence $1/q = (1-\rho)/a + \rho/Q$. From \eqref{eq:mixed_interpolation}, \eqref{eq:low_exponent_bound}, and \eqref{eq:critical_maximal_bound}, we obtain
\begin{align*}
D_n(p,q) \le D_n(a,a)^{1-\rho} D_n(n,Q)^\rho < \infty.
\end{align*}

When $p = n$, the estimate in the case $q > p$ has already been proved directly in \Propref{pro:critical_maximal_bound}.
For $p>n$, Jensen's inequality on each averaging interval, with exponent $p/n>1$, gives
\begin{align*}
M_\theta f\le\big(M_\theta|f|^{p/n}\big)^{n/p}.
\end{align*}
Taking the mixed norm and applying \eqref{eq:critical_maximal_bound} with exponent $nq/p>n$ gives
\begin{align*}
\mx{M_\theta f}{p}{q} &\le D_n(n,nq/p)^{n/p}\big\||f|^{p/n}\big\|_n^{n/p} = D_n(n,nq/p)^{n/p}\|f\|_p.
\end{align*}
Together with \eqref{eq:low_exponent_bound} and \eqref{eq:critical_maximal_bound}, this proves $D_n(p,q)<\infty$ for $\Delta>0$. In particular, $D_n(p,q_0)<\infty$ for $q_0$ in \eqref{eqdf:auxiliary_exponent}.

\subsection{Directional Hilbert transforms}\label{ssec:directional_hilbert_transforms}~~

On $\R$ we write
\begin{align*}
Mg(u)\coloneqq\sup_{a>0}\frac{1}{2a}\int_{-a}^{a}|g(u-t)|\,\dd t,
\end{align*}
For $\varepsilon>0$, set
\begin{align*}
H_\varepsilon g(u)\coloneqq\frac{1}{\pi}\int_{|t|>\varepsilon}g(u-t)\frac{\dd t}{t}.
\end{align*}
The corresponding maximal truncation is $H^*g(u)\coloneqq\sup_{\varepsilon>0}|H_\varepsilon g(u)|$.
For $1<t<\infty$ and $g\in L^t(\R)$, the one-dimensional maximal inequalities \cite{Grafakos} give
\begin{align*}
\|Mg\|_t+\|H^*g\|_t\lesssim_t\|g\|_t.
\end{align*}
By the principal value theorem \cite{Grafakos}, $Hg(u)\coloneqq\lim_{\varepsilon\to0^+}H_\varepsilon g(u)$ exists for almost every $u$.
For complex $g$ apply the estimates to the real and imaginary parts. Christ, Duoandikoetxea and Rubio de Francia~\cite[Lemma~4.1]{CDR} and Duoandikoetxea~\cite[Lemma~2.3]{Duo} used weighted estimates to transfer the directional maximal bounds to the Hilbert transform. We use a distribution-function argument to prove the following one-dimensional estimate.

\begin{lemma}\label{lem:weighted_moment}
Let $1<p<s<\infty$, and let $g\in L^p(\R)$. Set $F\coloneqq Mg$ and $G\coloneqq H^*g$. Then
\begin{align}\label{eq:weighted_moment}
\left(\int_{\R}G^s F^{p-s}\,\dd u\right)^{1/s}\le C_{p,s}\|g\|_p^{p/s}.
\end{align}
When $g=0$ almost everywhere, the integrand is defined to be zero. For a general $g$ it is also set equal to zero on the null set where $F=\infty$.
\end{lemma}

\begin{proof}
We may assume $\|g\|_p>0$.
Then $F>0$ everywhere by taking a sufficiently large centered interval, and $F<\infty$ almost everywhere by the maximal theorem.

Fix $\ell>0$ and set $E_\ell\coloneqq\{u:F(u)\le\ell\}$. Decompose $g=g_1+h$ with
\begin{align*}
g_1\coloneqq g\ind_{\{|g|\le\ell\}},\qquad h\coloneqq g\ind_{\{|g|>\ell\}}.
\end{align*}
The assumption $g\in L^p$ gives
\begin{align*}
\|g_1\|_s^s\le\ell^{s-p}\|g\|_p^p,\qquad\|h\|_1\le\ell^{1-p}\|g\|_p^p.
\end{align*}
Let $I$ range over all maximal half-open dyadic intervals for which the average value of $|h|$ exceeds $16\ell$. Since $h \in L^1$, these intervals are pairwise disjoint. Comparing each interval with its dyadic parent yields
\begin{align*}
16\ell < \frac{1}{|I|} \int_I |h| \le 32\ell.
\end{align*}
By the Lebesgue differentiation theorem, outside the union of these intervals, $|h| \le 16\ell$ almost everywhere.

Denote by $c_I$ the midpoint of $I$, and set $h_I \coloneqq |I|^{-1} \int_I h$. Define
\begin{align*}
h_0 \coloneqq
\begin{cases}
h_I, & \text{on } I, \\
h, & \text{outside } \bigcup_I I.
\end{cases}
\end{align*}
Let $b_I \coloneqq (h - h_I)\ind_I$; then $h = h_0 + \sum_I b_I$.
By disjointness and the average bound,
\begin{align*}
\sum_I |I|\le\frac{\|h\|_1}{16\ell},\qquad\|h_0\|_\infty\le32\ell,\qquad\|h_0\|_1\le\|h\|_1.
\end{align*}
Consequently,
\begin{align}\label{eq:good_part}
\|h_0\|_s^s\le\|h_0\|_\infty^{s-1}\|h_0\|_1\le(32\ell)^{s-1}\|h\|_1.
\end{align}
Moreover, $\int_I b_I=0$ and
\begin{align*}
\|b_I\|_1\le2\int_I|h|\le64\ell |I|,\qquad\sum_I\|b_I\|_1\le2\|h\|_1.
\end{align*}

Let $5I$ be the concentric interval of length $5|I|$. For $u\in5I$ the centered interval of radius $3|I|$ about $u$ contains $I$. Since $|g|\ge |h|$, it follows that
\begin{align*}
F(u)\ge\frac{1}{6|I|}\int_I|h|>\frac{16}{6}\ell>\ell.
\end{align*}
Thus $E_\ell\subseteq E\coloneqq\R\setminus\bigcup_I5I$.

For $u\in E$ let $d_I\coloneqq |u-c_I|\ge5|I|/2$. Then $|u-v|\ge4d_I/5$ for $v\in I$. If $I\subseteq\{v:|u-v|>\varepsilon\}$, the cancellation of $b_I$ gives
\begin{align*}
\left|\frac1\pi\int_I\frac{b_I(v)}{u-v}\,\dd v\right|
=
\left|\frac1\pi\int_I b_I(v) \Bigl(\frac1{u-v}-\frac1{u-c_I}\Bigr)\dd v\right|
\lesssim
\frac{|I|}{d_I^2}\|b_I\|_1\lesssim\ell\frac{|I|^2}{d_I^2}.
\end{align*}
For an interval containing a truncation boundary point in its interior, use instead
\begin{align*}
\frac{1}{\pi}\int_{I\cap\{|u-v|>\varepsilon\}} \frac{|b_I(v)|}{|u-v|}\,\dd v\lesssim\frac{\|b_I\|_1}{d_I}\lesssim\ell\frac{|I|}{d_I}.
\end{align*}
Since the interiors of the intervals are pairwise disjoint, at most two intervals have interiors containing the truncation endpoints. After discarding the endpoints, which have measure zero, each of the remaining intervals is either retained in full or contributes zero to the integral.

For each $\varepsilon > 0$, one can sum the truncated integrals, since
\begin{align*}
\sum_I \int_{|u-v|>\varepsilon} \frac{|b_I(v)|}{|u-v|}\,\dd v \le \varepsilon^{-1}\sum_I \|b_I\|_1 < \infty.
\end{align*}
For $u\in E$ write $P_E(u)\coloneqq\sum_I |I|^2/d_I^2$ and $Q_E(u)\coloneqq\sup_I |I|/d_I$. Taking the supremum over $\varepsilon>0$ yields
\begin{align}\label{eq:bad_part}
H^*(h-h_0)(u)\lesssim\ell\bigl(P_E(u)+Q_E(u)\bigr).
\end{align}
If the family of intervals is empty, both $P_E$ and $Q_E$ are taken to be zero.

Bounding the $s$th power of the supremum by the sum of the $s$th powers gives
\begin{align*}
\int_E Q_E(u)^s\,\dd u\le\sum_I |I|^s \int_{|u-c_I|\ge5|I|/2}|u-c_I|^{-s}\,\dd u=\frac{2(5/2)^{1-s}}{s-1}\sum_I |I|.
\end{align*}
For the sum in $P_E$, take $0\le w\in L^{s'}(\R)$ and fix $z\in I$. 
When $k \ge 1$ and $2^k|I| \le |u - c_I| < 2^{k+1}|I|$, we have
\begin{align*}
\frac{|I|^2}{d_I^2} \le 2^{-2k}, \qquad |u - z| \le 3 \cdot 2^k|I|.
\end{align*}
Therefore,
\begin{align*}
\int_E \frac{|I|^2}{d_I^2} w(u)\,\dd u
\le
\sum_{k \ge 1} 2^{-2k} \int_{|u-z| < 3 \cdot 2^k|I|} w(u)\,\dd u
\lesssim
|I|Mw(z) \sum_{k \ge 1} 2^{-k} \lesssim |I|Mw(z).
\end{align*}
First average over $z$ on the interval $I$, and then sum over these pairwise disjoint intervals. By Tonelli's theorem, Hölder's inequality, and the one-dimensional maximal function theorem, we obtain
\begin{align*}
\int_E P_E(u)w(u)\,\dd u
\lesssim
\sum_I \int_I Mw(z)\,\dd z
\lesssim
\biggl(\sum_I |I|\biggr)^{1/s} \|Mw\|_{s'} \lesssim_s \biggl(\sum_I |I|\biggr)^{1/s} \|w\|_{s'}.
\end{align*}
Using duality and applying the monotone convergence theorem to finite subfamilies yields
\begin{align*}
\|P_E\|_{L^s(E)}^s + \|Q_E\|_{L^s(E)}^s \lesssim_s \sum_I |I|.
\end{align*}
By \eqref{eq:bad_part} and $\sum_I |I| \le \|h\|_1/(16\ell)$, we obtain
\begin{align*}
\int_E |H^*(h - h_0)|^s\,\dd u \lesssim_s \ell^s \sum_I |I| \lesssim_s \ell^{s-1}\|h\|_1.
\end{align*}
By the $L^s$-boundedness of $H^*$ and \eqref{eq:good_part}, we obtain
\begin{align*}
\|H^*g_1\|_s^s \lesssim_s \int_{\{|g| \le \ell\}} |g|^s, \qquad \|H^*h_0\|_s^s \lesssim_s \ell^{s-1}\|h\|_1.
\end{align*}
Since $E_\ell\subseteq E$ and $g=g_1+h_0+(h-h_0)$, subadditivity gives
\begin{align}\label{eq:level_set_bound}
\int_{E_\ell}G^s\lesssim_s\biggl(\int_{\{|g|\le\ell\}}|g|^s +\ell^{s-1}\int_{\{|g|>\ell\}}|g|\biggr).
\end{align}

For $b>0$, the two integrals arising from \eqref{eq:level_set_bound} are
\begin{align*}
(s-p)b^s\int_b^\infty\ell^{p-s-1}\,\dd\ell=b^p,\qquad
(s-p)b\int_0^b\ell^{p-2}\,\dd\ell=\frac{s-p}{p-1}b^p.
\end{align*}
Both contributions vanish for $b=0$. Integrating \eqref{eq:level_set_bound} against $(s-p)\ell^{p-s-1}\,\dd\ell$ and applying Tonelli's theorem, we obtain
\begin{align*}
\int_\R G^sF^{p-s}\,\dd u
&=
(s-p)\int_\R G(u)^s\int_{F(u)}^\infty\ell^{p-s-1}\,\dd\ell\,\dd u
\\&=
(s-p)\int_0^\infty\ell^{p-s-1}\int_{E_\ell}G^s\,\dd u\,\dd\ell
\\&\le
C_s\int_{\R}|g(u)|^p\Bigl(1+\frac{s-p}{p-1}\Bigr)\dd u
\\&=
C_s\Bigl(1+\frac{s-p}{p-1}\Bigr)\|g\|_p^p,
\end{align*}
where the inequality uses the two integrals with $b=|g(u)|$.
Taking the $s$th root gives \eqref{eq:weighted_moment}.
\end{proof}

Fix $f \in L^p(\mathbb{R}^n)$, and choose a Borel measurable representative of $f$. For fixed $\theta \in \mathbb{S}^{n-1}$, make the orthogonal decomposition $x = z + u\theta$, where $z \in \theta^\perp$ and $u \in \mathbb{R}$. Let $g_z(u) \coloneqq f(z + u\theta)$. By Fubini's theorem,
\begin{align*}
\int_{\theta^\perp} \int_{\mathbb{R}} |g_z(u)|^p \,\dd u\,\dd z = \|f\|_p^p.
\end{align*}
For almost every $z$, we have $g_z \in L^p(\mathbb{R})$. On each such line, for any base point $u$, Hölder's inequality gives
\begin{align}\label{eq:hilbert_tail}
\int_{|t|>\varepsilon} |g_z(u-t)| \,\frac{\dd t}{|t|} &\le \bigg( \int_{|t|>\varepsilon} |t|^{-p'} \,\dd t \bigg)^{1/p'} \|g_z\|_p = \bigg( \frac{2}{p'-1} \bigg)^{1/p'} \varepsilon^{-1/p} \|g_z\|_p.
\end{align}
By \eqref{eq:hilbert_tail}, for any positive truncation radius $\varepsilon$, the truncated integral converges absolutely, and it tends to zero as $\varepsilon \to \infty$. When $\varepsilon$ takes values near $\varepsilon_0 > 0$, the absolute value of the integrand is dominated by
\begin{align*}
\bigg| \frac{g_z(u-t)}{t} \bigg| \mathbf{1}_{\{|t| > \varepsilon_0/2\}}.
\end{align*}
By the dominated convergence theorem, the truncated integral is continuous with respect to $\varepsilon$. By the one-dimensional principal value theorem, for almost every $u$, the truncated integral converges as $\varepsilon \to 0^+$.
To verify joint measurability, define
\begin{align*}
\mathcal{L}_f \coloneqq \bigg\{ (x,\theta) \in \mathbb{R}^n \times \mathbb{S}^{n-1} : \int_{\mathbb{R}} |f(x - t\theta)|^p \,\dd t < \infty \bigg\}.
\end{align*}

By the measurability of integrals depending on a parameter, the set $\mathcal{L}_f$ and the truncated integrals at rational truncation radii are Borel measurable. By Fubini's theorem, for each $\theta$, the sections of $\mathcal{L}_f$ in the spatial variable form a full-measure set. Extend these truncated integrals by zero outside $\mathcal{L}_f$, and let
\begin{align*}
\mathcal{G}_f \coloneqq \mathcal{L}_f \cap \bigcap_{j \ge 1} \bigcup_{m \ge 1} \bigcap_{\substack{a,b \in \mathbb{Q} \\ 0 < a,b < 1/m}} \Bigg\{ (x,\theta) : |H_{\theta,a}f(x) - H_{\theta,b}f(x)| \le \frac{1}{j} \Bigg\}.
\end{align*}
By the continuity of the truncated integral with respect to the radius, $\mathcal{G}_f$ is precisely the set of points in $\mathcal{L}_f$ at which the truncated integral satisfies the Cauchy convergence criterion as $\varepsilon \to 0^+$. By the one-dimensional principal value theorem and Fubini's theorem, $\mathcal{G}_f$ is a set of full measure. The identity
\begin{align*}
H_{-\theta,\varepsilon}f(x) = -H_{\theta,\varepsilon}f(x)
\end{align*}
shows that $\mathcal{G}_f$ is invariant under the antipodal map $\theta \mapsto -\theta$.
By the continuity of the truncated integral with respect to the radius, on $\mathcal{L}_f$ we have
\begin{align*}
H_\theta^* f(x) = \sup_{\substack{\varepsilon \in \mathbb{Q} \\ \varepsilon > 0}} |H_{\theta,\varepsilon}f(x)|.
\end{align*}
On $\mathcal{G}_f$, we have
\begin{align*}
H_\theta f(x) = \lim_{j \to \infty} H_{\theta,1/j}f(x).
\end{align*}
Extend $H_\theta^* f$ by zero outside $\mathcal{L}_f$, and extend $H_\theta f$ by zero outside $\mathcal{G}_f$.

For each $(x,\theta)$, still use the averages used in defining $M_\theta f(x)$, allowing the value $+\infty$. When a rational number $b$ approaches $a$ from below, the integral over $(-b,b)$ increases monotonically, and its limit is the integral over $(-a,a)$. Therefore, it suffices to consider rational radii, and these three functions are jointly measurable.
For two representatives $f, \widetilde{f}$ of the same $L^p$ function, we have
\begin{align*}
\int_{\mathbb{S}^{n-1}} \int_{\mathbb{R}^n} \int_{-m}^m |(f-\widetilde{f})(x-t\theta)|^p \,\dd t \,\dd x\,\dd\sigma(\theta) = 2m\sigma(\mathbb{S}^{n-1})\|f-\widetilde{f}\|_p^p = 0.
\end{align*}
Taking all integers $m \ge 1$, we see that on almost every line these two representatives coincide almost everywhere, and hence give the same result simultaneously for all radii.

\par\smallskip\noindent\textbf{The mixed-norm estimate.}\par\nobreak

For each fixed $\theta$, apply the one-dimensional $L^p$ bound for $H^*$ on the lines parallel to $\theta$ and integrate over $\theta^\perp$. This gives
\begin{align*}
\int_{\R^n}|H_\theta^*f(x)|^p\,\dd x\le C_p\int_{\theta^\perp}\int_\R|g_z(u)|^p\,\dd u\,\dd z=C_p\|f\|_p^p.
\end{align*}
Integrating in $\theta$ and using spherical H\"older for $1\le q\le p$ proves
\begin{align}\label{eq:hilbert_low_exponent}
\mx{H_\theta^*f}{p}{q}\le\sigma(\Sph)^{1/q-1/p}\mx{H_\theta^*f}{p}{p}\lesssim_{n,p,q}\|f\|_p.
\end{align}

For $q>p$ and $\Delta>0$, take $q_0$ and $s$ as in \eqref{eqdf:auxiliary_exponent} and \eqref{eq:exponent_identities}. With $F\coloneqq M_\theta f$ and $G\coloneqq H_\theta^*f$, define
\begin{align*}
W\coloneqq
\begin{cases}
GF^{p/s-1},&0<F<\infty,\\
0,&\text{otherwise}.
\end{cases}
\end{align*}
Then $G=WF^{1-p/s}$ almost everywhere. Indeed, $F<\infty$ almost everywhere by the maximal theorem and Fubini, and $F=0$ implies $g_z=0$ almost everywhere on the corresponding line, hence $G=0$.

Since $|W|^s=G^s F^{p-s}$ on $\{0<F<\infty\}$, applying \Lemref{lem:weighted_moment} on each line and integrating in $z$ and $\theta$ gives
\begin{align}\label{eq:weighted_norm}
\begin{aligned}
\mx{W}{s}{s}^{s}
=
\int_{\Sph}\int_{\theta^\perp}\int_\R|W(z+u\theta,\theta)|^s\,\dd u\,\dd z\,\dd\sigma(\theta)
\lesssim_{p,s}
\int_{\Sph}\int_{\theta^\perp}\|g_z\|_p^p\,\dd z\,\dd\sigma(\theta)
\lesssim_{n,p,s}
\|f\|_p^p.
\end{aligned}
\end{align}
Apply H\"older's inequality to $G=WF^{1-p/s}$, first on $\Sph$ and then in $\R^n$, using the first and second identities in \eqref{eq:exponent_identities}, respectively. By \eqref{eq:weighted_norm},
\begin{align}\label{eq:weighted_transfer}
\begin{aligned}
\mx{H_\theta^*f}{p}{q}
\le
\mx{W}{s}{s}\mx{M_\theta f}{p}{q_0}^{\,1-p/s}
\lesssim_{n,p,s}
\|f\|_p^{p/s}\mx{M_\theta f}{p}{q_0}^{\,1-p/s}.
\end{aligned}
\end{align}
Since $1+d/q_0>n/p$, \eqref{eq:weighted_transfer} implies
\begin{align}\label{eq:directional_hilbert_bound}
\HH_n^*(p,q)\le C_{n,p,s}D_n(p,q_0)^{1-p/s}.
\end{align}
From the inequality $|H_\theta f| \le H_\theta^* f$ valid almost everywhere, the boundedness estimate for $H_\theta$ follows.

\noindent\textbf{Convergence of the truncated integrals.}

For $(x,\theta) \in \G_f$, define the following two nonnegative oscillation quantities:
\begin{align*}
\omega_\tau(x,\theta) &\coloneqq \sup_{0<\varepsilon<\tau} |H_{\theta,\varepsilon}f(x) - H_\theta f(x)|, \\
\omega^R(x,\theta) &\coloneqq \sup_{\varepsilon>R} |H_{\theta,\varepsilon}f(x)|.
\end{align*}
Extend these two functions by zero outside $\G_f$. Since each of the two suprema can be taken only over rational truncation radii in the corresponding range, both functions are jointly measurable in $(x,\theta)$.
On $\mathcal G_f$, the principal value limit gives $\omega_\tau\to0$ as $\tau\to0^+$, and \eqref{eq:hilbert_tail} gives $\omega^R\to0$ as $R\to\infty$. Moreover,
\begin{align*}
0\le\omega_\tau(x,\theta)\le2H_\theta^*f(x),\qquad0\le\omega^R(x,\theta)\le H_\theta^*f(x).
\end{align*}
For almost every $x$, the section of $\mathcal G_f$ has full measure and $\|H_\cdot^*f(x)\|_q<\infty$. Dominated convergence on the sphere gives
\begin{align}\label{eq:angular_limits}
\lim_{\tau\to0^+}\|\omega_\tau(x,\cdot)\|_q=\lim_{R\to\infty}\|\omega^R(x,\cdot)\|_q=0.
\end{align}
By \eqref{eq:hilbert_low_exponent} and \eqref{eq:directional_hilbert_bound}, both norms in \eqref{eq:angular_limits} are dominated by $2\|H_\cdot^*f(x)\|_q\in L^p_x$. 
Applying the dominated convergence theorem in the variable $x$ yields \eqref{eq:directional_limits}.

For each such $x$, the same dominating function shows that the truncated operator, viewed as a function of the radius, is continuous in the $L^q_\theta$ norm at every positive radius. The limits as the radius tends to zero and infinity follow from \eqref{eq:angular_limits}.

\subsection{Sharpness}\label{ssec:directional_sharpness}~~

\par\smallskip\noindent
\textbf{Finite exponents $q$.}\par\nobreak

We first show that the strict inequality $\Delta>0$ is necessary for each of the three directional operators. Let $f\coloneqq \ind_{B(0,1)}$ and write $x=Re$, with $R\ge2$ and $e\in\Sph$.
Consider the spherical cap
\begin{align*}
C(x)\coloneqq\{\theta\in\Sph:|\theta-e|<1/(4R)\}.
\end{align*}
For $\theta\in C(x)$ and $|t-R|\le1/4$ we have
\begin{align*}
|x-t\theta|^2=(R-t)^2+Rt|e-\theta|^2\le\frac1{16}+\frac{R+1/4}{16R}<1.
\end{align*}
Thus $f(x-t\theta)=1$ for $|t-R|\le1/4$. Moreover, $f(x-t\theta)\ne0$ implies $t\langle\theta,e\rangle>R-1>0$. There is no cancellation in the Hilbert integral. For $\theta\in C(x)$,
\begin{align*}
M_\theta f(x)\ge\frac1{4R}\int_{R-1/4}^{R+1/4}\dd t=\frac1{8R},\qquad|H_\theta f(x)|\ge\frac1\pi\int_{R-1/4}^{R+1/4}\frac{\dd t}{t}\ge cR^{-1}.
\end{align*}
Since $\sigma(C(x))\ge c_n R^{-d}$, for each $1\le q<\infty$ we obtain
\begin{align*}
\min\{\|M_\cdot f(x)\|_q,\|H_\cdot f(x)\|_q\}\ge c_nR^{-1-d/q}.
\end{align*}
Integrating the $p$th power in polar coordinates gives
\begin{align}\label{eq:necessary_condition}
\min\{\mx{M_\theta f}{p}{q}^p,\mx{H_\theta f}{p}{q}^p\}\ge c_{n,p}\int_2^\infty R^{d-p-pd/q}\,\dd R=c_{n,p}\int_2^\infty R^{-1-p\Delta}\,\dd R.
\end{align}
The integral diverges for $\Delta\le0$. The same necessity holds for $H_\theta^*$ since $H_\theta^*f\ge|H_\theta f|$.

\par\smallskip\noindent
\textbf{Lower bounds and the case $q=\infty$.}\par\nobreak

For a lower bound uniform in $q$ we use a family of thickened line segments as in \pubcite{Section~2}{Keich}.

\begin{proposition}\label{pro:directional_lower_bound}
For $1<p<\infty$, $1\le q<\infty$ and $\Delta>0$,
\begin{align}\label{eq:directional_lower_bound}
\min\{D_n(p,q),\HH_n(p,q)\}\ge c_n\left(\frac{q^d}{p\Delta}\right)^{1/p}.
\end{align}
For $q=\infty$, the three operator norms $D_n(p,q)$, $\HH_n(p,q)$ and $\HH_n^*(p,q)$ are infinite for every finite $p>1$.
\end{proposition}

\begin{proof}
Fix an integer $m\ge4$ and write $\delta\coloneqq 2^{-m}$, $h_0\coloneqq1/(8\sqrt n)$. Use coordinates $(t,u_1,\ldots,u_d)\in\R\times\R^d$. For $\epsilon\in\{0,1\}^m$, let
\begin{align*}
l_\epsilon(t)\coloneqq\sum_{i=1}^m\epsilon_i2^{-i}(t-i/m).
\end{align*}
The slopes of these affine functions lie between zero and one. For $0\le t\le h_0$, set
\begin{align*}
E_t\coloneqq\bigcup_{\epsilon\in\{0,1\}^m}\bigl(l_\epsilon(t)-6\delta,l_\epsilon(t)+6\delta\bigr).
\end{align*}
Set $B\coloneqq\{(t,u):0\le t\le h_0,\ u\in E_t^d\}$.

For $0\le t\le h_0$ let $k\coloneqq \lfloor mt\rfloor$.
If the first $k$ digits are fixed, then the remaining terms of $l_\epsilon(t)$ have total absolute value at most
\begin{align*}
\sum_{i=k+1}^{m}2^{-i}|t-i/m|\le\frac{2^{-k}}m\sum_{j=1}^\infty j2^{-j}=\frac{2^{1-k}}m.
\end{align*}
Here $k/m\le t<(k+1)/m$, so that $0<i/m-t\le(i-k)/m$ for $i>k$. For each fixed initial string, the corresponding part of $E_t$ is contained in an interval of length at most $2^{2-k}/m+12\delta$. There are $2^k$ initial strings. Thus
\begin{align*}
|E_t|\le\frac4m+12\cdot2^{k-m}\le\frac C m,
\end{align*}
since $k\le mh_0$ and $m2^{-(1-h_0)m}$ is bounded. By Fubini,
\begin{align}\label{eq:segment_volume}
|B|=\int_0^{h_0}|E_t|^d\,\dd t\lesssim_n m^{-d}.
\end{align}

\noindent\textbf{Lines through an exterior point.}

Let $x = (-R,y)$, where $R \ge 1$ and $y \in [-R,0]^d$. For each transverse coordinate, we use the sequence
\begin{align*}
a_i \coloneqq 2^{-i}(R + i/m)
\end{align*}
to select a slope. The sum of the terms in this sequence is $R + 2/m$. Moreover,
\begin{align*}
\sum_{l>i} a_l = 2^{-i}\bigl(R + (i+2)/m\bigr) \ge a_i.
\end{align*}
Hence every $b \in [0,R]$ can be represented as $b = \sum_{i \ge 1} \epsilon_i a_i$, where $\epsilon_i \in \{0,1\}$. To verify this, take $b$ as the initial remainder. At step $i$, if the current remainder is not less than $a_i$, subtract $a_i$ from it. By induction, the remainder obtained at each step is nonnegative and at most $\sum_{l>i} a_l$. Indeed, if $a_i$ is subtracted, then the remainder before subtraction is at most $a_i + \sum_{l>i} a_l$; if the remainder is retained, it is less than $a_i$. 
Since the tail above tends to zero, the desired expansion holds.

For each $j = 1,\ldots,d$, apply the above construction to $b = -y_j$, and retain the first $m$ terms. Denote by $l_j(t)$ the corresponding $l_\epsilon(t)$. Since $l_j(-R)$ equals the negative of the truncated sum, we obtain
\begin{align*}
|l_j(-R)-y_j| \le \sum_{i>m} a_i = \delta(R+1+2/m) \le 4R\delta.
\end{align*}
Add the affine term $(l_j(-R)-y_j)t/R$ to this coordinate to correct the line. When $t = -R$, the corrected line takes the value $y_j$ in this coordinate. On the interval $[0,h_0]$, the absolute value of the correction term is at most $4h_0\delta$.

Denote the corrected slope vector by $v^0 \in \R^d$. Since the original slopes all lie in $[0,1]$, and the absolute value of the slope correction is at most $4\delta$, the components of $v^0$ are uniformly bounded. We may further replace each slope by $v_j^0+\zeta_j$, where $|\zeta_j| < \delta/(4R)$, while ensuring that the line still passes through $x$. The $j$-th coordinate of the resulting line is
\begin{align*}
L_j(t) \coloneqq l_j(t) + \frac{l_j(-R)-y_j}{R}t + \zeta_j(t+R).
\end{align*}
When $0 \le t \le h_0$,
\begin{align*}
|L_j(t)-l_j(t)| \le 4h_0\delta + \frac{\delta}{4R}(R+h_0) < 6\delta.
\end{align*}
Therefore, on the entire interval $[0,h_0]$, $(t,L_1(t),\ldots,L_d(t))$ belongs to $B$. The slope parameter $v \coloneqq v^0+\zeta$ ranges over a $d$-dimensional cube of side length $\delta/(2R)$. The corresponding directions
\begin{align*}
\theta(v) \coloneqq \frac{(1,v)}{(1+|v|^2)^{1/2}}
\end{align*}
form a set $C_x \subseteq \Sph$ whose spherical measure is at least $c_n(\delta/R)^d$.
This is because, on the fixed bounded set of slopes considered here, the Jacobian factor $(1+|v|^2)^{-n/2}$ of the spherical area element has a positive lower bound. This lower bound on the measure holds for every point $x$ in the specified region, including the points considered later when taking the essential supremum in the directional variable.

\noindent\textbf{Lower bounds for the mixed norms.}

Let $f \coloneqq \ind_B$. For $\theta \in C_x$, the line through $x$ contains a line segment contained in $B$ of length at least $h_0$, and every point on this line segment has distance from $x$ at most $C_n R$. Therefore, $M_\theta f(x) \ge c_n/R$.

Since $x_1 = -R$ and $B \subseteq \{0 \le t \le h_0\}$, no cancellation occurs in the integral. Using the absolute value of the difference between the first coordinate and $x_1$ as the parameter, we obtain
\begin{align*}
|H_\theta f(x)| \ge \frac{1}{\pi}\int_R^{R+h_0} \frac{\dd t}{t} = \frac{1}{\pi}\log(1 + h_0/R) \ge \frac{c_n}{R}.
\end{align*}
When $1 \le R \le 2$ and $y \in [-1,0]^d$, the directional set $C_x$ has positive measure. Hence, by \eqref{eq:segment_volume}, we obtain
\begin{align*}
\min\{\mx{M_\theta f}{p}{\infty}, \mx{H_\theta f}{p}{\infty}\} \ge c_n, \qquad \|f\|_p \le C_n^{1/p}m^{-d/p} \to 0.
\end{align*}
This proves that the mixed-norm estimate fails when $q = \infty$. By the pointwise domination relation, the corresponding estimate for $H_\theta^*$ also fails.

Now fix $1 \le q < \infty$, and take $m = \max\{4, \lceil q\rceil\}$.
Then $q\le m\le4q$ and
\begin{align*}
\delta^{d/q}=2^{-md/q}\ge2^{-4d}.
\end{align*}
For $x=(-R,y)$ with $R\ge1$ and $y\in[-R,0]^d$, the lower bounds on $C_x$ give
\begin{align*}
\min\{\|M_\cdot f(x)\|_q,\|H_\cdot f(x)\|_q\}\ge c_n R^{-1}(\delta/R)^{d/q}.
\end{align*}
Since $|[-R,0]^d|=R^d$ and $\Delta>0$,
\begin{align*}
\min\{\mx{M_\theta f}{p}{q}^p,\mx{H_\theta f}{p}{q}^p\} &\ge c_n^p\delta^{dp/q}\int_1^\infty R^{d-p-dp/q}\,\dd R = \frac{c_n^p\delta^{dp/q}}{p\Delta}.
\end{align*}
By \eqref{eq:segment_volume}, $m\ge q$ and $\delta^{d/q}\ge2^{-4d}$, division by $\|f\|_p^p$ and taking the $p$th root give \eqref{eq:directional_lower_bound}.
\end{proof}

When the spatial exponent takes the critical value $p = n$, we have $\Delta = d/q$. For $1 \le q < \infty$, \eqref{eq:directional_lower_bound} yields
\begin{align*}
\min\{D_n(n,q), \HH_n(n,q)\} \ge c_n q.
\end{align*}
This completes the proof of \Thmref{thm:directional_bounds}. Here, necessity follows from  \Propref{pro:directional_lower_bound} and \eqref{eq:necessary_condition}.

\subsection{Proof of \Corref{cor:half_ray_estimates}}\label{ssec:half_ray_proof}~~

\begin{proof}
Take a Borel measurable representative of $f$, and define the nonnegative function
\begin{align*}
P(x,\theta) \coloneqq \biggl(\int_0^\infty |f(x-t\theta)|^p t^{n-1}\,\dd t\biggr)^{1/p}.
\end{align*}
Polar coordinates about $x$ give
\begin{align*}
\|P(x,\cdot)\|_p^p=\int_{\Sph}P(x,\theta)^p\,\dd\sigma(\theta)=\|f\|_p^p.
\end{align*}
In particular, $P(x,\cdot)$ is finite almost everywhere for every $x$. By H\"older's inequality in $t$,
\begin{align}\label{eq:ray_holder}
U_\varepsilon f(x,\theta) &\le P(x,\theta)\left(\int_\varepsilon^\infty t^{-(1+d/p)p'}\,\dd t\right)^{1/p'} = \Bigl(\frac{p-1}{n}\Bigr)^{1/p'} \varepsilon^{-n/p}P(x,\theta).
\end{align}
Here $(1+d/p)p'=1+n/(p-1)$. For $q\le p$, taking the $L^q(\Sph)$ norm in \eqref{eq:ray_holder} gives
\begin{align*}
\|U_\varepsilon f(x,\cdot)\|_q &\lesssim_{n,p} \varepsilon^{-n/p}\sigma(\Sph)^{1/q-1/p}\|P(x,\cdot)\|_p \lesssim_{n,p,q} \varepsilon^{-n/p}\|f\|_p,
\end{align*}
which is \eqref{eq:short_exponent_tail}.

When $q > p$, fix a point $x$ satisfying $\|M_\cdot f(x)\|_{q_0} < \infty$ such that the complement of the set
\begin{align*}
\{\theta \in \Sph : (x,\theta) \in \mathcal{L}_f\}
\end{align*}
has measure zero. By \eqref{eq:ray_holder} and the fact that $P(x,\cdot)$ is finite almost everywhere, choose a single set in $\Sph$ whose complement has measure zero such that both $P(x,\theta)$ and $M_\theta f(x)$ are finite on this set. For $a > 0$, denote
\begin{align*}
I_a(x,\theta) \coloneqq \int_a^{2a} |f(x-t\theta)|\,\frac{\dd t}{t}.
\end{align*}
On this set, for any $a > 0$, by the average over the radius $2a$ used in the definition of $M_\theta f(x)$ and by \eqref{eq:ray_holder}, we obtain
\begin{align*}
I_a(x,\theta) \le 4M_\theta f(x), \qquad I_a(x,\theta) \le C_{n,p} a^{-n/p} P(x,\theta).
\end{align*}
Since $s > p$, raising the two upper bounds above to the powers $1 - p/s$ and $p/s$, respectively, and then multiplying them yields
\begin{align*}
I_a(x,\theta) \le C_{n,p,s} a^{-n/s} P(x,\theta)^{p/s} \bigl(M_\theta f(x)\bigr)^{1-p/s}.
\end{align*}
Using $U_\varepsilon f=\sum_{j\ge0}I_{2^j\varepsilon}$ and H\"older's inequality on $\Sph$ with \eqref{eq:exponent_identities}, we obtain
\begin{align*}
\|U_\varepsilon f(x,\cdot)\|_q
&\le
\sum_{j\ge0}\|I_{2^j\varepsilon}(x,\cdot)\|_q
\\&\lesssim_{n,p,s}
\sum_{j\ge0}(2^j\varepsilon)^{-n/s}\|P(x,\cdot)^{p/s}\|_s\|M_\cdot f(x)\|_{q_0}^{1-p/s}
\\&\lesssim_{n,p,q}
\varepsilon^{-n/s}\|f\|_p^{p/s}\|M_\cdot f(x)\|_{q_0}^{1-p/s},
\end{align*}
where the last inequality uses $\|P(x,\cdot)^{p/s}\|_s=\|f\|_p^{p/s}$ and $\sum_{j\ge0}2^{-jn/s}<\infty$.
This proves \eqref{eq:large_exponent_tail} on a common set for all $\varepsilon>0$.

Since $(1-p/s)v=p$, taking the $L^v$ norm in $x$ yields
\begin{align*}
\mx{U_\varepsilon f}{v}{q}
\lesssim_{n,p,q}
\varepsilon^{-n/s}\|f\|_p^{p/s} \mx{M_\theta f}{p}{q_0}^{1-p/s}
\lesssim_{n,p,q}
\varepsilon^{-n/s}\|f\|_p,
\end{align*}
by \Thmref{thm:directional_bounds} at $(p,q_0)$.
\end{proof}

\section{The critical Kakeya and Nikodym estimates}\label{sec:critical_kakeya}

Let $p_c\coloneqq 2n/d$. Unless otherwise indicated, the constants in this section depend only on $n$ and the fixed smooth cutoffs.

We use the wave and determinant method developed by OpenAI for local smoothing of the Euclidean wave equation. Xiangyu Wang~\cite[Sections~2--3]{XWang} gives an exposition of this method. We also adapt OpenAI's focusing argument for spherical extension and the argument for estimating the overlap of tubes with separated directions. We pass directly from the periodic wave estimate to a local estimate and extend the tube estimate to finite positive measures. The periodic Dirichlet problem on the moving fibres is treated in Appendix~\ref{sec:periodic_dirichlet}.
For $g\in L^{p_c}(\Sph)$, define the extension operator by
\begin{align*}
Eg(X)\coloneqq\int_{\Sph}e^{iX\cdot\omega}g(\omega)\,\dd\sigma(\omega).
\end{align*}
For $0<\delta\le1$, write $T_\delta(\omega,x)\coloneqq T_\delta(x+[-1/2,1/2]\omega)$ for the tube about the unit segment centred at $x$ in direction $\omega$.
By Subsection~\ref{ssec:tube_maximal_functions},
\begin{align*}
|T_\delta(\omega,x)|=V_\delta=\kappa_d\delta^d+\kappa_n\delta^n,\qquad K_\delta f(\omega)=\sup_{x\in\R^n}\frac1{V_\delta}\int_{T_\delta(\omega,x)}|f(y)|\,\dd y.
\end{align*}
Write $\M_{u,q}(\delta)\coloneqq\|K_\delta\|_{L^u(\R^n)\to L^q(\Sph)}$.
\begin{proposition}\label{pro:critical_kakeya}
For $R\ge2$, $z\in\R^n$, $g\in L^{p_c}(\Sph)$ and $0<\delta\le1$,
\begin{align}\label{eq:extension_estimate}
\|Eg\|_{L^{p_c}(B(z,R))}\le C_n[\log(2+R)]^{2/p_c}\|g\|_{p_c},
\end{align}
\begin{align}\label{eq:critical_kakeya}
\M_{n,n}(\delta)\le C_n[\log(2/\delta)]^{2d/n}.
\end{align}
In dimension two the logarithmic exponent in \eqref{eq:critical_kakeya} may be replaced by $1/2$. We also have the following bounds, the second for $n\ge3$.
\begin{align}\label{eq:fixed_exponents}
\M_{3/2,3d}(\delta)\le C_n\delta^{1-2n/3},\qquad\M_{2,2d}(\delta)\le C_n\delta^{1-n/2}.
\end{align}
\end{proposition}

We prove \eqref{eq:periodic_wave} using the energy identity of \Thmref{thm:energy_identity} and the Gaussian amplitude estimates of \Thmref{thm:amplitude_bounds}.
Local focusing then gives \eqref{eq:extension_estimate}. We apply this estimate to the overlap of tubes and use duality to obtain \eqref{eq:critical_kakeya}. The planar improvement and \eqref{eq:fixed_exponents} follow from bounds on intersections of tubes. Finally, \Propref{pro:projective_comparison} gives the Nikodym estimate \eqref{eq:critical_nikodym}.

\subsection{The energy identity}\label{ssec:energy_identity}~~

\subsubsection{The wave current}\label{sssec:wave_current}~~
For the wave current, the cofactor divergence identity and the energy balance, see Xiangyu Wang~\cite[Proposition~2.1 and Lemmas~2.4 and~3.2]{XWang}. We verify conservation by pairing the Fourier modes and derive the energy identities using a single matrix field on the moving domain.

Let $K\ge1$, $0<h<1/(4K)$, $a\coloneqq Kh$ and $\lambda\coloneqq h^{-30n}$. In the quaternions $\mathbb H$ write $\Ck\coloneqq\R+\R k$, $\Ci\coloneqq\R+\R i$, with $ij=k$ and $ki=j$. Set $z\coloneqq(T,\tau)\in\R\times\Ck$, $s\coloneqq|\tau|$ and assume $a<s<4$. The spatial coordinates are $\zeta\coloneqq(X,P,Z)\in\Torus\times\Ck^d\times\Ck$, where $\Torus\coloneqq\R^n/(100\ZZ)^n$. Define
\begin{align}\label{eqdf:fibre_coordinates}
\begin{aligned}
Y
&\coloneqq
(\tau+Z)/\sqrt2,\quad y\coloneqq|Y|,\quad W\coloneqq P/Y,
\\\Phi
&\coloneqq
(Z-\tau)/\sqrt2+P\cdot P/(2Y),\quad Q\coloneqq\Phi/a,
\\r
&\coloneqq
100(|W|^2+|Q|^2)-1,\quad\Om_z\coloneqq\{Y\ne0,\ r<0\}.
\end{aligned}
\end{align}
The dot product in \eqref{eqdf:fibre_coordinates} is complex bilinear. Write $\Om\coloneqq\{(z,\zeta):a<s<4,\ \zeta\in\Om_z\}$ and $\dd\zeta\coloneqq\dd X\,\dd P\,\dd Z$. The three real slots are $(T,X)$ and the two real coefficients of $(\tau,P,Z)i$ in the basis $(i,j)$. With $e_0\coloneqq1$, $e_1\coloneqq i$ and $e_2\coloneqq j$, define for real $v$
\begin{align*}
G(v)_l
\coloneqq
\sum_{\alpha=0}^2 e_\alpha\partial_{l\alpha}v,
\quad
H(v)_{lm}
\coloneqq
\sum_{\alpha,\beta=0}^2e_\alpha\bar e_\beta\partial_{l\alpha}\partial_{m\beta}v.
\end{align*}
The subscript $\fib$ denotes restriction to the spatial variables. For quaternionic Hermitian matrices set
\begin{align*}
(M_\R)_{l\alpha,m\beta}\coloneqq\Rea(\bar e_\alpha M_{lm}e_\beta).
\end{align*}
Write $M:N\coloneqq\Rea\tr(MN)$ for the matrix pairing. The determinant is the Moore determinant, and $C(M)$ represents its derivative. Let $e_T$ denote the time-coordinate unit column.

Let $f$ be a trigonometric polynomial on $\Torus$, normalized by $\|f\|_2=1$ with respect to cell Lebesgue measure. Normalize the Fourier coefficients by $100^{-n}$ and set $g_T\coloneqq e^{-iT|D|}f$. Let $O$ be the orthogonal change to the chosen frame. In a Euclidean lift write $X=O\widetilde X=(x,b)$ and $\xi=O\widetilde\xi=(\xi_\perp,\xi_b)$, where $\widetilde\xi\in(2\pi/100)\ZZ^n$. Thus, for $X\in\R^n/(100O\ZZ^n)$ and $\xi\in(2\pi/100)O\ZZ^n$, the corresponding Euclidean lifts satisfy
\begin{align*}
X\cdot\xi=\widetilde X\cdot\widetilde\xi.
\end{align*}
We periodize and integrate in the original coordinates, expressing each translated vector in the chosen frame. Let $\kappa\coloneqq(|\xi|+\xi_b)/\sqrt2$ and write $v\coloneqq\xi_\perp/\kappa$ when $\kappa>0$. On the Fourier support assume
\begin{align}\label{eq:cap_support}
1/2\le h|\xi|\le2,\qquad\kappa>0,\qquad |v|\le\gamma\le1/40.
\end{align}
Apply the same real orthogonal change of coordinates in all three slots, separately to each real coefficient in the last two slots.
\begin{align*}
\begin{array}{c|c|c}
\text{slot}&\text{physical coordinates}&\text{null coordinates}\\ \hline
0&(T,x,b)&(t,x,s_0)\coloneqq((T+b)/\sqrt2,x,(b-T)/\sqrt2)\\
1,2&(\tau,P,Z)&(Y,P,\mathsf S_1)\coloneqq((\tau+Z)/\sqrt2,P,(Z-\tau)/\sqrt2)
\end{array}
\end{align*}
Thus $T=(t-s_0)/\sqrt2$, $b=(t+s_0)/\sqrt2$, $\tau=(Y-\mathsf S_1)/\sqrt2$ and $Z=(Y+\mathsf S_1)/\sqrt2$. A null column has physical time component $(V_t-V_{s_0})/\sqrt2$. Write $\mathsf X\coloneqq(t,x,s_0)$ and $\omega\coloneqq(Y,P,\mathsf S_1)$. By $|\xi|^2-\xi_b^2=|\xi_\perp|^2$, the phase gradient in $\mathsf X$ is
\begin{align*}
\bigl((\xi_b-|\xi|)/\sqrt2,\xi_\perp^{\mathsf T},(|\xi|+\xi_b)/\sqrt2\bigr)=\kappa(-|v|^2/2,v^{\mathsf T},1),
\end{align*}
Write $e\coloneqq Y/y$ and $\iota_e(\alpha+i\beta)\coloneqq\alpha+ei\beta$. In these coordinates, define
\begin{align}\label{eqdf:wave_modes}
\begin{aligned}
u_\xi
&\coloneqq
\widehat f(\xi)e^{i(X\cdot\xi-T|\xi|)},
\\V^v
&\coloneqq
(1,(v+W)/2,-W\cdot v/2)^{\mathsf T},
\\m_\xi
&\coloneqq
(\kappa/y)^{d/2}\exp(-\kappa y|W-v|^2/2),
\\\chi
&\coloneqq
\sum_\xi V^v m_\xi\iota_e(\overline{u_\xi}),\qquad A_0\coloneqq\chi\chi^*.
\end{aligned}
\end{align}
We compute on the Euclidean lift and transform the columns back to the physical coordinates.
The lattice frequencies and period cell remain those of the original frame.

Let $J_h$ be the periodization of $c_n h^{-n}(1+|X/h|^2)^{-n-2}$, normalized to mass one. Choose a smooth cutoff $0\le g\le1$ with $g(Q)=1$ for $|Q|\le1/100$ and $g(Q)=0$ for $|Q|\ge1/20$. Define
\begin{align}\label{eqdf:wave_current}
\begin{aligned}
A_w
&\coloneqq
g(Q)(J_h*_{X} A_0),
\\A
&\coloneqq
A_w+h^{50n}C(H(r)),\qquad\mu\coloneqq A_{TT}.
\end{aligned}
\end{align}
Let $B_0\coloneqq\lambda|\Phi|^2$, $B\coloneqq H(B_0)$ and $R\coloneqq H_{\fib}(r)$. For $D\coloneqq B_{\fib}+H_{\fib}(u)$, the spatial equation is
\begin{align}\label{eq:spatial_dirichlet}
D>0,\qquad\det D=\lambda\mu,\qquad u|_{\partial\Om_z}=0.
\end{align}
With $c_1=1/2$, $c_2=2$ and $t=1$, the density in \eqref{eqdf:path_densities} is $g_1=\lambda\mu$ by \eqref{eq:wave_density}. Thus \Thmref{thm:periodic_dirichlet} gives a unique real solution smooth up to the moving side wall. For $0\le\theta\le1$ set $M_\theta\coloneqq B+\theta H(u)$ and $D_\theta\coloneqq B_{\fib}+\theta H_{\fib}(u)$. Write $M_1=\begin{pmatrix}\ell&b^*\\b&D\end{pmatrix}$ and define
\begin{align*}
\mathfrak s\coloneqq\ell-b^*D^{-1}b,\qquad\Sigma\coloneqq M_1-\mathfrak s e_Te_T^*.
\end{align*}
Define the fibre energies
\begin{align}\label{eqdf:fibre_energies}
\begin{aligned}
X_0
&\coloneqq
\int_{\Om_z}(-u)\mu\,\dd\zeta,
\\E_z
&\coloneqq
\frac1\lambda\int_{\Om_z}u\int_0^1\det D_\theta\,\dd\theta\,\dd\zeta,
\\F
&\coloneqq
X_0+E_z.
\end{aligned}
\end{align}
\begin{theorem}\label{thm:energy_identity}
The quotient $\rho\coloneqq u/r$ extends smoothly to the side boundary. The function $F$ is smooth on the base. Define the boundary flux by
\begin{align}\label{eqdf:boundary_flux}
\B(z)\coloneqq\int_{\partial\Om_z}\rho G(r)^*A_w G(r)\,\frac{\dd S_{\fib}}{|\nabla_{\fib}r|}.
\end{align}
Then pointwise on the base,
\begin{align}\label{eq:energy_balance}
\Delta_z F+\int_{\Om_z}A:\Sigma\,\dd\zeta=\B(z).
\end{align}
Here $\Delta_z$ is the three-dimensional Laplacian and $G(r)$ is the full gradient encoding. Also,
\begin{align}\label{eq:energy_comparison}
0<\frac{n-1}{n+1}X_0<F<\frac n{n+1}X_0,\qquad A:\Sigma\ge0,\qquad\Delta_z F\le\B(z),\quad\B(z)>0.
\end{align}
The flux satisfies
\begin{align}\label{eq:flux_bound}
\B(z)\le C_n(a/s)^2\int_{\Torus} \sup_{\substack{r=0\\g(Q)>0}}\rho\,s^{2d}\|A_w\|_{\mathbb H^{n+1}\to\mathbb H^{n+1}}\,\dd X.
\end{align}
\end{theorem}

\subsubsection{Quaternionic cofactors}\label{sssec:quaternionic_cofactors}\label{sssec:energy_identity_proof}~~

To prove \Thmref{thm:energy_identity}, we first establish divergence identities for the columns of the cofactor matrix and the wave-flow matrix. These identities yield \eqref{eq:distributional_identity} on moving fibers.

For a quaternionic Hermitian matrix $M$, its Moore determinant equals the product of all real eigenvalues. By maximizing the Rayleigh quotient and iterating this process on the invariant quaternionic orthogonal complement, one obtains a standard orthonormal eigenbasis. The power sums of the eigenvalues are $\Rea\tr(M^j)$; hence, by Newton's identities, $\det M$ is a polynomial in the real coordinates. In particular, even when $M$ is singular or indefinite, the components of the cofactor matrix $C(M)$ defined by
\begin{align}\label{eqdf:cofactor}
C(M):N \coloneqq \left.\frac{\dd}{\dd t}\det(M+tN)\right|_{t=0}
\end{align}
are still polynomials in the real coordinates. When $M>0$, in the full four-slot real representation, each eigenvalue is repeated four times. Differentiating the determinant $(\det M)^4$ of this real representation gives
\begin{align}\label{eq:positive_cofactor}
C(M):N = (\det M)\Rea\tr(M^{-1}N), \qquad C(M)=(\det M)M^{-1}.
\end{align}
The subsequent real differential operators are taken in the three-slot compression.

\begin{lemma}\label{lem:cofactor_identities}
Let
$
M=\begin{pmatrix}\ell & b^* \\ b & D\end{pmatrix},
$
where $D$ is a Hermitian matrix and $e'_1$ is the first basis vector. Then
\begin{align}\label{eq:cofactor_column}
\det M = \ell\det D - b^*C(D)b, \qquad C(M)e'_1 = \binom{\det D}{-C(D)b}.
\end{align}
For any unit column vector $\nu$ and any column vector $q$,
\begin{align}\label{eq:rank_one_update}
\nu^*C(M)\nu = \det(M|_{\nu^\perp}), \qquad C(M+tqq^*)q = C(M)q.
\end{align}
The compression and orthogonality here are understood in the quaternionic sense.
\end{lemma}
\begin{proof}
When $D>0$, set $\mathfrak s \coloneqq \ell - b^*D^{-1}b$. Completing the square gives
\begin{align*}
(\bar l, w^*)M\binom{l}{w}
= (w+D^{-1}bl)^*D(w+D^{-1}bl) + \mathfrak s|l|^2.
\end{align*}
When $\mathfrak s>0$, applying Schur's formula to the four-slot real representation yields
\begin{align*}
(\det M)^4 = (\mathfrak s)^4(\det D)^4.
\end{align*}
Taking the positive fourth root, and then using the polynomial property in $\ell$ of both sides, extends the identity to arbitrary $\ell$, giving
\begin{align*}
\det M = \mathfrak s\det D = \ell\det D - b^*C(D)b.
\end{align*}
Differentiating with respect to $\ell,b$ gives
\begin{align*}
\delta\det M = (\det D)\delta\ell - 2\Rea(\delta b^*C(D)b), \qquad C(M)e'_1 = \binom{\det D}{-C(D)b}.
\end{align*}
Using the polynomial property, both identities extend to arbitrary Hermitian matrices $D$. In a unitary basis whose first column is $\nu$, the upper-left entry of the cofactor matrix yields the first identity in \eqref{eq:rank_one_update}. When $q\ne 0$, take $\nu \coloneqq q/|q|$. In this basis, adding $tqq^*$ changes only $\ell$, so the second identity follows from \eqref{eq:cofactor_column}. The case $q=0$ is immediate.
\end{proof}

\textbf{Column conservation.} For a smooth real-valued function $\varphi$, the divergence of each column of the matrix $C(H(\varphi))_\R$ in the three real slots is zero. Indeed, from \eqref{eq:rank_one_update} one obtains
\begin{align*}
\mathrm d C(M)[qq^*]q = 0.
\end{align*}
The derivative $\mathrm d C(M)[qq^*]$ is a Hermitian matrix, hence
\begin{align*}
q^*\mathrm d C(M)[qq^*] = 0.
\end{align*}
For $I=(l,\alpha)$, let $b_I$ be the quaternionic column vector whose $l$-th component is $e_\alpha$ and whose remaining components are zero. For a real covector $\xi$, let $q \coloneqq \sum_I b_I\xi_I$. After fixing $D^2\varphi$, the following expression is real-linear in $D^3\varphi$.
For $D^3\varphi=\xi^{\otimes3}$ we have $\partial_I H(\varphi)=\xi_I qq^*$ and hence
\begin{align*}
\sum_I b_I^*\partial_I C(H(\varphi))e'_j &= q^*\mathrm d C(H(\varphi))[qq^*]e'_j = 0.
\end{align*}
Polarization gives this quaternionic identity for every real symmetric third-order tensor. In components it reads
\begin{align}\label{eq:cofactor_divergence}
\sum_{l,\alpha}\bar e_\alpha\partial_{l\alpha}C(H(\varphi))_{lj}=0.
\end{align}
Taking the real part after right multiplication by $e_\beta$ yields the divergence of the $(j,\beta)$-th column of $C(H(\varphi))_\R$.

For any Hermitian matrix field $M$, we have
\begin{align}\label{eq:real_pairing}
M : H(v) = M_\R : D^2 v, \qquad
(\nabla w)^{\mathsf T} M_\R \nabla v = \Rea\bigl(G(w)^* M G(v)\bigr).
\end{align}
By linearity, it suffices to verify the first identity by taking $D^2 v = \xi\xi^{\mathsf T}$ in the definition of $M_\R$. If the divergence of each column of $M_\R$ is zero, then by symmetry the divergence of each row is also zero, and hence
\begin{align}\label{eq:divergence_form}
M : H(v) = \divv(M_\R\nabla v).
\end{align}

\subsubsection{Wave density}\label{sssec:wave_density}~~

In zero coordinates, define
\begin{align}\label{eqdf:null_divergence}
\partial_l \coloneqq \frac{\partial_{\omega_{l,1}} - k\partial_{\omega_{l,2}}}{2}, \qquad
\D_j M \coloneqq \sum_l (\partial_{\mathsf X_l} - 2i\partial_l) M_{lj}.
\end{align}
Since $-2i\partial_l=-i\partial_{\omega_{l,1}}-j\partial_{\omega_{l,2}}$, $\D_j M$ equals $\sum_{l,\alpha}\bar e_\alpha\partial_{l\alpha}M_{lj}$. For modes $a,b$, use $V_a\coloneqq V^{v_a}$, $m_a\coloneqq m_{\xi_a}$ and $\chi_a\coloneqq V_a m_a\iota_e(\overline{u_a})$. Write $p_a\coloneqq\kappa_a(-|v_a|^2/2,v_a^{\mathsf T},1)$ for the phase gradient of $u_a$ in $\mathsf X$. Set $c_{ab}+i s_{ab}\coloneqq\overline{u_a}u_b$ and define
\begin{align*}
q_{ab}
&\coloneqq
p_bV_a=-\kappa_b(v_a-v_b)\cdot(W-v_b)/2,
\\U_{ab}
&\coloneqq
(1,(v_a+v_b)/2,-v_a\cdot v_b/2)^{\mathsf T}.
\end{align*}
Let $L_a\coloneqq V_a\cdot\partial_\omega$. Direct differentiation gives
\begin{align}\label{eq:mode_derivatives}
L_aW=\frac{v_a-W}{2Y},\qquad L_a y=\frac1{2e},\qquad L_a e=\frac{e}{2Y},\qquad L_a\overline W=0.
\end{align}
In particular,
\begin{align*}
L_a(y|W-v_b|^2) &= \frac{|W-v_b|^2+(v_a-W)\cdot\overline{(W-v_b)}}{2e} = \frac{(v_a-v_b)\cdot\overline{(W-v_b)}}{2e}.
\end{align*}
By \eqref{eq:mode_derivatives} and \eqref{eqdf:wave_modes}, we obtain
\begin{align}\label{eq:amplitude_derivatives}
L_a\log m_b=-\frac{d}{4Y}+\frac{\overline{q_{ab}}}{2e},\qquad\sum_l\partial_l V_{a,l}=\frac{d}{2Y},\qquad2Y L_a V_b=U_{ab}-V_b.
\end{align}
Since
$
p_a V_a = \kappa_a\big(-|v_a|^2/2 + v_a \cdot (v_a + W)/2 - W \cdot v_a/2\big) = 0,
$
the derivative of $\overline{u_a} u_b$ along the direction $V_a$ involves only $q_{ab}$. Denote $I_{ab} \coloneqq \iota_e(c_{ab} + i s_{ab})$; then
\begin{align*}
(\chi_a \chi_b^*)_{lj} = m_a m_b V_{a,l} I_{ab} \overline{V_{b,j}}.
\end{align*}
Differentiating with respect to the physical coordinates yields
\begin{align}\label{eq:phase_derivative}
\sum_l \partial_{\mathsf X_l}(\chi_a \chi_b^*)_{lj} = m_a m_b q_{ab} e i I_{ab} \overline{V_{b,j}},
\end{align}
because the phase gradient of $\overline{u_a} u_b$ is $p_b - p_a$. When differentiating with respect to the auxiliary coordinates, use the identity
\begin{align*}
I_{ab} \overline{V_{b,j}} = c_{ab} \overline{V_{b,j}} + s_{ab} e V_{b,j} i.
\end{align*}
By \eqref{eq:mode_derivatives} and \eqref{eq:amplitude_derivatives}, we have $L_a \overline{V_b} = 0$ and $L_a(e V_b) = U_{ab}/(2y)$. Therefore,
\begin{align*}
2 L_a(I_{ab} \overline{V_{b,j}}) &= \frac{s_{ab}}{y} U_{ab,j} i, \\
2 \sum_l \partial_l(m_a m_b V_{a,l}) &= 2 m_a m_b \Bigl( L_a \log m_a + L_a \log m_b + \frac{d}{2Y} \Bigr) = m_a m_b \frac{\overline{q_{ab}}}{e}.
\end{align*}
Since $m_a m_b V_{a,l}$ commutes with $k$, the product rule can be applied. Moreover, since $i\overline{q_{ab}}/e = q_{ab} e i$ and $i U_{ab,j} i = -\overline{U_{ab,j}}$, we have
\begin{align*}
-2i \sum_l \partial_l(\chi_a \chi_b^*)_{lj} &= -i m_a m_b \left( \frac{\overline{q_{ab}}}{e} I_{ab} \overline{V_{b,j}} + \frac{s_{ab}}{y} U_{ab,j} i \right) = -m_a m_b q_{ab} e i I_{ab} \overline{V_{b,j}} + \frac{m_a m_b s_{ab}}{y} \overline{U_{ab,j}}.
\end{align*}
Adding this to \eqref{eq:phase_derivative}, the terms containing $q_{ab}$ cancel each other. Since $U_{ab}$ is a real vector, we obtain
\begin{align}\label{eq:mode_pair}
\D_j(\chi_a \chi_b^*) = \frac{m_a m_b s_{ab}}{y}\,U_{ab,j}.
\end{align}
Since $U_{ba} = U_{ab}$ and $s_{ba} = -s_{ab}$, summing \eqref{eq:mode_pair} and using \eqref{eqdf:null_divergence} yields $\D_j A_0 = 0$. Taking the real part after right multiplication by $e_\beta$ yields the conservation law for each real column. Applying an orthogonal transformation simultaneously to the coordinates and column vectors leaves the divergence invariant.

Differentiating $\Phi$ and $W$ in the null coordinates gives
\begin{align}\label{eq:wave_tangency}
(\partial_\omega\Phi)V^v=0,\qquad(\partial_\omega W)V^v=(v-W)/(2Y).
\end{align}
Since $Q=\Phi/a$, \eqref{eq:wave_tangency} gives $(\partial Q)\chi=0$, and hence $(\partial\Phi)A_0=0$. For any real-valued smooth function $\varphi$ of $Q$, we have
\begin{align*}
G(\varphi(Q)) &= 2(\partial Q)^*(\partial_{\bar Q}\varphi)i, \qquad G(\varphi(Q))^*\chi = 0.
\end{align*}
This gradient is independent of $X$, so $G(\varphi(Q))^*(J_h *_{X} A_0)=0$. Taking $\varphi(Q)=100|Q|^2$, \eqref{eqdf:wave_current} gives
\begin{align}\label{eq:current_tangency}
G(100|Q|^2)^*\chi = 0, \qquad A_wG(100|Q|^2)=0.
\end{align}
When $\varphi=g$, the above gradient identity eliminates the terms containing derivatives of the cutoff function in the divergence of $A_w$. Convolution with respect to $X$ preserves the divergence of each real column. Therefore, $A_w\ge 0$, and the divergence of each of its real columns is zero. Furthermore,
\begin{align*}
B = 4\lambda(\partial\Phi)^*(\partial\Phi), \qquad A_wB=0.
\end{align*}

\textbf{Spatial block and the full null space.} 
Denote $D_W\coloneqq 1+W\cdot W/2$, $L\coloneqq(10W,10Q)$, and $J\coloneqq \partial_{(\tau,P,Z)}L$. From \eqref{eqdf:fibre_coordinates} we obtain the inverse coordinate transformation
\begin{align}\label{eqdf:fibre_chart}
\begin{gathered}
Y = (\sqrt{2}\tau + aQ)/D_W, \qquad P=WY, \qquad Z=\sqrt{2}Y-\tau, \\
\U \coloneqq \{(W,Q):|W|^2+|Q|^2<1/100\}.
\end{gathered}
\end{align}
On $\overline{\U}$, we have $1<y/s<2$. Both the coordinate transformation and its inverse are smooth maps, and $J_{\fib}$ is invertible. By the chain rule for complex variables, we obtain
\begin{align}\label{eq:fibre_derivatives}
H(r)=4J^*J, \qquad G(r)=2J^*Li.
\end{align}
Differentiating with respect to $W,Q$ yields the column vector
\begin{align*}
k_0\coloneqq\big(1,\sqrt{2}W/D_W,2/D_W-1\big)^{\mathsf{T}}.
\end{align*}
Therefore,
\begin{align}\label{eq:null_identities}
Jk_0=0, \quad Bk_0=0, \quad k_0^*G(r)=0.
\end{align}
The column vector $k_0$ spans the quaternionic null space of $H(r)$, and its first component is $1$. Therefore, by \eqref{eq:cofactor_column} and spectral decomposition, we obtain
\begin{align}\label{eq:regularizing_cofactor}
C(H(r))=(\det R)k_0k_0^*, \qquad \det R = \frac{4^n10^{2n}|D_W|^2}{2a^2y^{2d}}.
\end{align}
Indeed, in the exterior product of the differentials of $P=WY$ and $Y$, the terms containing $\dd Y$ in $\dd P$ vanish. Since $\partial_QY=a/D_W$,
\begin{align}\label{eq:fibre_jacobian}
\begin{aligned}
\det_{\Ck}\frac{\partial(P,Y)}{\partial(W,Q)}
&=
\frac{aY^d}{D_W},
\\\det_{\Ck}\frac{\partial(P,Z)}{\partial(W,Q)}
&=
\frac{\sqrt2\,aY^d}{D_W}.
\end{aligned}
\end{align}
The real Jacobian is therefore $2a^2y^{2d}/|D_W|^2$.
By \eqref{eq:fibre_derivatives}, $R=4J_{\fib}^*J_{\fib}$ has the determinant in \eqref{eq:regularizing_cofactor}. By \eqref{eq:null_identities}, the cofactor annihilates $B$ and $G(r)$. The cofactor is positive semidefinite by \eqref{eq:regularizing_cofactor}. By \eqref{eq:cofactor_divergence}, \eqref{eq:mode_pair} and \eqref{eqdf:wave_current}, $A\ge0$, $AB=0$ and the real columns of $A_\R$ are divergence free.

\textbf{The space equation.} In physical coordinates $V^v_T=(1+W\cdot v/2)/\sqrt2$. Let $S_0,S_1$ be the real-symbol Fourier multipliers with symbols $m_\xi\Rea V^v_T$ and $m_\xi\Imk V^v_T$, and zero off the support. The two real planes $\iota_e(\Ci)$ and $k\iota_e(\Ci)$ are orthogonal. By \eqref{eqdf:wave_modes} and \eqref{eqdf:wave_current},
\begin{align}\label{eq:wave_density}
\begin{aligned}
\chi_T
&=
\iota_e(\overline{S_0g_T})+k\iota_e(\overline{S_1g_T}),
\\\mu
&=
g(Q)J_h*_{X}(|S_0g_T|^2+|S_1g_T|^2)+h^{50n}\det R>0.
\end{aligned}
\end{align}
The real and $k$ components of $m_\xi V_T^v$ give the two symbols in Appendix~\ref{sec:periodic_dirichlet}. The regularizing term is $h^{50n}\det R$ by \eqref{eq:regularizing_cofactor}. The spatial background has rank one, so $\det B_{\fib}=0$ for $n\ge2$. Hence $g_1=\lambda\mu$ in \eqref{eqdf:path_densities}. By \Thmref{thm:periodic_dirichlet} and \eqref{eq:barrier_estimate}, throughout $\Om_z$ we have
\begin{align*}
b_+r\le u\le b_-r<0,\qquad0<b_-\le\rho\le b_+.
\end{align*}
Here $b_+\ge b_->0$. Since $u$ is smooth and vanishes on the regular level set $r=0$, the quotient $\rho$ extends smoothly to that set.

\subsubsection{The energy balance}\label{sssec:energy_balance}~~

Let $N\coloneqq(D^{-1}b,\ I_n)$. Completing the square gives
\begin{align*}
\Sigma=\begin{pmatrix}b^*D^{-1}b&b^*\\b&D\end{pmatrix}=N^*DN\ge0.
\end{align*}
By \eqref{eq:cofactor_column} and \eqref{eq:spatial_dirichlet}, $\det M_1=\mathfrak s\det D=\lambda\mu\mathfrak s$. Using $A:B=0$ and $\mu=A_{TT}$ we obtain
\begin{align}\label{eq:schur_identity}
A:H(u)=A:M_1=A:\Sigma+\mathfrak s\mu=A:\Sigma+\lambda^{-1}\det M_1,\qquad A:\Sigma\ge0.
\end{align}
By \eqref{eqdf:wave_current} and \eqref{eq:regularizing_cofactor},
\begin{align}\label{eq:square_identity}
A:\Sigma=g(Q)\int_{\Torus}J_h(X-X')\,|D^{1/2}N\chi(T,X',\tau,P,Z)|^2\,\dd X'+h^{50n}(\det R)|D^{1/2}Nk_0|^2.
\end{align}
Here $D,N$ are evaluated at $(T,X,\tau,P,Z)$, and $\chi$ in the integral is evaluated at $(T,X',\tau,P,Z)$.

\textbf{Side-wall compression.} The quaternionic unit column representing the outward normal is $\nu\coloneqq G(r)/|\nabla r|$. At the boundary $u=r\rho$, so
\begin{align}\label{eq:boundary_hessian}
H(u)=\rho H(r)+G(r)G(\rho)^*+G(\rho)G(r)^*.
\end{align}
The last two terms in \eqref{eq:boundary_hessian} vanish after compression to $\nu^\perp$. By \eqref{eq:null_identities}, $k_0\in\nu^\perp$ and $(B+\theta\rho H(r))k_0=0$. Thus
\begin{align}\label{eq:boundary_compression}
\nu^*C(M_\theta)\nu=\det\big((B+\theta\rho H(r))|_{\nu^\perp}\big)=0.
\end{align}
The compression is essential, since on the boundary $M_\theta k_0=\theta G(r)G(\rho)^*k_0$.

Define
\begin{align}\label{eqdf:composite_matrix}
\M\coloneqq\lambda^{-1}\int_0^1 C(M_\theta)\,\dd\theta-A.
\end{align}
By \eqref{eq:cofactor_divergence} and \eqref{eqdf:composite_matrix}, the columns of $\M_\R$ are divergence free. Also, $C(M_\theta)_{TT}=\det D_\theta$ by \eqref{eq:rank_one_update}. By \eqref{eqdf:cofactor},
\begin{align*}
\int_0^1 C(M_\theta):H(u)\,\dd\theta=\det M_1-\det B=\det M_1.
\end{align*}
Here $\det B=0$ and the determinant is polynomial in $\theta$. By \eqref{eqdf:fibre_energies}, \eqref{eq:schur_identity} and \eqref{eq:boundary_compression},
\begin{align}\label{eq:matrix_identities}
\begin{gathered}
F=\int_{\Om_z}u\M_{TT}\,\dd\zeta,\qquad
\M:H(u)=-A:\Sigma,\\
G(r)^*\M G(r)=-G(r)^*A_w G(r).
\end{gathered}
\end{align}
The identity for $G(r)^*\M G(r)$ in \eqref{eq:matrix_identities} holds on the side wall, where \eqref{eq:regularizing_cofactor} gives $C(H(r))G(r)=0$.

Write $m\coloneqq \M_\R$ and extend $\mathbf1_{\Om}u m_{IJ}$ by zero. 
Real component indices $I, J$ run through all components of the base-space variables and fiber variables. In the interior of the base space, using the zero trace of $u$ on the lateral boundary and the row conservation property, one obtains in the sense of distributions
\begin{align*}
\sum_J \partial_J(\mathbf1_{\Om}u m_{IJ}) = \mathbf1_{\Om}\sum_J m_{IJ}\partial_J u.
\end{align*}
Using $\partial_I\mathbf1_{\Om} = -\delta(r)\partial_I r$ and the relation $\nabla u = \rho\nabla r$ on the lateral boundary, \eqref{eq:real_pairing} and \eqref{eq:matrix_identities} give
\begin{align}\label{eq:distributional_identity}
\begin{aligned}
\sum_{I,J}\partial_I\partial_J(\mathbf1_{\Om}u m_{IJ})
&=
\mathbf1_{\Om}\M:H(u) - \rho G(r)^*\M G(r)\,\delta(r)
\\&=
-\mathbf1_{\Om}A:\Sigma + \rho G(r)^*A_wG(r)\,\delta(r).
\end{aligned}
\end{align}
Since $u = 0$ on the lateral boundary, the boundary term vanishes at the first differentiation. The second differentiation uses the boundary trace of $\M$ taken from the interior of the region.

Take a test function $\eta \in C_c^\infty(\{z : a < s < 4\})$, and pair it with both sides of \eqref{eq:distributional_identity}. As $z$ ranges over $\operatorname{supp}\eta$, the union of the corresponding closed fibers is compact; hence one can introduce a cutoff function identically equal to $1$ in a neighborhood of this compact set. Since the only nonzero component of $H(\eta)$ is $\Delta_z\eta$ in the $TT$-position, \eqref{eq:matrix_identities} gives
\begin{align*}
\left\langle\sum_{I,J}\partial_I\partial_J(\mathbf1_{\Om}u m_{IJ}),\eta\right\rangle
&=
\int_{\Om}u\M_{TT}\Delta_z\eta\,\dd\zeta\,\dd z = \int F(z)\Delta_z\eta(z)\,\dd z.
\end{align*}
For the boundary term, fix $z$ and decompose the measure along the fibers to obtain
\begin{align*}
\delta(r)\,\dd\zeta = \frac{\dd S_{\fib}}{|\nabla_{\fib}r|}.
\end{align*}
The numerator in the boundary term uses the full gradient $G(r)$, while the denominator uses the gradient along the fibers. The Jacobian matrix of the coordinate chart $(z,X,W,Q)$ has a block triangular structure. By \eqref{eq:fibre_jacobian}, we obtain
\begin{align}\label{eq:coarea_formula}
\delta(r)\,\dd P\,\dd Z = \frac{2a^2y^{2d}}{|D_W|^2}\frac{\dd S_{1/10}(W,Q)}{20}.
\end{align}
Here, $\dd S_{1/10}$ denotes the surface measure on the $(2n-1)$-dimensional sphere of radius $1/10$, on which $|\nabla_{(W,Q)}r| = 20$. From \eqref{eqdf:boundary_flux} and \eqref{eq:distributional_identity}, we obtain
\begin{align*}
\int F\Delta_z\eta\,\dd z = \int\eta(z)\left(\B(z) - \int_{\Om_z}A:\Sigma\,\dd\zeta\right)\dd z.
\end{align*}
This proves that \eqref{eq:energy_balance} holds in the sense of distributions.
By \Thmref{thm:periodic_dirichlet}, the pullback of $u$ to the fixed domain is jointly smooth up to the wall. The quotient $\rho$ has the same regularity by the integral formula following \eqref{eq:barrier_estimate}. Using \eqref{eqdf:fibre_chart} and \eqref{eq:coarea_formula}, we can therefore differentiate the integrals on the fixed ball and sphere, locally uniformly in $z$. All terms in \eqref{eq:energy_balance} are smooth, so the identity holds pointwise.

The sign of the boundary term also follows from the divergence identity
\begin{align*}
\divv\big(u m\nabla\eta-\eta m\nabla u\big)=u\M_{TT}\Delta_z\eta-\eta\M:H(u).
\end{align*}
The outward flux is $-\eta\rho G(r)^*\M G(r)/|\nabla r|$. 
Multiplying by $\dd S=|\nabla r|\delta(r)\dd z\,\dd\zeta$ and using \eqref{eq:matrix_identities} gives the same boundary contribution.

\subsubsection{Energy and flux}\label{sssec:energy_flux}~~

Since $B_{\fib}$ has rank $1$, from $D_\theta = \theta D + (1-\theta)B_{\fib}$ we obtain
\begin{align*}
\det D_\theta = \theta^n \det D + (1-\theta)\theta^{n-1}C(D) : B_{\fib}.
\end{align*}
When $\theta > 0$, this rank-one identity follows from the determinant formula. Since both sides are polynomials in $\theta$, the identity also holds at $\theta = 0$. Let
\begin{align*}
I \coloneqq \int_{\Om_z} (-u)C(D) : B_{\fib}\,\dd\zeta.
\end{align*}
Integrating \eqref{eqdf:fibre_energies} with respect to $\theta$ and then using \eqref{eq:spatial_dirichlet}, we obtain
\begin{align*}
E_z &= \frac{1}{\lambda}\int_{\Om_z} u\left( \frac{\det D}{n+1} + \frac{C(D) : B_{\fib}}{n(n+1)} \right)\dd\zeta = -\frac{X_0}{n+1} - \frac{I}{\lambda n(n+1)}.
\end{align*}
By \eqref{eq:positive_cofactor}, $C(D):D=n\det D$. Applying \eqref{eq:cofactor_divergence} and \eqref{eq:divergence_form} on each fibre and using the zero trace of $u$, we obtain
\begin{align*}
n\lambda X_0-I &= \int_{\Om_z}(-u)C(D):H_{\fib}(u)\,\dd\zeta = \int_{\Om_z}G_{\fib}(u)^*C(D)G_{\fib}(u)\,\dd\zeta.
\end{align*}
Substituting into $F=X_0+E_z$ gives
\begin{align}\label{eq:exact_energy}
\begin{aligned}
F
&=
\frac n{n+1}X_0-\frac I{\lambda n(n+1)}
\\&=
\frac{n-1}{n+1}X_0+\frac{n\lambda X_0-I}{\lambda n(n+1)}
\\&=
\frac{n-1}{n+1}X_0+\frac1{\lambda n(n+1)}\int_{\Om_z}G_{\fib}(u)^*C(D)G_{\fib}(u)\,\dd\zeta.
\end{aligned}
\end{align}
By \eqref{eq:wave_density} and \eqref{eq:barrier_estimate}, $\mu>0$ and $u<0$ in the fibre, so $X_0>0$. Since $C(D)>0$ and $B_{\fib}$ is positive semidefinite of rank one, $I>0$. The zero trace and $u<0$ imply $G_{\fib}(u)\ne0$ on an open set. Thus
\begin{align*}
0<\frac{n-1}{n+1}X_0<F<\frac{n}{n+1}X_0
\end{align*}
by \eqref{eq:exact_energy}, since $n\lambda X_0-I>0$. Also, \eqref{eq:square_identity} gives $A:\Sigma\ge0$ and \eqref{eq:energy_balance} gives $\Delta_z F\le\B(z)$.

\textbf{Scalar wall formula.} Let $r_1\coloneqq100|W|^2$. By \eqref{eq:current_tangency}, $G(r)^*\chi=G(r_1)^*\chi$. Using $G(r_1)=200(\partial W)^*W i$ and the second identity in \eqref{eq:wave_tangency}, we obtain
\begin{align*}
G(r)^*\chi=-100 i\,Y^{-1}\sum_\xi\big(\bar W\cdot(v-W)\big)m_\xi\iota_e(\overline{u_\xi}).
\end{align*}
Let $L_0,L_1$ be real-symbol multipliers with symbols $m_\xi\Rea(\bar W\cdot(v-W))$ and $m_\xi\Imk(\bar W\cdot(v-W))$, and zero off the support.
By the orthogonality of these two planes and \eqref{eqdf:wave_current}, we obtain
\begin{align}\label{eq:boundary_multipliers}
G(r)^* A_w G(r) = \frac{10^4}{y^2} g(Q)\,J_h *_{X} \big( |L_0 g_T|^2 + |L_1 g_T|^2 \big).
\end{align}
When $r = 0$ and $g(Q) > 0$,
\begin{align*}
|W| > \sqrt{3}/20 > 1/40, \qquad \Rea(\bar W\cdot(v-W)) \le |W|(|v|-|W|) < 0.
\end{align*}
Therefore, at each such auxiliary point, $L_0 g_T$ is a nonzero trigonometric polynomial. Since $J_h > 0$, the convolution in \eqref{eq:boundary_multipliers} is strictly positive. The set $\{|Q| < 1/100\}$ has positive surface measure, and $\rho > 0$, hence $\B(z) > 0$. This proves \eqref{eq:energy_comparison}.
By \eqref{eqdf:boundary_flux}, \eqref{eq:coarea_formula} and \eqref{eq:boundary_multipliers},
\begin{align}\label{eq:scalar_flux}
\B(z)=10^3a^2\int_{\Torus}\int_{\partial\U} \frac{y^{2d-2}}{|D_W|^2}\rho g(Q) J_h*_{X}\big(|L_0g_T|^2+|L_1g_T|^2\big)\,\dd S_{1/10}\,\dd X.
\end{align}
Alternatively, $\partial_{(\tau,P,Z)}W=Y^{-1}(-W/\sqrt2,I_d,-W/\sqrt2)$ gives
\begin{align}\label{eq:wall_gradient}
|G(r_1)|^2=4\cdot10^4|W|^2(1+|W|^2)/y^2.
\end{align}
By \eqref{eq:current_tangency}, $A_wG(r)=A_wG(r_1)$. Since $y\eqsim s$ and $|D_W|\eqsim1$, \eqref{eqdf:boundary_flux}, \eqref{eq:wall_gradient} and \eqref{eq:coarea_formula} give
\begin{align*}
\B(z)
&\lesssim_n
a^2s^{2d-2}\int_{\Torus} \int_{\partial\U\cap\{g(Q)>0\}}\rho\|A_w\|\,\dd S_{1/10}\,\dd X
\\&\lesssim_n
(a/s)^2\int_{\Torus} \sup_{\substack{r=0
\\g(Q)>0}}\rho s^{2d}\|A_w\|\,\dd X.
\end{align*}
The quaternionic operator norm bounds the three-slot real compression. This proves \eqref{eq:flux_bound} and completes the proof of \Thmref{thm:energy_identity}. \qed

\subsection{Gaussian amplitudes and energy estimates}\label{ssec:amplitude_estimates}~~

Let $\Lambda\coloneqq s/h$ be the scale ratio and $\delta\coloneqq\Lambda^{-1/2}$ the Gaussian width. Write $\ell\coloneqq y/s\in[1,2]$. Then $h/\delta=s\delta=\sqrt{hs}$.
Fix $K\ge10000$, so $\delta\le1/100$. Write $\eta\coloneqq h\xi$, $\widetilde\kappa\coloneqq h\kappa=(|\eta|+\eta_b)/\sqrt2$ and $v(\eta)\coloneqq\eta_\perp/\widetilde\kappa$. Write $b_j$ for the real and $k$ coefficients of $V^v$ in the physical frame, starting with the time coefficients
\begin{align*}
b_0\coloneqq(1+\Rea W\cdot v/2)/\sqrt2,\qquad b_1\coloneqq\Imk W\cdot v/(2\sqrt2).
\end{align*}
For $\eta_b>0$ define
\begin{align}\label{eqdf:gaussian_amplitudes}
\begin{aligned}
m_j(\eta,W,Q)
&\coloneqq
b_j(\widetilde\kappa/\ell)^{d/2} \exp\big(-\widetilde\kappa\ell|W-v|^2/(2\delta^2)\big),
\\\M_j(X,W,Q)
&\coloneqq
m_j(hD,W,Q)g_T(X).
\end{aligned}
\end{align}
Here $D$ in $hD$ denotes the Fourier frequency operator. The formula for $\M_j$ uses only the frequencies of $g_T$. By \eqref{eqdf:wave_modes}, $b_jm_\xi=(hs)^{-d/2}m_j(h\xi,W,Q)$. The two real planes $\iota_e(\Ci)$ and $k\iota_e(\Ci)$ are orthogonal, so
\begin{align}\label{eq:wave_amplitudes}
|\chi|^2=(hs)^{-d}\sum_j|\M_j|^2,\qquad|\chi_T|^2=(hs)^{-d}(|\M_0|^2+|\M_1|^2),
\end{align}
We have $\|A_0\|=|\chi|^2$. Set $\cC\coloneqq\{|\Rea W|\le1/25,\ |\Imk W|\le\delta,\ |Q|\le1/400\}$ and $\dd\nu\coloneqq\dd W\,\dd Q$.
\begin{align}\label{eqdf:amplitude_mass}
\begin{aligned}
\cP_0
&\coloneqq
\Lambda^d\int_{\cC}\|\M_0(\cdot,W,Q)\|_{p_c}^{p_c}\,\dd\nu,
\\\W(T)
&\coloneqq
\|g_T\|_{p_c}^{p_c}.
\end{aligned}
\end{align}
\begin{theorem}\label{thm:amplitude_bounds}
With the data of \Thmref{thm:energy_identity}, let $b_*\coloneqq \tfrac32+\tfrac1{2n}$. For every $K\ge10000$ and $a<s<4$,
\begin{align}\label{eq:frame_bounds}
c\Lambda^{-1}\W(T)\le\cP_0\le C\W(T),
\end{align}
\begin{align}\label{eq:energy_bounds}
ca^2\cP_0\le F\le C a^2\Lambda^{b_*+d/n}\W(T),
\end{align}
\begin{align}\label{eq:flux_decay}
0<\B(z)\le C(a/s)^2\Lambda^{d+b_*}e^{-c\Lambda}\W(T),\qquad\Delta_z F\le C s^{-2}e^{-c'\Lambda} F.
\end{align}
The constants are independent of $K,h,f,T,\tau$, the spatial frame, and the cap width $\gamma\le1/40$. Both powers in \eqref{eq:frame_bounds} are attained up to constants along families of the data.
\end{theorem}

\subsubsection{Amplitude kernels and recovery}\label{sssec:amplitude_recovery}\label{sssec:scale_bounds_proof}~~

In the proof of \Thmref{thm:amplitude_bounds}, we recover $g_T$ from $\M_0$ for the lower bound in \eqref{eq:frame_bounds}. For the lower bound in \eqref{eq:energy_bounds} we also estimate the oscillation of $\M_0$ on ellipsoids.

Choose $\zeta\in C_c^\infty(\R^n)$ equal to one on the rescaled set in \eqref{eq:cap_support} with $\gamma=1/40$ and supported where $1/4<|\eta|<4$, $\eta_b>0$ and $|v|<3/100$. We use \eqref{eqdf:gaussian_amplitudes} for $m_j$ on the fixed open neighbourhood
\begin{align*}
\Nn&\coloneqq\{\eta:1/5<|\eta|<5,\ \eta_b>0,\ |v|<4/125\}
\end{align*}
of $\supp\zeta$. We extend the products $\zeta m_j$ by zero outside $\Nn$. For real $u_0$ with $|u_0|\le1/10$, let
\begin{align}\label{eqdf:local_coordinates}
b(u_0)\coloneqq\frac{\sqrt2 u_0}{1-|u_0|^2/2},\qquad L_{u_0}(z',t)\coloneqq(t b(u_0)+\delta z',t),
\end{align}
\begin{align}\label{eqdf:periodic_kernel}
A_{u_0,h}(X)\coloneqq\sum_{k\in\ZZ^n} \frac{h^{-n}\delta^d}{(1+|L_{u_0}^{\mathsf T}(X+100k)/h|^2)^{n+2}}.
\end{align}
In each periodic image, $100k$ is added in the original coordinates before expressing the resulting vector in the chosen frame. By \eqref{eqdf:local_coordinates} and \eqref{eqdf:periodic_kernel}, using $|\det L_{u_0}|=\delta^d$ gives
\begin{align}\label{eq:kernel_mass}
\|A_{u_0,h}\|_{L^1(\Torus)}=\int_{\R^n}(1+|Y|^2)^{-n-2}\,\dd Y\lesssim_n 1.
\end{align}
When $\eta = L_{u_0}(z', t)$ lies in the support of the cutoff function, $t \eqsim 1$. Denote
\begin{align*}
V_0(b) \coloneqq \frac{\sqrt{2}b}{1 + \sqrt{1 + |b|^2}},
\end{align*}
then $v = V_0(\eta_\perp / t)$, and $V_0(b(u_0)) = u_0$. Therefore,
\begin{align*}
|z'| \eqsim \frac{|v - u_0|}{\delta}, \qquad \frac{v - u_0}{\delta} = \int_0^1 \mathrm d V_0(b(u_0) + \theta\delta z'/t)(z'/t)\,\dd \theta.
\end{align*}
On the fixed ball involved here, all derivatives of $V_0$ and of its inverse map are bounded. Since $|\delta z'| \lesssim 1$, differentiating under the integral sign gives
\begin{align*}
\Bigl|\partial_{z',t}^\beta \frac{v - u_0}{\delta}\Bigr| \le C_\beta (1 + |z'|).
\end{align*}
By \eqref{eqdf:fibre_chart}, all derivatives of $\ell$ with respect to $W,Q$ are uniformly bounded. 
Indeed, $a/s \le 1$, and on the closed fiber, the moduli in the numerator and denominator of the following formula both have positive lower bounds:
\begin{align*}
\ell = \frac{|\sqrt{2}\tau/s + (a/s)Q|}{|1 + W \cdot W/2|}.
\end{align*}
Taking $u_0 = \Rea W$, we obtain
\begin{align*}
\frac{|W-v|^2}{\delta^2} = \frac{|u_0-v|^2}{\delta^2} + \frac{|\Imk W|^2}{\delta^2} \eqsim |z'|^2 + \frac{|\Imk W|^2}{\delta^2}.
\end{align*}
Both $\widetilde\kappa$ and $\ell$ have positive lower bounds. Differentiating \eqref{eqdf:gaussian_amplitudes} produces at most polynomial factors in $1 + |z'| + |\Imk W|/\delta$, which are absorbed by the Gaussian decay.
For each fixed $j$ and multi-index $\beta$, we have
\begin{align}\label{eq:symbol_estimates}
\bigl|\partial_{z',t}^\beta [(\zeta m_j) \circ L_{u_0}]\bigr| \le C_\beta e^{-c_\beta |z'|^2 - c_\beta |\Imk W|^2/\delta^2}.
\end{align}
The above estimate remains valid when $|\Rea W - u_0| \le C\delta$. After fixing $u_0$, it also remains valid if one first applies $\delta\nabla_W$ or $\nabla_Q$ before differentiating with respect to the frequency variable. When $|W| \ge \sqrt{3}/20$, an additional decay factor $e^{-c'\Lambda}$ appears on the right-hand side, since on $\supp\zeta$,
\begin{align*}
|W - v| \ge \sqrt{3}/20 - 3/100 > 0.
\end{align*}
These estimates hold uniformly on the closed fiber.

\textbf{Kernel estimates.} In the inverse Fourier transform, make the change of variables $\eta = L_{u_0}(z',t)$, and integrate by parts using $(1 - \Delta_{z',t})^{n+2}$. 
By \eqref{eq:symbol_estimates}, all derivatives up to order $2n+4$ are uniformly integrable; hence
\begin{align*}
\left| h^{-n} \int_{\R^n} e^{iX\cdot\eta/h} (\zeta m_j)(\eta,W,Q)\,\dd\eta \right|
\lesssim \frac{h^{-n}\delta^d e^{-c|\Imk W|^2/\delta^2}}{(1+|L_{u_0}^{\mathsf T} X/h|^2)^{n+2}}.
\end{align*}
After incorporating the factor $(2\pi)^{-n}$, the Fourier coefficients of the resulting periodized function are $100^{-n}\allowbreak(\zeta m_j)(h\xi,W,Q)$. Convolution on $\Torus$ yields
\begin{align}\label{eq:amplitude_kernel}
|\M_j(X,W,Q)| \le C e^{-c|\Imk W|^2/\delta^2} (A_{u_0,h} * |g_T|)(X).
\end{align}
When $|W| \ge \sqrt{3}/20$, using the additional decay factor $e^{-c'\Lambda}$ in the symbol estimate, and performing the same integration by parts and periodization, yields
\begin{align}\label{eq:far_amplitude}
|\M_j(X,W,Q)| \le C e^{-c'\Lambda} (A_{u_0,h} * |g_T|)(X).
\end{align}
Since $|L_{u_0}^{\mathsf T} X| \ge c\delta|X|$ and $h/\delta = s\delta \le s$, for each fixed $D_0 \ge 1$, we have
\begin{align}\label{eq:kernel_comparison}
A_{u_0,h} \le C_{D_0} \Lambda^{(n+1)/2} J_{D_0 s}, \qquad (D_0 s/h)^n \delta^d = D_0^n \Lambda^{(n+1)/2}.
\end{align}
Here $J_l$ denotes the kernel obtained by rescaling the normalized periodic kernel $J_h$ to length $l$. Comparing the two periodized series term by term yields the above estimate.

\textbf{Continuous inversion.} Take a smooth function $0 \le \vartheta \le 1$ such that it equals $1$ when $|u_0| \le 7/200$ and equals $0$ when $|u_0| \ge 1/25$. For $\eta \in \Nn$, define
\begin{align*}
I(\eta) \coloneqq \Lambda^d \int_{\cC} \vartheta(\Rea U) m_0(\eta,U,L)^2\,\dd U\,\dd L.
\end{align*}
Extend the integrand by zero outside $|\Rea U| \le 1/25$ in the $\Rea U$-variable. Making the change of variables $U = v(\eta) + \delta Z_0$, and using $\Lambda^d\delta^{2d} = 1$, we obtain
\begin{align*}
I(\eta) = \int_{\substack{|\Imk Z_0| \le 1 \\ |L| \le 1/400}} \vartheta(v + \delta\Rea Z_0) b_0^2 \Bigl(\frac{\widetilde\kappa}{\ell}\Bigr)^d e^{-\widetilde\kappa\ell|Z_0|^2}\,\dd Z_0\,\dd L.
\end{align*}
Here, on the support of $\vartheta$, both $b_0$ and $\ell$ are evaluated at the points after the change of variables. At this point $|U| \le 1/25 + \delta$; by \eqref{eqdf:fibre_chart}, all derivatives of $\ell$ are uniformly bounded. Every $\beta$-th partial derivative of the integrand with respect to $\eta$ is controlled by
\begin{align*}
C_\beta (1 + |Z_0|)^{M_\beta} e^{-c|Z_0|^2}.
\end{align*}
When $|Z_0| \le 1/4$,
\begin{align*}
|v + \delta\Rea Z_0| \le 4/125 + 1/400 < 7/200,
\end{align*}
hence $\vartheta = 1$ and $b_0 \ge 1/2$. Since $\widetilde\kappa \eqsim 1$ and $1 \le \ell \le 2$, integrating over this fixed ball and differentiating under the integral sign yields
\begin{align}\label{eq:inverse_symbol_bounds}
c \le I(\eta) \le C, \qquad |\partial_\eta^\beta I(\eta)| + |\partial_\eta^\beta (1/I)(\eta)| \le C_\beta.
\end{align}

Extend $\zeta m_0 / I$ by zero outside $\Nn$. Since $\zeta(h\xi) = 1$ on $\supp\widehat f$, computing Fourier coefficients gives
\begin{align}\label{eq:amplitude_recovery}
g_T = \Lambda^d \int_{\cC} \vartheta(\Rea U) \Bigl(\frac{\zeta m_0(\cdot,U,L)}{I}\Bigr)(hD) \M_0(\cdot,U,L)\,\dd U\,\dd L.
\end{align}
For $H \in L^2(\Torus \times \cC)$, denote by $\mathcal S H$ the expression obtained by replacing $\M_0$ on the right-hand side of \eqref{eq:amplitude_recovery} by $H$. For each fixed $h$, only finitely many lattice frequencies are involved. By \eqref{eq:inverse_symbol_bounds} and the proof of \eqref{eq:amplitude_kernel}, the $L^1$ norms of the multiplier kernels used in inversion are uniformly bounded. Since $|\cC| \eqsim \delta^d$, we have
\begin{align*}
\|\mathcal S H\|_\infty \le C \Lambda^d \delta^d \|H\|_\infty = C \Lambda^{d/2}\|H\|_\infty.
\end{align*}
To obtain the $L^2$ estimate, use the inequality valid on the frequency support of $\zeta$,
\begin{align*}
\int_{\cC} |m_0(\eta,U,L)|^2\,\dd U\,\dd L \le C \delta^{2d}.
\end{align*}
Applying the Cauchy--Schwarz inequality at each lattice frequency gives
\begin{align*}
|\widehat{\mathcal S H}(\xi)|^2 \lesssim \Lambda^{2d}\delta^{2d} \int_{\cC} |\widehat H(\xi,U,L)|^2\,\dd U\,\dd L.
\end{align*}
By Parseval's identity,
\begin{align*}
\|\mathcal S H\|_2 \le C \Lambda^{d/2}\|H\|_2.
\end{align*}
Interpolating and using \eqref{eq:amplitude_recovery}, \eqref{eqdf:amplitude_mass} and $dp_c/2=n$ gives
\begin{align*}
\W(T)=\|g_T\|_{p_c}^{p_c} &\le C\Lambda^n\|\M_0\|_{L^{p_c}(\Torus\times\cC)}^{p_c} = C\Lambda^{n-d}\cP_0=C\Lambda\cP_0.
\end{align*}

For arbitrary periodic $g_T$, use the multiplier $\zeta m_j$. On its frequency support, Gaussian integration in the $2d$ real $W$ variables gives
\begin{align*}
\int_{\U}|m_j(\eta,W,Q)|^2\,\dd\nu\lesssim\delta^{2d}.
\end{align*}
By Parseval and \eqref{eq:amplitude_kernel}, respectively,
\begin{align*}
\|\M_j\|_{L^2(\Torus\times\U)}\lesssim\delta^d\|g_T\|_2,\qquad\|\M_j\|_{L^\infty(\Torus\times\U)}\lesssim\|g_T\|_\infty.
\end{align*}
Interpolating and using $\delta^{2d}=\Lambda^{-d}$ gives
\begin{align}\label{eq:forward_estimate}
\int_{\U}\|\M_j(\cdot,W,Q)\|_{p_c}^{p_c}\,\dd\nu\lesssim\Lambda^{-d}\W(T).
\end{align}
By \eqref{eqdf:amplitude_mass}, the case $j=0$ of \eqref{eq:forward_estimate} gives the upper bound in \eqref{eq:frame_bounds}.

\subsubsection{Ellipsoid comparison}\label{sssec:ellipsoid_comparison}~~

Given $(W,Q) \in \cC$, let $u_0 \coloneqq \Rea W$ and $\omega_0 \coloneqq (b(u_0),1)/|(b(u_0),1)|$. Define
\begin{align*}
C_0 \coloneqq I_n + (\delta^{-2}-1)\omega_0\omega_0^{\mathsf T}.
\end{align*}
In the three components of the physical coordinates, define the closed ellipsoid $\cE(\zeta_0)$ centered at $\zeta_0 = (X,P,Z)$. For $\zeta' = (X',P',Z')$, write $\Delta\zeta \coloneqq \zeta' - \zeta_0$, and denote by $\Delta\zeta_\alpha$ its real components. This ellipsoid consists of the points satisfying
\begin{align*}
\sum_{\alpha=0}^2 \Delta\zeta_\alpha^{\mathsf T}C_0\Delta\zeta_\alpha \le (\epsilon h/\delta)^2.
\end{align*}
Take $0 < \epsilon \le \epsilon_0$ sufficiently small, and locally lift the periodic variables. This ellipsoid satisfies
\begin{align*}
|\Delta\zeta| \le \epsilon h/\delta = \epsilon s\delta, \qquad |\omega_0\cdot\Delta\zeta_\alpha| \le \epsilon h.
\end{align*}
Along any line segment emanating from the center of the ellipsoid, one has $y' \ge s/2$, and
\begin{align*}
W' - W = \frac{\Delta P - W\Delta Y}{Y'}, \qquad |W' - W| \le 3\epsilon\delta.
\end{align*}
The complex derivative of $\Phi$ with respect to the spatial variables is
\begin{align*}
p(W) \coloneqq \partial\Phi = \Bigl(W^{\mathsf T}, \frac{1 - W\cdot W/2}{\sqrt{2}}\Bigr).
\end{align*}
Since $p(u_0)$ is a real multiple of $\omega_0^{\mathsf T}$, along this line segment one has $|p(W') - p(u_0)| \le C\delta$.
Thus
\begin{align*}
|\Delta\Phi|\lesssim\epsilon(h+\delta s\delta)\lesssim\epsilon h.
\end{align*}
Since $a=Kh$, we have $|Q'-Q|\le C\epsilon/K$.
Taking $\epsilon_0$ small gives $|W'|<1/20$ and $|Q'|<1/100$, so the ellipsoid lies inside the fibre and $g(Q')=1$. The transverse and axial components of $L_{u_0}^{\mathsf T}\Delta X$ give
\begin{align}\label{eq:axial_displacement}
|L_{u_0}^{\mathsf T}\Delta X|\le\delta|\Delta x|+|(b(u_0),1)\cdot\Delta X|\lesssim\epsilon h.
\end{align}

\textbf{Uniform error.} At a centre define
\begin{align*}
E_0(X,W,Q)\coloneqq\sup_{\zeta'\in\cE(\zeta_0)} |\M_0(X',W',Q')-\M_0(X,W,Q)|.
\end{align*}
A continuous parametrization of the compact ellipsoid makes this function measurable. We prove
\begin{align}\label{eq:ellipsoid_error}
\|E_0\|_{L^{p_c}(\Torus\times\cC)}\lesssim\epsilon\|\M_0\|_{L^{p_c}(\Torus\times\cC)}.
\end{align}
Insert \eqref{eq:amplitude_recovery} into the difference.
Fix $(U,L) \in \cC$; the resulting symbol is
\begin{align}\label{eq:difference_symbol}
m_{\zeta',\zeta_0}(\eta) \coloneqq (e^{i\eta\cdot\Delta X/h}m_0(\eta,W',Q') - m_0(\eta,W,Q)) \frac{\zeta(\eta)m_0(\eta,U,L)}{I(\eta)}.
\end{align}
By \eqref{eq:axial_displacement}, in the coordinate chart $L_{u_0}$, the absolute values of all coefficients of the phase $P(z',t) \coloneqq L_{u_0}(z',t) \cdot \Delta X/h$ are at most $C\epsilon$. Since $t \eqsim 1$ on the frequency support, for $1 \le |\beta| \le 2n+4$, we have
\begin{align*}
|e^{iP} - 1| \lesssim \epsilon(1 + |z'|), \qquad |\partial_{z',t}^\beta(e^{iP} - 1)| \le C_\beta \epsilon^{|\beta|} \le C_\beta\epsilon.
\end{align*}
Along the line segment connecting $(W,Q)$ and $(W',Q')$, the distance between the real part of $W$ and $u_0$ never exceeds $C\epsilon\delta$. Fix the coordinate chart and apply \eqref{eq:symbol_estimates}. By the fundamental theorem of calculus, for $|\beta| \le 2n+4$,
\begin{align}\label{eq:amplitude_difference}
\bigl|\partial_{z',t}^\beta [\zeta(\eta)(m_0(\eta,W',Q') - m_0(\eta,W,Q))]\bigr|
&\le C_\beta \bigg( \frac{|\Delta W|}{\delta} + |\Delta Q| \bigg) e^{-c_\beta|z'|^2}\notag
\\&\le C_\beta \epsilon e^{-c_\beta|z'|^2}.
\end{align}
Write the first factor in \eqref{eq:difference_symbol} as
\begin{align*}
(e^{iP} - 1)m_0(\eta,W',Q') + m_0(\eta,W',Q') - m_0(\eta,W,Q).
\end{align*}
After multiplying by $\zeta$, by \eqref{eq:symbol_estimates} and the product rule, the absolute values of the first term and all its derivatives up to order $2n+4$ are at most $C_\beta\epsilon e^{-c_\beta|z'|^2}$. The second term satisfies \eqref{eq:amplitude_difference}. Since, in this coordinate chart, all positive-order derivatives of $v/\delta$ are $O_\beta(1+|z'|)$, we have
\begin{align*}
|\partial_{z',t}^\beta m_0(\eta,U,L)| \le C_\beta (1+|z'|)^{C_\beta} e^{-c_\beta|U-v|^2/\delta^2}.
\end{align*}
The Gaussian factor in $z'$ absorbs the polynomial factors. Since $(W,Q) \in \cC$,
\begin{align*}
\frac{|W-U|}{\delta} \le \frac{|W-v| + |U-v|}{\delta} \lesssim (1+|z'|) + \frac{|U-v|}{\delta}.
\end{align*}
By \eqref{eq:amplitude_difference}, \eqref{eq:inverse_symbol_bounds}, and the product rule, for $|\beta| \le 2n+4$ and $\eta = L_{u_0}(z',t)$,
\begin{align}\label{eq:difference_derivatives}
|\partial_{z',t}^\beta m_{\zeta',\zeta_0}(\eta)| \lesssim \epsilon e^{-c|z'|^2 - c|W-U|^2/\delta^2}.
\end{align}
Once $(W,Q)$ is fixed, all displacements use the same coordinate chart $L_{u_0}$, where $u_0 = \Rea W$. Let $K_{\zeta',\zeta_0;U,L}$ be the convolution kernel of $m_{\zeta',\zeta_0}(hD)$. Using \eqref{eq:difference_derivatives}, integrating by parts with $(1-\Delta_{z',t})^{n+2}$, and then periodizing as in \eqref{eq:amplitude_kernel}, we obtain
\begin{align*}
\sup_{\zeta' \in \cE(\zeta_0)} |K_{\zeta',\zeta_0;U,L}(X-X'')| \lesssim \epsilon e^{-c|W-U|^2/\delta^2} A_{u_0,h}(X-X'').
\end{align*}
In the integral representation of the difference of the two amplitudes, move the supremum inside the integral to obtain
\begin{align*}
E_0(X,W,Q) \lesssim \epsilon\Lambda^d \int_{\cC} e^{-c|W-U|^2/\delta^2} (A_{u_0,h} * |\M_0(\cdot,U,L)|)(X)\,\dd U\,\dd L.
\end{align*}
By \eqref{eq:kernel_mass} and Minkowski's inequality,
\begin{align}\label{eq:ellipsoid_slice}
\|E_0(\cdot,W,Q)\|_{p_c} \lesssim \epsilon\Lambda^d \int_{\cC} e^{-c|W-U|^2/\delta^2} \|\M_0(\cdot,U,L)\|_{p_c}\,\dd U\,\dd L.
\end{align}
Let
\begin{align*}
\cK(W,U) \coloneqq \Lambda^d e^{-c|W-U|^2/\delta^2}.
\end{align*}
For either pair of variables $(W,Q)$ or $(U,L)$, integrating the other pair over $\cC$ gives an integral not exceeding $C\Lambda^d\delta^{2d} = C$. Applying Hölder's inequality to $(U,L)$ in \eqref{eq:ellipsoid_slice}, and then Tonelli's theorem, yields
\begin{align*}
\|E_0\|_{L^{p_c}(\Torus \times \cC)}^{p_c} 
\lesssim \epsilon^{p_c} \int_{\cC} \int_{\cC} \cK(W,U) \|\M_0(\cdot,U,L)\|_{p_c}^{p_c}\,\dd U\,\dd L\,\dd W\,\dd Q 
\lesssim \epsilon^{p_c} \|\M_0\|_{L^{p_c}(\Torus \times \cC)}^{p_c}.
\end{align*}
This proves \eqref{eq:ellipsoid_error}.

\textbf{Local lower bound.} Take a smooth radial annular cutoff operator such that acting on $\M_0$ still yields $\M_0$, and whose kernel has absolute value at most $C J_h$. By the Cauchy--Schwarz inequality,
\begin{align*}
|\M_0(X',W',Q')|^2 \lesssim (J_h * |\M_0(\cdot,W',Q')|^2)(X').
\end{align*}
Let $m \coloneqq \min_{\cE(\zeta_0)} \mu$. Since $g(Q') = 1$ on the ellipsoid, \eqref{eq:wave_amplitudes} and \eqref{eqdf:wave_current} yield
\begin{align*}
\mu(\zeta') \ge c(hs)^{-d}|\M_0(X',W',Q')|^2, \qquad m \ge c(hs)^{-d}(|\M_0| - E_0)_+^2.
\end{align*}
By the regularization term, $m > 0$. The frequency support contains $O(h^{-n})$ lattice points; hence, by Parseval's identity and $\|f\|_2 = 1$,
\begin{align*}
|\M_j| \le C h^{-n/2}.
\end{align*}
By \eqref{eq:regularizing_cofactor},
\begin{align*}
\mu \lesssim h^{-n-2d}, \qquad \delta^{-2}m^{1/d} \lesssim h^{-3-n/d} \lesssim \lambda.
\end{align*}
Let $\alpha \coloneqq c_0 m^{1/d}$. Consider on the ellipsoid the function
\begin{align*}
v_* \coloneqq \frac{\alpha}{6}\bigg( \sum_{\ell'=0}^2 \Delta\zeta_{\ell'}^{\mathsf T}C_0\Delta\zeta_{\ell'} - \bigg(\frac{\epsilon h}{\delta}\bigg)^2 \bigg).
\end{align*}
Its three-slot Hessian matrix is $\alpha C_0$, and the background matrix is $4\lambda p(W')^*p(W')$. By the definition of $C_0$,
\begin{align*}
C_0^{-1} = I - \omega_0\omega_0^{\mathsf T} + \delta^2\omega_0\omega_0^{\mathsf T}, \qquad \det C_0 = \delta^{-2}.
\end{align*}
Since $p(u_0) \parallel \omega_0^{\mathsf T}$ and $p(W') - p(u_0) = O(\delta)$, the component of $p(W')$ perpendicular to $\omega_0$ is $O(\delta)$.
Therefore,
\begin{align*}
\delta^{-2}p(W')C_0^{-1}p(W')^* \le C.
\end{align*}
By the determinant formula for a rank-one perturbation and $\delta^{-2}m^{1/d} \lesssim \lambda$,
\begin{align*}
\det(B_{\fib} + H_{\fib}(v_*)) & = \alpha^n\delta^{-2} + 4\lambda\alpha^d\delta^{-2}p(W')C_0^{-1}p(W')^*
\le C\lambda m(c_0^n + c_0^d).
\end{align*}
Take $c_0 > 0$ sufficiently small so that the final upper bound does not exceed $\lambda m/2$, with this choice uniform in $h,K$, and the center of the ellipsoid. All entries of the two matrices belong to $\Ck$, so the Moore determinant agrees with the complex determinant. On the boundary of the ellipsoid, $u \le 0 = v_*$. If $u - v_*$ attained a positive maximum at an interior point, then, by the order-preserving property of the three-slot Hessian and the monotonicity of the determinant,
\begin{align*}
\lambda m \le \lambda\mu = \det(B_{\fib} + H_{\fib}(u)) \le \det(B_{\fib} + H_{\fib}(v_*)) \le \lambda m/2,
\end{align*}
a contradiction. Therefore $u \le v_*$. Evaluating at the center of the ellipsoid, and using $h^2/\delta^2 = hs$, we obtain
\begin{align*}
(-u)\mu \ge c\epsilon^2 h s m^{n/d} \ge c\epsilon^2 (hs)^{1-n}(|\M_0| - E_0)_+^{p_c}.
\end{align*}
Choose $\epsilon$ so that $C\epsilon \le 1/2$ in \eqref{eq:ellipsoid_error}. Then
\begin{align*}
\|(|\M_0| - E_0)_+\|_{L^{p_c}(\Torus \times \cC)} \ge \|\M_0\|_{L^{p_c}(\Torus \times \cC)} - \|E_0\|_{L^{p_c}(\Torus \times \cC)}
\ge \frac{1}{2}\|\M_0\|_{L^{p_c}(\Torus \times \cC)}.
\end{align*}
By \eqref{eq:fibre_jacobian}, the real Jacobian is $2a^2y^{2d}/|D_W|^2\eqsim a^2s^{2d}$. Integrate over the centres. By \eqref{eq:energy_comparison} and \eqref{eqdf:amplitude_mass},
\begin{align*}
F
\ge
cX_0
\ge
ca^2s^{2d}(hs)^{1-n}\|(|\M_0|-E_0)_+\|_{L^{p_c}(\Torus\times\cC)}^{p_c}
\ge
ca^2\cP_0.
\end{align*}

\textbf{Sharpness of \eqref{eq:frame_bounds}.} For a single axial lattice frequency, the amplitude has a positive lower bound relative to $|g_T|$ on $|W|\le\delta/4$, $|Q|\le1/400$. Hence $\cP_0\eqsim\W(T)$.
To show that the power in the lower bound is sharp, take the original coordinate system and set
$
h = {100}/{2\pi m^2},  s = 1,  T = 0,  \gamma = {1}/{40},
$
where $m$ is a sufficiently large integer and $K$ is fixed. Denote $L_m \coloneqq \lfloor m/(100\sqrt{d}) \rfloor$, and before normalization take
\begin{align*}
f(X) \coloneqq e^{2\pi\mathrm i m^2 X_n/100} \prod_{j=1}^d \sum_{l=1}^{L_m} e^{2\pi\mathrm i m l X_j/100}.
\end{align*}
These frequencies satisfy
\begin{align*}
h\xi = (l_1/m, \ldots, l_d/m, 1),
\end{align*}
and all lie in the admissible frequency caps. For each transverse coordinate $X_j$, take a fixed sufficiently small constant $c > 0$. When the absolute value of $2\pi m X_j/100$ modulo $2\pi$ does not exceed $c/L_m$, the corresponding sum has modulus at least $L_m/2$. The total length of these intervals in each period is of order $1/L_m$. Therefore,
\begin{align*}
\W(0) \ge c L_m^{d(p_c-1)}.
\end{align*}
Since the inverse map of $V_0$ on this ball satisfies a Lipschitz condition, the distance between any two distinct slopes is at least $c/m \eqsim \delta$. There are at most $C(j+1)^d$ slopes whose distance from $\Rea W$ does not exceed $(j+1)\delta$. Summing the Gaussian amplitudes over annuli yields
\begin{align*}
|\M_0(X,W,Q)| \le C \sum_{j \ge 0} (j+1)^d e^{-cj^2} \le C.
\end{align*}
Since $|\cC| \eqsim \delta^d$ and $\Lambda \eqsim m^2$, we have
\begin{align*}
\frac{\cP_0}{\W(0)} \lesssim \frac{\Lambda^d\delta^d}{L_m^{d(p_c-1)}} \lesssim \Lambda^{-1}.
\end{align*}
After normalizing $f$ so that $\|f\|_2 = 1$, this ratio remains unchanged.

\subsubsection{Energy and flux bounds}\label{sssec:energy_flux_bounds}~~

Let $D_0\ge1$ be a fixed constant to be chosen, and define
\begin{align}\label{eqdf:regularized_mass}
\Pi\coloneqq(J_{D_0s}*|g_T|^{p_c})^{1/n},\qquad\|\Pi\|_n^n=\W(T).
\end{align}
For $j=1,2$, the relative derivatives of the summands of $J_{D_0s}$ give
\begin{align}\label{eq:mass_derivatives}
|\nabla_X^j\Pi|\lesssim(D_0s)^{-j}\Pi
\end{align}
with $C$ independent of $D_0$. A nearest periodic image gives $\inf J_{D_0s}\ge c_{D_0}h^{n+4}$ for $h\le s\le4$. Since $\|g_T\|_2=1$, H\"older on the cell gives
\begin{align}\label{eq:mass_lower_bound}
\Pi^n\ge c_{D_0}h^{n+4}\W(T)\ge c_{D_0}'h^{n+4}.
\end{align}

We also have $J_l*J_L\le C J_L$ for $0<l\le L$. For the Euclidean kernels $j_l,j_L$ before periodization, when $|X|\le L$ use the mass of $j_l$ and the maximum of $j_L$. For $|X|>L$ split into $|Y|\le|X|/2$, where $j_L(X-Y)\le Cj_L(X)$, and its complement, where $j_l(Y)\le Cj_L(X)$. Periodization gives the assertion.

By \eqref{eq:amplitude_kernel}, \eqref{eq:kernel_mass} and H\"older,
\begin{align*}
|\M_j|^{p_c}\lesssim A_{u_0,h}*|g_T|^{p_c}.
\end{align*}
Using \eqref{eq:kernel_comparison} and $J_h*J_{D_0s}\le C J_{D_0s}$ gives
\begin{align*}
J_h*|\M_j|^{p_c} &\le C J_h*A_{u_0,h}*|g_T|^{p_c} \le C_{D_0}\Lambda^{(n+1)/2}(J_{D_0s}*|g_T|^{p_c}) = C_{D_0}\Lambda^{(n+1)/2}\Pi^n.
\end{align*}
By \eqref{eq:wave_amplitudes}, H\"older for the probability kernel $J_h$ and $2/p_c=d/n$,
\begin{align*}
\|A_w\| &\le C(hs)^{-d}\sum_j J_h*|\M_j|^2 \le C_{D_0}s^{-2d}\Lambda^{d+(n+1)/p_c}\Pi^d.
\end{align*}
By \eqref{eq:regularizing_cofactor} and \eqref{eq:mass_lower_bound}, the regularizing contribution to $\mu$ is at most $Cs^{-2d}h^{50n-2}\le C_{D_0}s^{-2d}\Pi^d$.
Consequently
\begin{align}\label{eq:density_bound}
\mu^{1/d}\le C_{D_0}s^{-2}\Lambda^{b_*}\Pi.
\end{align}

\textbf{Depth estimate.} By \eqref{eq:background_hessian} and \eqref{eq:fibre_derivatives},
\begin{align*}
R\ge cs^{-2}I,\qquad G_{\fib}(r)G_{\fib}(r)^*\le R.
\end{align*}
The latter inequality follows from $|(10W,10Q)| \le 1$ and the Cauchy--Schwarz inequality. By the product rule, we obtain
\begin{align*}
H_{\fib}(r\Pi) = \Pi R + rH_{\fib}(\Pi) + G_{\fib}(r)G_{\fib}(\Pi)^* + G_{\fib}(\Pi)G_{\fib}(r)^*.
\end{align*}
For any quaternionic column vector $w$, \eqref{eq:mass_derivatives} yields
\begin{align*}
\bigl|w^*rH_{\fib}(\Pi)w\bigr|
&\lesssim
(D_0s)^{-2}\Pi|w|^2 \lesssim D_0^{-2}\Pi w^*Rw,
\\\bigl|w^*G_{\fib}(r)G_{\fib}(\Pi)^*w\bigr|
&\lesssim
(w^*Rw)^{1/2}(D_0s)^{-1}\Pi|w| \lesssim D_0^{-1}\Pi w^*Rw.
\end{align*}
First choose $D_0$ sufficiently large, depending only on $n$ and the fixed cutoffs, so that $H_{\fib}(r\Pi)\ge\Pi R/2$. For $v_-\coloneqq C_0'\Lambda^{b_*}r\Pi$ we then have
\begin{align*}
H_{\fib}(v_-)\ge c C_0'\Lambda^{b_*}\Pi s^{-2} I.
\end{align*}
The nonzero eigenvalue of $B_{\fib}$ is $4\lambda|p(W)|^2\eqsim\lambda$.
Now, based on $D_0$ and the constants in \eqref{eq:density_bound}, take $C_0'$ sufficiently large. By monotonicity and \eqref{eq:density_bound}, we obtain
\begin{align*}
\det\bigl(B_{\fib} + H_{\fib}(v_-)\bigr) \ge c\lambda\bigl(C_0'\Lambda^{b_*}\Pi s^{-2}\bigr)^d > \lambda\mu.
\end{align*}
By the comparison principle and the fact that both $v_-$ and $u$ vanish on the lateral boundary, $v_- \le u$. Therefore, up to the lateral boundary,
\begin{align}\label{eq:depth_bound}
0 < \rho \lesssim \Lambda^{b_*}\Pi.
\end{align}

\textbf{Energy.} By \eqref{eq:forward_estimate} and Hölder's inequality,
\begin{align*}
\int_{\U} \|\M_j(\cdot,W,Q)\|_{p_c}^2\,\dd\nu \lesssim \Lambda^{-2d/p_c}\|g_T\|_{p_c}^2.
\end{align*}
By \eqref{eq:wave_amplitudes}, the wave term in $\mu$ is
\begin{align*}
(hs)^{-d}g(Q)J_h *_{X} \bigl(|\M_0|^2 + |\M_1|^2\bigr).
\end{align*}
Since $2/p_c = d/n$, applying Hölder's inequality in the variable $X$ and using $\int J_h = 1$ yields
\begin{align*}
\int_{\Torus} \Pi(J_h * |\M_j|^2)\,\dd X \le \|\Pi\|_n \|\M_j(\cdot,W,Q)\|_{p_c}^2.
\end{align*}
For the regularization term, by \eqref{eq:depth_bound} and \eqref{eq:fibre_jacobian}, we obtain
\begin{align*}
Ca^2\Lambda^{b_*}h^{50n-2}\|\Pi\|_1
\le Ca^2\Lambda^{b_*}h^{50n-2}\W(T)^{1/n}
\le Ca^2\Lambda^{b_*+d/n}\W(T),
\end{align*}
where we used $\|\Pi\|_1 \le C\W(T)^{1/n}$, $\W(T) \ge c_n > 0$, $0 < h \le 1$, and $\Lambda \ge 1$.
By \eqref{eq:energy_comparison}, \eqref{eq:depth_bound} and \eqref{eqdf:regularized_mass},
\begin{align*}
F
&\lesssim
X_0
\\&\lesssim
a^2\Lambda^{b_*+d}\|\Pi\|_n\sum_{j=0}^1\int_\U\|\M_j(\cdot,W,Q)\|_{p_c}^2\,\dd\nu+C a^2\Lambda^{b_*+d/n}\W(T)
\\&\lesssim
a^2\big(\Lambda^{b_*+d-2d/p_c}+\Lambda^{b_*+d/n}\big)\W(T)
\\&=
2a^2\Lambda^{b_*+d/n}\W(T),
\end{align*}
where the last equality uses $2/p_c=d/n$. This proves the upper bound in \eqref{eq:energy_bounds}.

\textbf{Flux.} On $r=0$ with $g(Q)>0$, we have $|W|>\sqrt3/20$. By \eqref{eq:far_amplitude}, \eqref{eq:kernel_mass} and Young's inequality, $\|\M_j(\cdot,W,Q)\|_{p_c}\le Ce^{-c'\Lambda}\|g_T\|_{p_c}$. Since $\|A_0\|=|\chi|^2$, \eqref{eq:wave_amplitudes} and \eqref{eqdf:wave_current} give
\begin{align}\label{eq:wall_decay}
\|s^{2d}\|A_w(\cdot,W,Q)\|\|_{L^{n/d}(\Torus)}\lesssim\Lambda^d e^{-c\Lambda}\|g_T\|_{p_c}^2.
\end{align}
In \eqref{eqdf:boundary_flux} use \eqref{eq:current_tangency} to replace $G(r)$ by $G(r_1)$ and apply \eqref{eq:wall_gradient}. By \eqref{eq:coarea_formula}, \eqref{eq:depth_bound}, H\"older in $X$ for each fixed wall point and \eqref{eq:wall_decay},
\begin{align*}
\B(z) &\lesssim (a/s)^2\Lambda^{b_*}\|\Pi\|_n \int_{\partial\U\cap\{g(Q)>0\}} \|s^{2d}\|A_w(\cdot,W,Q)\|\|_{n/d}\,\dd S_{1/10} \lesssim (a/s)^2\Lambda^{d+b_*}e^{-c\Lambda}\W(T).
\end{align*}
By \eqref{eq:energy_bounds} and \eqref{eq:frame_bounds}, $F\ge ca^2\Lambda^{-1}\W(T)$. Hence \eqref{eq:energy_comparison} gives
\begin{align*}
\frac{\Delta_z F}{F} &\le \frac{\B(z)}F \le Cs^{-2}\Lambda^{d+b_*+1}e^{-c\Lambda} \le Cs^{-2}e^{-c'\Lambda}.
\end{align*}
This proves \eqref{eq:flux_decay}. Theorem~\ref{thm:periodic_dirichlet} supplies smoothness and positivity of $\rho$. The upper bound in \eqref{eq:depth_bound} comes from the comparison with $v_-$, so the constants in \eqref{eq:depth_bound} and \eqref{eq:flux_decay} are uniform in $h$ and $K$. \qed

\subsection{The periodic wave estimate}\label{ssec:periodic_wave}~~

\subsubsection{Radial comparison}\label{sssec:radial_comparison}~~

For this comparison let $0<b<1/4$ and $D\coloneqq\log(3/b)$. Given $V\in C([b,3])$ with $0\le V(s)\le1/(4s^2)$, define
\begin{align}\label{eqdf:radial_integral}
J\coloneqq\int_b^3 s\frac{\log(s/b)\log(3/s)}{D}V(s)\,\dd s.
\end{align}
Let $E\ge0$ be continuous on $[-4,4]\times\{\tau\in\R^2:b\le|\tau|\le3\}$ and $C^2$ in the interior, with $\Delta_{T,\tau}E\le V(|\tau|)E$. Set
\begin{align*}
H(T,s)\coloneqq\frac1{2\pi}\int_0^{2\pi}E(T,s\cos\vartheta,s\sin\vartheta)\,\dd\vartheta.
\end{align*}
Averaging the Laplacian over $|\tau|=s$ gives $H_{TT}+H_{ss}+s^{-1}H_s\le VH$. Thus for $G\coloneqq\sqrt{s}H$,
\begin{align}\label{eq:radial_average}
\begin{aligned}
\Delta_{T,s}G
=
\sqrt s\Bigl(H_{TT}+H_{ss}+s^{-1}H_s-\frac H{4s^2}\Bigr)
\le
(V-1/(4s^2))G
\le
0.
\end{aligned}
\end{align}
\begin{lemma}\label{lem:radial_comparison}
Under these hypotheses,
\begin{align}\label{eq:radial_estimate}
H(0,2b)\ge c e^{-2J}D^{-2}\int_1^2 H(t,b)\,\dd t.
\end{align}
Here $c>0$ is absolute.
\end{lemma}
We use comparison for $-\Delta+V$ with $V\ge0$. If $w\in C(\overline\Omega)\cap C^2(\Omega)$ on a bounded domain satisfies $w\ge0$ on $\partial\Omega$ and $(-\Delta+V)w\ge0$, then $\Delta w\le0$ on $\{w<0\}$.
A negative minimum would force $w$ to be constant on that component by the mean inequality, contradicting continuity at its boundary. This applies also in one dimension and to radial functions in three dimensions.

For $b<S\le3$ and $\kappa\ge0$, write $x\coloneqq\log(s/b)$ and $A\coloneqq\log(S/b)$. Set
\begin{align*}
J_S\coloneqq\int_b^S s\,\frac{\log(s/b)\log(S/s)}{A}V(s)\,\dd s.
\end{align*}
The function $x(A-x)/A$ is increasing in $A\ge x$, so $J_S\le J_3=J$. On $b<s<S$ consider
\begin{align}\label{eq:radial_equation}
u''+s^{-1}u'=(V+\kappa^2)u,
\end{align}
with endpoint values $0,1$ or $1,0$. 
Let $\ell(x)$ be the corresponding linear interpolant.
\begin{lemma}\label{lem:radial_solution}
There is a unique solution of \eqref{eq:radial_equation} with either of these pairs of endpoint values, and
\begin{align}\label{eq:radial_comparison}
e^{-J_S-\kappa^2 S^2/4}\ell(x)\le u(s)\le\ell(x).
\end{align}
\end{lemma}
\begin{proof}
In the $x$ variable the equation is $u_{xx}=P(x)u$ with $P(x)\coloneqq b^2e^{2x}(V(be^x)+\kappa^2)$. Let $\psi$ solve this equation with $\psi(0)=0$, $\psi'(0)=1$. On any interval of positivity starting at zero, convexity gives $\psi(x)\ge x$, so $\psi$ stays positive.
Integrating twice gives
\begin{align*}
\frac{\psi(x)}x=1+\int_0^x\frac{z(x-z)}x P(z)\frac{\psi(z)}z\,\dd z.
\end{align*}
At $x=0$ the quotient extends continuously with value one. By $z(x-z)/x\le z(A-z)/A$ and the integral Gronwall inequality,
\begin{align*}
\frac{\psi(A)}A\le\exp\left(\int_0^A\frac{z(A-z)}A P(z)\,\dd z\right)\le e^{J_S+\kappa^2 S^2/4}.
\end{align*}
Indeed, with $\dd z=\dd s/s$ and $t=A-z$,
\begin{align*}
\int_0^A\frac{z(A-z)}A P(z)\,\dd z &\le J_S+\kappa^2 S^2\int_0^A t e^{-2t}\,\dd t \le J_S+\kappa^2 S^2/4.
\end{align*}
When the boundary values at the two endpoints are $0$ and $1$, respectively, the lower bound in \eqref{eq:radial_comparison} is obtained from
\begin{align*}
u(s) = \frac{\psi(x)}{\psi(A)} \ge \frac{x}{A}e^{-J_S - \kappa^2 S^2/4}.
\end{align*}
By convexity, one obtains $u \le \ell$. Under the reflection $x \mapsto A - x$, the weight function $z(A-z)/A$ remains invariant; hence when the boundary values at the two endpoints are $1$ and $0$, respectively, the same estimate also holds. Uniqueness follows from the comparison principle.
\end{proof}

\begin{proof}[Proof of~\Lemref{lem:radial_comparison}]

Let $\eta(t) \coloneqq \sin(\pi t/3)$, and set
\begin{align*}
m(u) \coloneqq \int_0^3 \eta(t)H(t,u)\,\dd t.
\end{align*}
Since $\eta \ge \sqrt{3}/2$ on $[1,2]$, we have
\begin{align*}
m(b) \ge \frac{\sqrt{3}}{2}\int_1^2 H(t,b)\,\dd t.
\end{align*}
Integrating by parts twice yields
\begin{align*}
\int_0^3 \eta H_{tt}\,\dd t = -\tfrac{\pi^2}{9}m(u) + \tfrac{\pi}{3}\big(H(0,u)+H(3,u)\big).
\end{align*}
The endpoint terms are nonnegative. Using $H_{tt} + H_{uu} + u^{-1}H_u \le VH$, we obtain
\begin{align*}
m''(u) + u^{-1}m'(u) \le V(u)m(u) - \int_0^3 \eta H_{tt}\,\dd t \le (V(u) + \pi^2/9)m(u).
\end{align*}
In \Lemref{lem:radial_solution}, take the endpoint values $1,0$, and take $S = 3$ and $\kappa = \pi/3$. Since $m(3) \ge 0$, the comparison principle gives
\begin{align}\label{eq:outer_bound}
m(u) \ge e^{-J-\pi^2/4}m(b)\frac{\log(3/u)}{D}.
\end{align}

By \eqref{eq:radial_average}, $G = \sqrt{u}H$ is a superharmonic function. Since $7/8 - 1/2 > 1/4$, any closed disk centered at any point of the rectangle $[-1,3] \times [7/8, 9/8]$ with radius $1/2$ is contained in the interior of this region. By \eqref{eq:outer_bound} and $0 \le \eta \le 1$, we obtain
\begin{align*}
\int_{7/8}^{9/8} \int_{-1}^3 G(t,u)\,\dd t\,\dd u \ge \int_{7/8}^{9/8} \sqrt{u}\,m(u)\,\dd u \ge ce^{-J}m(b)/D.
\end{align*}
Divide this rectangle into $32$ columns and $2$ rows of squares of side length $1/8$. At least one square has integral at least $1/64$ of the total integral. If $P$ lies in a square sharing an edge with $Q$, then $\sqrt{5}/8 < 1/2$ implies $Q \subseteq B(P,1/2)$. By the disk mean value inequality, we obtain
\begin{align*}
G(P) \ge \frac{4}{\pi}\int_Q G \ge \frac{1}{16\pi}\inf_Q G.
\end{align*}
The first inequality also holds within the square of maximal integral. Iterating across at most $32$ edges and using \eqref{eq:outer_bound} gives a uniform lower bound. Set $B\coloneqq c e^{-J}m(b)/D$. For $|t|\le1$,
\begin{align}\label{eq:time_lower_bound}
H(t,1)\ge B.
\end{align}
Take $S=1$, $\kappa=\pi/2$ in \Lemref{lem:radial_solution} and let $p$ be the solution with endpoints $0,1$. In $[-1,1]\times[b,1]$, the function $w(t,u)\coloneqq B\cos(\pi t/2)p(u)$ satisfies $(\partial_t^2+\partial_u^2+u^{-1}\partial_u-V)w=0$ by \eqref{eq:radial_equation}. On $u=1$ it is at most $B$, and on the other three edges it vanishes. 
By \eqref{eq:time_lower_bound} and comparison,
\begin{align*}
H(0,2b) &\ge Bp(2b) \ge B e^{-J_1-\pi^2/16}\frac{\log2}{\log(1/b)} \ge c e^{-2J}D^{-2}\int_1^2 H(t,b)\,\dd t,
\end{align*}
since $J_1\le J$ and $\log(1/b)\le D$. This proves \eqref{eq:radial_estimate}.
\end{proof}

\subsubsection{The wave estimates}\label{sssec:cap_estimate}~~

\begin{theorem}\label{thm:cap_wave}
For $0<h\le1$ and any periodic trigonometric polynomial $f$ satisfying \eqref{eq:cap_support} in any orthonormal frame, namely $1/2\le h|\xi|\le2$, $\kappa>0$ and $|v|\le1/40$ on the support,
\begin{align}\label{eq:cap_wave}
\|e^{-iT|D|}f\|_{L^{p_c}([1,2]\times\Torus)}\le C_n[\log(2/h)]^{2/p_c}\|f\|_{p_c}.
\end{align}
\end{theorem}
\begin{proof}
For $f \neq 0$, normalize so that $\|f\|_2 = 1$. Given the constants $C, c'$ in \eqref{eq:flux_decay}, fix $K \ge 10000$ such that $C e^{-2c' K} \le 1/4$. If $0 < h \le 1/(16K)$, take $a = Kh$ and $b = 2a$; then $0 < b \le 1/8$. In \Lemref{lem:radial_comparison}, take $E = F$ and $V(s) \coloneqq C s^{-2} e^{-c' s/h}$. By \eqref{eq:energy_comparison} and \eqref{eq:flux_decay}, $F$ is smooth and strictly positive, satisfies the required differential inequality, and $V(s) \le 1/(4s^2)$ when $s \ge b$.
By \eqref{eqdf:radial_integral},
\begin{align}\label{eq:radial_integral_bound}
J &\lesssim \int_b^3\frac{\log(s/b)}s e^{-c's/h}\,\dd s \lesssim \int_1^\infty(\log t)t^{-1}e^{-2c'Kt}\,\dd t \lesssim e^{-2c'K}/(2c'K).
\end{align}
The scale ratios at $s=2b=4a$ and $s=b=2a$ are $4K$ and $2K$, respectively. By \eqref{eq:frame_bounds} and \eqref{eq:energy_bounds},
\begin{align*}
H(0,2b)\le C_K a^2\|f\|_{p_c}^{p_c},\qquad H(t,b)\ge c_K a^2\|g_t\|_{p_c}^{p_c}.
\end{align*}
By \eqref{eq:radial_estimate} and \eqref{eq:radial_integral_bound},
\begin{align*}
c_K a^2\int_1^2\|g_t\|_{p_c}^{p_c}\,\dd t &\le \int_1^2 H(t,b)\,\dd t \le C e^{2J}D^2 H(0,2b) \le C_K[\log(3/b)]^2 a^2\|f\|_{p_c}^{p_c}.
\end{align*}
Cancel $a^2$ and use $\log(3/b)\lesssim\log(2/h)$. Taking the $p_c$-th root yields \eqref{eq:cap_wave}. For $h>1/(16K)$, the support lies in $|\xi|\le32K$ and $|\widehat f(\xi)|\le100^{-n/p_c}\|f\|_{p_c}$. Summation over this fixed finite set gives the same bound.
\end{proof}

Fix a radial frequency cutoff function $\chi \in C_c^\infty((1/2,2))$ satisfying $\chi(1)=1$. On $\mathbb{S}^{n-1}$, take a finite smooth partition of unity such that each partition function is supported in a spherical cap of chordal radius less than $1/80$. Take the direction indicated by the center of the spherical cap as the direction of the last coordinate axis. For a unit frequency vector with chordal distance $r$ from the center of the spherical cap, its last component is $1 - r^2/2$, and the length of its transverse component is $r\sqrt{1 - r^2/4}$. Therefore, $\kappa>0$ and
\begin{align*}
|v| = \frac{\sqrt{2}r}{\sqrt{4 - r^2}} < \frac{1}{40}.
\end{align*}
Multiplying the cutoff function of each spherical cap by $\chi(h|\xi|)$, the periodic convolution kernel of the resulting multiplier can be obtained by dilating a fixed Schwartz kernel and then periodizing it. Therefore, the $L^1$ norms of these convolution kernels are uniformly bounded. As the coordinate frames vary, the lattice set remains unchanged. Each frequency piece is a trigonometric polynomial; hence summing \eqref{eq:cap_wave} over all pieces yields, for any $f \in L^{p_c}(\mathbb{T}_{100}^n)$ and $0 < h \le 1$,
\begin{align}\label{eq:periodic_wave}
\big\| e^{-iT|D|}\chi(h|D|)f \big\|_{L^{p_c}([1,2]\times\mathbb{T}_{100}^n)} \lesssim [\log(2/h)]^{2/p_c} \|f\|_{p_c}.
\end{align}

\subsection{Proof of \Propref{pro:critical_kakeya}}\label{ssec:kakeya_proof}~~

\subsubsection{The spherical extension estimate}\label{sssec:spherical_extension}~~

Starting from the periodic wave estimate \eqref{eq:periodic_wave}, we pass directly to a local estimate. In the focusing argument, we use latitude integration to control the error at $N=AR^2$.

Here $\delta$ denotes the tube width. Let $\lambda\coloneqq d/2=n/p_c$. Take $N\ge R\ge2$, $g\in L^{p_c}(\Sph)$ and a nonzero $0\le\psi\in C_c^\infty((1,2))$. With the cutoff $\chi$ in \eqref{eq:periodic_wave}, define
\begin{align}\label{eqdf:focusing_operators}
\begin{aligned}
f_{N,g}(r\omega)
&\coloneqq
e^{-iNr}\psi(r)g(\omega),
\\M_N f
&\coloneqq
\int_1^2\psi(T)e^{iNT}e^{-iT|D|}\chi(|D|/N)f\,\dd T,
\\F_Ng(X)
&\coloneqq
N^{-\lambda}M_N f_{N,g}(X/N).
\end{aligned}
\end{align}
By \eqref{eqdf:focusing_operators} and polar coordinates,
\begin{align*}
\|f_{N,g}\|_{p_c}=\left(\int_1^2|\psi(r)|^{p_c}r^d\,\dd r\right)^{1/p_c}\|g\|_{p_c}.
\end{align*}
Write $M_{N,100}$ for the periodic version of $M_N$ and $F_{N,100}g(X)\coloneqq N^{-\lambda}M_{N,100}f_{N,g}(X/N)$, with $f_{N,g}$ periodized on $\Torus$. 
Since $n/p_c = \lambda$, by scaling, applying Hölder's inequality to the time variable, and using \eqref{eq:periodic_wave}, we obtain
\begin{align}\label{eq:periodic_focusing}
\begin{aligned}
\|F_{N,100}g\|_{L^{p_c}(B(0,R))}
&=
\|M_{N,100}f_{N,g}\|_{L^{p_c}(B(0,R/N))}
\\&\lesssim
[\log(2N)]^{2/p_c}\|f_{N,g}\|_{p_c}
\\&\lesssim
[\log(2N)]^{2/p_c}\|g\|_{p_c}.
\end{aligned}
\end{align}

When $1 \le T \le 2$, the frequency kernel is
\begin{align*}
K_N(T,z) \coloneqq \Bigl(\frac{N}{2\pi}\Bigr)^n \int e^{iN(z\cdot\eta - T|\eta|)}\chi(|\eta|)\,\dd\eta.
\end{align*}
When $|z| \ge 3$, the gradient of the phase $q \coloneqq z - T\eta/|\eta|$ satisfies $|q| \ge |z|/3$ on the support. For any fixed order, the corresponding derivatives of $q/|q|^2$ are bounded above by $C_j|z|^{-1}$. Integrating by parts $j$ times with the operator $(iN)^{-1}(q/|q|^2)\cdot\nabla_\eta$ yields
\begin{align}\label{eq:wave_kernel_decay}
|K_N(T,z)| \le C_j N^{n-j}|z|^{-j}.
\end{align}
Periodizing over the lattice $100\ZZ^n$ yields the Fourier coefficients
\begin{align*}
100^{-n}e^{-iT|\xi|}\chi(|\xi|/N).
\end{align*}
When $|x| \le R/N \le 1$, $|y| \le 2$, and $k \ne 0$, we have $|x - y + 100k| \ge 97|k|$. By \eqref{eq:wave_kernel_decay}, for $j > n$, we have
\begin{align*}
\sum_{k \ne 0} \int_{|y| \le 2} |K_N(T,x-y+100k)f_{N,g}(y)|\,\dd y
&\le
C_j N^{n-j}\|f_{N,g}\|_1 \sum_{k \ne 0} |k|^{-j}
\le C_j N^{n-j}\|g\|_{p_c}.
\end{align*}
Integrating in the time variable and using the bounded volume of $B(0,R/N)$, we obtain
\begin{align*}
\|F_Ng - F_{N,100}g\|_{L^{p_c}(B(0,R))} \le C_j N^{n-j}\|g\|_{p_c}.
\end{align*}
Combining the above estimates with \eqref{eq:periodic_focusing} yields
\begin{align}\label{eq:local_focusing}
\|F_Ng\|_{L^{p_c}(B(0,R))} \lesssim [\log(2N)]^{2/p_c}\|g\|_{p_c}.
\end{align}

Let $b(t) \coloneqq t^d\chi(t)$ and $h_0(r) \coloneqq r^d\psi(r)$, and extend both by zero to the whole real line. When $\xi = (N+s)\nu$, $\nu \in \Sph$, and $N+s > 0$, we have
\begin{align*}
\widehat{f_{N,g}}((N+s)\nu) = \int_{\Sph} \widehat h_0(N + (N+s)\omega\cdot\nu)g(\omega)\,\dd\sigma(\omega).
\end{align*}
The time integral yields the factor $\widehat{\psi}(s)$. Fix $\omega$, and parametrize the latitude using $u \coloneqq N(1+\omega\cdot\nu)$; then
\begin{align*}
\nu = (-1 + u/N)\omega + \sqrt{2u/N - u^2/N^2}\,\theta, \qquad
N^\lambda\,\dd\sigma(\nu) = u^{\lambda-1}(2 - u/N)^{\lambda-1}\,\dd u\,\dd\sigma_{n-2}(\theta).
\end{align*}
Here $\theta$ lies on the unit sphere in $\omega^\perp$. When $n = 2$, the counting measure is used. The above density is derived from
\begin{align*}
(1 - t^2)^{(n-3)/2}\,\dd t\,\dd\sigma_{n-2}
\end{align*}
by taking $t = \omega\cdot\nu$ and $\dd t = \dd u/N$. For each $N$, the frequency support is compact, and $f_{N,g} \in L^1$, so the order of integration may be interchanged. Since $N^{d-\lambda} = N^\lambda$, factoring out the negative-power factor yields
\begin{align}\label{eq:latitude_expansion}
F_Ng(X) = \int_{\Sph} e^{-iX\cdot\omega} B_N(X,\omega)g(\omega)\,\dd\sigma(\omega).
\end{align}
Let $a \coloneqq (1+s/N)\nu + \omega$. The factor independent of $\theta$ is
\begin{align}\label{eqdf:latitude_weight}
w_N(s,u) \coloneqq b(1+s/N)\widehat{\psi}(s)\widehat h_0(u - s + su/N)u^{\lambda-1}(2-u/N)^{\lambda-1}.
\end{align}
Thus
\begin{align}\label{eqdf:latitude_kernel}
B_N(X,\omega)\coloneqq(2\pi)^{-n}\int_{\R}\int_0^{2N}w_N(s,u)\int_{\mathbb S^{n-2}}e^{iX\cdot a}\,\dd\sigma_{n-2}(\theta)\,\dd u\,\dd s.
\end{align}
Before the latitude substitution, $B_N$ is an integral over $\nu\in\Sph$ and a bounded interval of $s$ for each fixed $N$. Its integrand is continuous in $\omega$ and bounded there, so $B_N(X,\cdot)$ is continuous by dominated convergence.

\begin{lemma}\label{lem:latitude_expansion}
Let
\begin{align*}
c_* \coloneqq (2\pi)^{-\lambda} e^{-i\pi\lambda/2} \int_1^2 r^\lambda \psi(r)^2 \,\dd r \ne 0.
\end{align*}
Then for $N \ge R^2$, $R \ge 2$, and any fixed integer $j \ge 0$,
\begin{align}\label{eq:angular_error}
\sup_{\omega \in \Sph} \|B_N(R\,\cdot,\omega) - c_*\|_{C^j([-2,2]^n)} \le C_j \frac{R^2}{N}.
\end{align}
\end{lemma}
\begin{proof}
For $0 \le t \le 1$ and $0 \le u \le 2N$,
\begin{align*}
u \le |u - s + tsu/N| + |s|.
\end{align*}
By the rapid decay of Schwartz functions, for arbitrary $M$ and $k$,
\begin{align}\label{eq:phase_decay}
|\widehat\psi(s)\widehat h_0^{(k)}(u - s + tsu/N)| \le C_{M,k}(1 + |s|)^{-M}(1 + u)^{-M}.
\end{align}
For $0 < u < N$, the factor $(2 - u/N)^{\lambda-1}$ is bounded. For $N < u < 2N$,
\begin{align*}
\int_N^{2N} u^{\lambda-1}(2 - u/N)^{\lambda-1}\,\dd u \lesssim N^\lambda,
\end{align*}
which also includes the case $\lambda = 1/2$. By \eqref{eqdf:latitude_weight} and \eqref{eq:phase_decay}, for every $M \ge 0$,
\begin{align}\label{eq:latitude_moments}
\int_{\R} \int_0^{2N} (1 + |s| + u)^M |w_N(s,u)|\,\dd u\,\dd s \le C_M.
\end{align}
Replacing $M$ by $M+L$ in \eqref{eq:latitude_moments} bounds the contribution from $u \ge N$ by $C_{M,L}N^{-L}$ for every $L > 0$.

On the region $b(1+s/N) \ne 0$, we have $|a| \le \sqrt{2u/N} + |s|/N$. The transverse component has zero average with respect to $\theta$, hence
\begin{align}\label{eq:phase_average}
\langle a \rangle_\theta = (u - s + su/N)\omega/N, \qquad |\langle a \rangle_\theta| \le (u + |s|)/N.
\end{align}
Take $X = RY$. By \eqref{eq:phase_average} and \eqref{eq:latitude_moments}, the contribution of the linear term $iRY \cdot a$ to \eqref{eqdf:latitude_kernel} is $O(R/N)$ in the $C^1([-2,2]^n)$ norm. For $Y \in [-2,2]^n$,
\begin{align}\label{eq:phase_remainder}
\big| \partial_Y^\beta (e^{iRY \cdot a} - 1 - iRY \cdot a) \big|
&\le
\begin{cases}
CR^2|a|^2, & |\beta| \le 1, \\
(R|a|)^{|\beta|}, & |\beta| \ge 2.
\end{cases}
\end{align}
For $k \ge 2$, by \eqref{eq:latitude_moments} and $R/\sqrt{N} \le 1$,
\begin{align*}
\sup_\theta \int_{\R} \int_0^{2N} |w_N(s,u)|(R|a|)^k\,\dd u\,\dd s &\le C_k \big( (R/\sqrt{N})^k + (R/N)^k \big) \le C_k \frac{R^2}{N}.
\end{align*}
Thus the remainder in \eqref{eq:phase_remainder} contributes $O_j(R^2/N)$ in the $C^j([-2,2]^n)$ norm.

For $u > 0$, set
\begin{align*}
w_\infty(s,u) \coloneqq 2^{\lambda-1}\widehat\psi(s)\widehat h_0(u-s)u^{\lambda-1}.
\end{align*}
Since $b(1) = 1$, the mean value theorem and \eqref{eq:phase_decay} give, for $0 < u < N$ and every $M$,
\begin{align*}
|w_N(s,u) - w_\infty(s,u)| \le C_M N^{-1}(|s| + |su| + u)u^{\lambda-1}(1+|s|)^{-M}(1+u)^{-M}.
\end{align*}
The three differences come from $b$, $\widehat h_0$, and the last latitude factor in \eqref{eqdf:latitude_weight}, respectively. 
When $M$ is sufficiently large, the right-hand side of the above estimate is integrable. By \eqref{eq:latitude_moments} and the rapid decay of Schwartz functions, for any $L > 0$, both tail integrals over $u \ge N$ are $O_L(N^{-L})$. Therefore, the constant term in \eqref{eqdf:latitude_kernel} equals the following expression, up to an error of $O(N^{-1})$:
\begin{align*}
(2\pi)^{-n}|\mathbb S^{n-2}| 2^{\lambda-1} \int_0^\infty u^{\lambda-1} \int_{\R} \widehat\psi(s)\widehat h_0(u-s)\,\dd s\,\dd u.
\end{align*}
The inner integral equals $2\pi\widehat{r^d\psi^2}(u)$.
To justify the exchange of integrals, insert $e^{-\epsilon u}$ for $\epsilon > 0$ and use
\begin{align*}
\int_0^\infty e^{-(\epsilon+ir)u}u^{\lambda-1}\,\dd u = \Gamma(\lambda)(\epsilon+ir)^{-\lambda}.
\end{align*}
Let $\epsilon \to 0^+$ by dominated convergence, using rapid Schwartz decay in $u$ and $1 \le r \le 2$. Since $|\mathbb S^{n-2}|\Gamma(\lambda) = 2\pi^\lambda$ and $d = 2\lambda$, the constant is
\begin{align*}
(2\pi)^{-n+1}|\mathbb S^{n-2}|2^{\lambda-1}\Gamma(\lambda)e^{-i\pi\lambda/2} \int_1^2 r^{d-\lambda}\psi(r)^2\,\dd r = c_*.
\end{align*}
Combining this identity with \eqref{eq:phase_average} and \eqref{eq:phase_remainder} proves \eqref{eq:angular_error}.
\end{proof}

\textbf{Absorption.} 
Set
\begin{align*}
\cE(R) \coloneqq \|E\|_{L^{p_c}(\Sph) \to L^{p_c}(B(0,R))}.
\end{align*}
By H\"older's inequality, $\cE(R) < \infty$. Multiply $B_N(RY,\omega) - c_*$ by a smooth cutoff function supported in $(-2,2)^n$ and identically equal to $1$ on the unit ball. For $|Y| \le 1$, the Fourier series of period $4$ gives
\begin{align*}
B_N(RY,\omega) - c_* = \sum_{l \in \ZZ^n} c_l(\omega)e^{i\pi l \cdot Y/2}.
\end{align*}
By \eqref{eq:angular_error}, integrating by parts with $(1-\Delta_Y)^k$ for $2k > n$ yields
\begin{align*}
\|c_l\|_\infty \lesssim \frac{R^2}{N}(1+|l|^2)^{-k}.
\end{align*}
Set $Y = X/R$, and substitute the absolutely convergent series into \eqref{eq:latitude_expansion}. Since $|X| \le R$, we obtain
\begin{align*}
F_Ng(X) - c_*Eg(-X) = \sum_{l \in \ZZ^n} e^{i\pi l\cdot X/(2R)} E(c_l g)(-X).
\end{align*}
From the coefficient estimate above and the definition of $\cE(R)$, we have
\begin{align*}
\sum_{l \in \ZZ^n} \|c_l\|_\infty \lesssim R^2/N, \qquad
\|E(c_lg)\|_{L^{p_c}(B(0,R))} \le \cE(R)\|c_l\|_\infty \|g\|_{p_c}.
\end{align*}
Summing the latter estimate over $l$ yields
\begin{align}\label{eq:absorption}
\sup_{\|g\|_{p_c}\le 1} \|F_Ng - c_*(Eg)(-\cdot)\|_{L^{p_c}(B(0,R))} \le C(R^2/N)\cE(R).
\end{align}
Choose $N=AR^2$ with $A\ge1$ fixed and $C/A\le |c_*|/2$, where $C$ is the constant in \eqref{eq:absorption}. By reflection, \eqref{eq:absorption} and \eqref{eq:local_focusing},
\begin{align*}
|c_*|\cE(R) &\le C[\log(2N)]^{2/p_c}+(C/A)\cE(R) \le C[\log(2N)]^{2/p_c}+\tfrac12 |c_*|\cE(R).
\end{align*}
Since $\cE(R)<\infty$,
\begin{align*}
\tfrac12|c_*|\cE(R)\lesssim[\log(2N)]^{2/p_c}\lesssim_A[\log(2+R)]^{2/p_c}.
\end{align*}
This gives \eqref{eq:extension_estimate} at the origin. For a general centre $z$ use $Eg(z+X)=E(e^{iz\cdot\omega}g)(X)$.

\subsubsection{The Kakeya maximal estimate}\label{sssec:kakeya_maximal_estimate}~~
We extend the estimate for weighted sums of tubes with $\delta$-separated directions to finite positive Borel measures on $\Sph\times\R^n$. We apply the extension estimate \eqref{eq:extension_estimate} to finite orthogonal projections in $L^2$ of the measure and average over complex Gaussians.

Let $0<\delta\le1$, $v\coloneqq n/d$, $\rho\coloneqq\delta/32$ and $R\coloneqq4\delta^{-2}$. For the cap $C_\omega(\rho)\coloneqq\{\xi\in\Sph:|\xi-\omega|\le\rho\}$, set $m\coloneqq\sigma(C_\omega(\rho))$. In the pole chart $\xi=(\beta,\sqrt{1-|\beta|^2})$ the cap edge is $|\beta|=\rho\sqrt{1-\rho^2/4}$, so $m\eqsim_n\delta^d$. For $0<a\le2$ and a finite positive Borel measure $\mu$ on $\Sph\times\R^n$, define
\begin{align*}
S_\mu^{\,a}(y)
&\coloneqq
\int\ind_{T_a(\omega,x)}(y)\,\dd\mu(\omega,x),
\\D_\mu^\rho(\xi)
&\coloneqq
\int\ind_{C_\omega(\rho)}(\xi)\,\dd\mu(\omega,x).
\end{align*}
Write $\Phi(R)\coloneqq C_n[\log(2+R)]^{2/p_c}$ for the extension norm bound in \eqref{eq:extension_estimate}.
\begin{theorem}\label{thm:tube_overlap}
Let $A \coloneqq 4 + 1/2 + 2\delta$. Then
\begin{align}\label{eq:tube_overlap}
\|S_\mu^{\,2\delta}\|_v \le (\cos(1/8))^{-2}(A/4)^{n/v} \frac{\delta^{2n/v}}{m^2}\Phi(R)^2\|D_\mu^\rho\|_v.
\end{align}
The tube centers involved in the measure $\mu$ may be chosen arbitrarily, the directions may be repeated, and $\mu$ may contain atoms.
\end{theorem}
\begin{proof}
For $z \in \R^n$, let
\begin{align*}
\mu_z \coloneqq \ind_{\{|x-z|<A\}}\mu.
\end{align*}
On $B(z,4)$, we have $S_\mu^{\,2\delta} = S_{\mu_z}^{\,2\delta}$, since $y \in T_{2\delta}(\omega,x)$ implies $|y - x| < 1/2 + 2\delta$. For $t = (\omega,x)$, let
\begin{align*}
h_t(\xi) \coloneqq e^{-i\delta^{-2}(x-z)\cdot\xi}\ind_{C_\omega(\rho)}(\xi).
\end{align*}
The space $L^2(\mu_z)$ is separable, because the algebra of sets generated by a countable topological base can approximate any measurable set in the sense of $\mu_z$-measure. For each $\xi$, let
\begin{align*}
h(\xi) \coloneqq h_\cdot(\xi) \in L^2(\mu_z).
\end{align*}
Then
\begin{align*}
\|h(\xi)\|_{L^2(\mu_z)}^2 = D_{\mu_z}^\rho(\xi).
\end{align*}
For a finite-dimensional orthogonal coordinate projection, denote by $h_j$ the component of $h$ in the chosen coordinate direction. By Fubini's theorem, $Eh_j(X)$ is the component of the function $t \mapsto Eh_t(X)$ in the corresponding coordinate direction. Let $Z_j$ be mutually independent standard complex Gaussian random variables. By unitary invariance and the fact that $|Z_j|^2$ follows an exponential distribution with mean $1$, we obtain
\begin{align*}
\mathbb E\Biggl|\sum_j Z_j b_j\Biggr|^{2v} = \Gamma(v+1)\Biggl(\sum_j |b_j|^2\Biggr)^v.
\end{align*}
Apply \eqref{eq:extension_estimate} to $\sum_j Z_j h_j$. Raising both sides of the inequality to the power $2v = p_c$ and then taking expectations, after cancelling $\Gamma(v+1)$ from both sides, yields
\begin{align*}
\int_{B(0,R)} \Biggl(\sum_j |Eh_j(X)|^2\Biggr)^v\,\dd X \le \Phi(R)^{2v} \int_{\Sph} \Biggl(\sum_j |h_j(\xi)|^2\Biggr)^v\,\dd\sigma(\xi).
\end{align*}
Take a sequence of finite-dimensional orthogonal projections with increasing ranges converging to the identity operator, and apply the monotone convergence theorem to obtain
\begin{align}\label{eq:vector_extension}
\left\| \int |Eh_t|^2\,\dd\mu_z(t) \right\|_{L^v(B(0,R))} \le \Phi(R)^2\|D_{\mu_z}^\rho\|_v.
\end{align}
The zero-measure case is immediate. For $y\in T_{2\delta}(\omega,x)$ write $y-x=s\omega+w$ with $|s|\le1/2$, $|w|<2\delta$. If $\xi\in C_\omega(\rho)$, then $\omega\cdot(\xi-\omega)=-|\xi-\omega|^2/2$, so
\begin{align*}
|\delta^{-2}(y-x)\cdot(\xi-\omega)|\le1/(4\cdot32^2)+2/32<1/8.
\end{align*}
At $X=\delta^{-2}(y-z)$, it follows that
\begin{align*}
\Rea\bigl(e^{-i\delta^{-2}(y-x)\cdot\omega}Eh_t(X)\bigr)=\int_{C_\omega(\rho)}\cos\bigl(\delta^{-2}(y-x)\cdot(\xi-\omega)\bigr)\,\dd\sigma(\xi)\ge m\cos(1/8).
\end{align*}
Hence for $y\in B(z,4)$,
\begin{align*}
S_\mu^{\,2\delta}(y)\le(m\cos(1/8))^{-2} \int|Eh_t(\delta^{-2}(y-z))|^2\,\dd\mu_z(t).
\end{align*}
By the change of variables $X=\delta^{-2}(y-z)$ and \eqref{eq:vector_extension},
\begin{align}\label{eq:local_overlap}
\|S_\mu^{\,2\delta}\|_{L^v(B(z,4))}\le(m\cos(1/8))^{-2}\delta^{2n/v}\Phi(R)^2\|D_{\mu_z}^\rho\|_v.
\end{align}
Raise \eqref{eq:local_overlap} to the $v$-th power and integrate in $z$. By Tonelli,
\begin{align*}
\int_{\R^n}\|S_\mu^{\,2\delta}\|_{L^v(B(z,4))}^v\,\dd z
&=
\kappa_n4^n\|S_\mu^{\,2\delta}\|_v^v,
\\
\int_{\R^n}D_{\mu_z}^\rho(\xi)\,\dd z &= \int\ind_{C_\omega(\rho)}(\xi) \biggl(\int_{|z-x|<A}\dd z\biggr)\dd\mu(\omega,x) = \kappa_n A^n D_\mu^\rho(\xi).
\end{align*}
Since $0 \le D_{\mu_z}^\rho \le D_\mu^\rho$, we have
\begin{align*}
\int_{\R^n} \|D_{\mu_z}^\rho\|_v^v \,\dd z
\le \int_{\Sph} (D_\mu^\rho)^{v-1} \left( \int_{\R^n} D_{\mu_z}^\rho \,\dd z \right) \dd\sigma 
= \kappa_n A^n \|D_\mu^\rho\|_v^v.
\end{align*}
Raising both sides of \eqref{eq:local_overlap} to the $v$-th power, integrating, cancelling the factor $\kappa_n 4^n$, and then taking the $v$-th root yields \eqref{eq:tube_overlap}.
\end{proof}

For $f \in L^n$, the tube average of $|f|$ is continuous with respect to $(\omega, x)$. Indeed, the absolute value of the difference between the distance functions to two axial line segments is at most $|x - x'| + |\omega - \omega'|/2$. The boundary of the tube has measure zero, so the dominated convergence theorem can be applied locally.

Take a countable dense sequence of tube centers. Among the first $M$ terms of this sequence, let $x_M(\omega)$ be the first center that maximizes the tube average. By the continuity of the averages, $x_M$ is Borel measurable. For $c \in L^v(\Sph)$ with $c \ge 0$, push forward the measure $c \,\dd\sigma$ under the map $\omega \mapsto (\omega, x_M(\omega))$ to obtain a measure $\mu$. By Jensen's inequality and Fubini's theorem, we have
\begin{align*}
D_\mu^\rho(\xi) = \int_{C_\xi(\rho)} c(\omega) \,\dd\sigma(\omega), \qquad \|D_\mu^\rho\|_v \le m\|c\|_v.
\end{align*}
Pairing the finite maximum with $c$ and applying \eqref{eq:tube_overlap} gives
\begin{align}\label{eq:finite_centres}
\begin{aligned}
\frac1{V_\delta}\int_{\Sph} c(\omega)\int_{T_\delta(\omega,x_M(\omega))} |f(y)|\,\dd y\,\dd\sigma(\omega)
&=
\frac1{V_\delta}\int|f| S_\mu^{\,\delta}
\\&\le
\frac{\|f\|_n}{V_\delta}\|S_\mu^{\,2\delta}\|_v
\\&\lesssim_n
\frac{\delta^{2n/v}}{m V_\delta}\Phi(R)^2\|f\|_n\|c\|_v.
\end{aligned}
\end{align}
In \eqref{eq:finite_centres}, $2n/v=2d$ and $m V_\delta\eqsim_n\delta^{2d}$. Since $2+4\delta^{-2}\le(2/\delta)^3$ and $4/p_c=2d/n$, monotone convergence in $M$ and duality give \eqref{eq:critical_kakeya}.

\subsubsection{The planar estimate and fixed exponents}\label{sssec:planar_estimate}~~

For the planar estimate we use the intersection argument of C\'ordoba \cite{Cordoba}.
The fixed-exponent estimate in \eqref{eq:fixed_exponents} can also be deduced from the mixed-norm estimate for the X-ray transform by Christ \pubcite{Theorem~A}{Christ1984}, requiring only H\"older's inequality on the cross-sections of the tubes.

Given a Borel measurable tube-center map $\omega \mapsto x(\omega)$, let
\begin{align*}
T_\omega \coloneqq T_\delta(\omega, x(\omega)), \qquad b_0(\omega,\xi) \coloneqq \min(|\omega - \xi|, |\omega + \xi|).
\end{align*}
Set $\alpha\coloneqq\arccos|\omega\cdot\xi|\in[0,\pi/2]$. Then $\sin\alpha\ge b_0/\sqrt{2}$. If $\alpha > 0$, then on every line parallel to $\omega$, the portion whose distance to the other axis is less than $\delta$ has length at most $2\delta/\sin\alpha$. Indeed, as one moves along this line at unit speed, its projection velocity on $\xi^\perp$ is $\sin\alpha$. The cross-sectional area is at most $\kappa_d\delta^d$. Combining this with the volume estimate of the tube yields the following inequality, which also holds when $\alpha = 0$:
\begin{align}\label{eq:pair_intersection}
|T_\omega \cap T_\xi| \lesssim_n \frac{\delta^n}{\delta + b_0(\omega,\xi)}.
\end{align}
For $c \ge 0$, let
\begin{align*}
W(y) \coloneqq \int c(\omega)\ind_{T_\omega}(y)\,\dd\sigma(\omega).
\end{align*}

In the two-dimensional case, comparing arc length and chord length gives
\begin{align*}
\sup_\omega \int_{\Sph} (\delta + b_0(\omega,\xi))^{-1}\,\dd\sigma(\xi) \lesssim \log(2/\delta).
\end{align*}
By \eqref{eq:pair_intersection}, symmetry, and $2c(\omega)c(\xi) \le c(\omega)^2 + c(\xi)^2$, we obtain
\begin{align*}
\|W\|_2^2 &= \int_{\Sph} \int_{\Sph} c(\omega)c(\xi)|T_\omega \cap T_\xi|\,\dd\sigma(\xi)\,\dd\sigma(\omega) \lesssim \delta^2\log(2/\delta)\|c\|_2^2.
\end{align*}
In the pairing on the left-hand side of \eqref{eq:finite_centres}, take $W = S_\mu^{\,\delta}$ for the selected tube centers. Taking square roots of both sides of the above inequality and dividing by $V_\delta \eqsim \delta$, the improved estimate in the planar case follows from the monotone convergence theorem and duality.

For the remaining estimates, take $v = 3$, or take $v = 2$ when $n \ge 3$. Let $r \coloneqq (dv)'$, and assume $\|c\|_r > 0$. Let
\begin{align*}
A_\omega(s) \coloneqq \int_{b_0(\omega,\xi) \le s} c(\xi)\,\dd\sigma(\xi).
\end{align*}
By \eqref{eq:pair_intersection}, among these $v$ tubes, select the first tube and the tube for which $b_0$ relative to the first tube is largest, and use the intersection volume of these two tubes to control the intersection volume of all $v$ tubes. Since
\begin{align*}
\frac{1}{\delta + b} = \frac{1}{\delta + 2} + \int_b^2 (\delta + s)^{-2}\,\dd s,
\end{align*}
Tonelli's theorem yields
\begin{align}\label{eq:multiple_intersection}
\int W^v &\lesssim_n \delta^n \bigg( \|c\|_r^v + \int_{\Sph} c(\omega) \int_0^2 A_\omega(s)^{v-1} s^{-2}\,\dd s\,\dd\sigma(\omega) \bigg).
\end{align}
Let $G(\omega) \coloneqq \sup_{s>0} s^{-d}A_\omega(s)$. Since the boundaries of the spherical caps have zero surface measure, replacing them by open spherical caps leaves the integral unchanged. To obtain the weak-type $(1,1)$ estimate, first cover an arbitrary compact subset of the superlevel set by finitely many spherical caps, then select pairwise disjoint spherical caps greedily in decreasing order of radius, and take their triple dilations. Using the spherical cap area estimate and reflecting across the spherical caps yields the required estimate. Combining this with the $L^\infty$ estimate, and discarding the part where $c \le c_n\lambda$, we obtain
\begin{align}\label{eq:maximal_distribution}
\sigma\{G > \lambda\} \le \frac{C_n}{\lambda} \int_{\{c > c_n\lambda\}} c\,\dd\sigma.
\end{align}
Integrating both sides of \eqref{eq:maximal_distribution} against $r\lambda^{r-1}\,\dd\lambda$, and then applying Tonelli's theorem, yields $\|G\|_r \le C_n\|c\|_r$.

By H\"older's inequality,
\begin{align*}
A_\omega(s) \le \min\{s^d G(\omega), C_n\|c\|_r s^{1/v}\}.
\end{align*}
Since $G$ is finite almost everywhere, for $\omega$ satisfying $0 < G(\omega) < \infty$, split the integral at
\begin{align*}
s_0 \coloneqq \bigg( \frac{\|c\|_r}{G(\omega)} \bigg)^{1/(d-1/v)}.
\end{align*}
Since $d(v-1) > 1$ and $(v-1)/v < 1$, we have
\begin{align*}
\int_0^2 A_\omega(s)^{v-1} s^{-2}\,\dd s 
&\le
G(\omega)^{v-1} \int_0^{s_0} s^{d(v-1)-2}\,\dd s 
+ C_n\|c\|_r^{v-1} \int_{s_0}^\infty s^{(v-1)/v-2}\,\dd s
\\&\lesssim_n \|c\|_r^{v-r} G(\omega)^{r-1}.
\end{align*}
Here $r - 1 = 1/(dv - 1)$. The case $G(\omega) = 0$ is immediate. By \eqref{eq:multiple_intersection}, H\"older's inequality, and the $L^r$ estimate obtained from \eqref{eq:maximal_distribution}, we have
\begin{align*}
\|W\|_v^v &\lesssim_n \delta^n \big( \|c\|_r^v + \|c\|_r^{v-r}\|c\|_r \|G\|_r^{r-1} \big) \lesssim_n \delta^n \|c\|_r^v.
\end{align*}

For $f \in L^{v'}(\R^n)$ and $0 \le c \in L^r(\Sph)$, repeat the step in \eqref{eq:finite_centres} of selecting tube centers from finitely many candidates.
With $W=S_\mu^{\,\delta}$, the first equality there and H\"older's inequality give
\begin{align*}
\frac1{V_\delta}\int_{\Sph} c(\omega)\int_{T_\delta(\omega,x_M(\omega))}|f(y)|\,\dd y\,\dd\sigma(\omega)
=
\frac1{V_\delta}\int_{\R^n}|f|W
\lesssim_n
\delta^{n/v-d}\|f\|_{v'}\|c\|_r,
\end{align*}
since $V_\delta\eqsim_n\delta^d$ and $\|W\|_v\le C_n\delta^{n/v}\|c\|_r$. By monotone convergence and duality, $\M_{v',dv}(\delta)\le C_n\delta^{1-n/v'}$, proving \eqref{eq:fixed_exponents}. 
\qed

\subsection{Proof of \Propref{pro:projective_comparison}}\label{ssec:projective_comparison}~~

\begin{proof}
Following the approach of Tao \pubcite{Section~4}{Tao}, we make a projective change of variables on each slice. By tracking the change in tube width before and after the transformation, we obtain \eqref{eq:projective_bound}.

Let $f \in L^1_{\rm loc}(\R^n)$. The integral of $|f|$ over a tube depends continuously on the two endpoints of the tube axis. Indeed, outside the boundary of the limiting tube, the indicator functions of the tubes converge, and these tubes are all contained in the same fixed bounded set. Therefore, in defining $K_\delta$, it suffices to take the supremum over centers with rational coordinates. In defining $N_\delta$, write the line segment as
\begin{align*}
I = x + [-t, 1-t]\omega,
\end{align*}
and take a countable dense set of parameter pairs $(t,\omega)$ in $[0,1] \times \Sph$. By the measurability of parameter-dependent integrals, both maximal functions are measurable.

For any line segment $J$ and $h > 0$, define $T_h(J)$ in the same way as above. Assume $|J| \le C$ and $0 < \delta \le 1$. The tube $T_{C\delta}(J)$ is contained in the Cartesian product of an interval of length at most $C + 2C\delta$ and a ball of radius $C\delta$ in the cross-section. Cover the interval by unit intervals, and then cover the cross-section ball by balls of radius $\delta/2$; this yields a cover consisting of at most $C_{n,C}$ tubes of width $\delta$. The axes of these tubes are unit line segments parallel to $J$. Therefore, for the direction $\vartheta$ parallel to $J$, we have
\begin{align}\label{eq:tube_cover}
\frac{1}{V_\delta} \int_{T_{C\delta}(J)} |f(y)|\,\dd y \le C_{n,C} K_\delta f(\vartheta).
\end{align}
Take $f = \ind_{B(0,2)}$; then $K_\delta f = 1$ on $\Sph$. Therefore,
\begin{align}\label{eq:kakeya_lower_bound}
\|K_\delta\|_{L^n(\R^n) \to L^n(\Sph)} \ge c_n.
\end{align}

Partition $\R^n$ into half-open unit cubes $Q$.
For $x\in Q$ every tube of width $\delta\le1$ about a unit segment through $x$ lies in $5Q$. We may therefore replace $f$ by $f\ind_{5Q}$. Translate the center of $Q$ to the origin and consider directions with $|\omega_n|\ge c$, where $c\coloneqq1/\sqrt n$.
For an integer $j\ge0$, let $s\coloneqq 2^{-j}$ and suppose $s\ge4\delta/c$. We consider the portion of the tube consisting of points
\begin{align*}
y=x+t\omega+e,
\end{align*}
where $s/2\le t\le s$ and $|e|<\delta$.
For $x=(x',t_0)$, with $x'\in\R^d$, write $z\coloneqq y_n-t_0$. Since $z=t\omega_n+e_n$ and $\delta\le cs/4$,
\begin{align*}
cs/4\le cs/2-\delta\le|z|\le s+\delta\le2s.
\end{align*}
For $z\ne0$, set $(Y',Y_n)\coloneqq\Phi_{s,t_0}(y)$, where the projective map and its inverse are given by
\begin{align*}
\Phi_{s,t_0}(y)\coloneqq\Bigl(\frac{sy'}{z},\frac{s}{z}\Bigr),\qquad y=\Bigl(\frac{Y'}{Y_n},t_0+\frac{s}{Y_n}\Bigr).
\end{align*}
The two half-spaces $z>0$ and $z<0$ have disjoint images. For $cs/4\le |z|\le2s$, the block triangular derivative gives
\begin{align}\label{eq:projective_jacobian}
|\det D\Phi_{s,t_0}(y)|=s^n|z|^{-n-1}\eqsim_n s^{-1}.
\end{align}

Let $w\coloneqq\omega'/\omega_n$. 
Since $z = t\omega_n + e_n$ and $y' = x' + t\omega' + e'$, we have
\begin{align}\label{eq:projective_identity}
Y' - Y_n x' - sw = \frac{s}{z}(e' - we_n), \qquad |Y_n| \le \frac{4}{c}.
\end{align}
Since $|w| \le 1/c$, \eqref{eq:projective_identity} yields
\begin{align*}
\dist\bigl(Y,(sw,0) + \R(x',1)\bigr) \le |Y' - Y_n x' - sw| \lesssim_n \delta.
\end{align*}
Since $|Y_n| \le 4/c$ and $|x'| \le \sqrt{d}/2$, the image of this region is contained in a thin tube of length $O_n(1)$ and width $O_n(\delta)$. The direction of this tube is
\begin{align*}
\vartheta(x') \coloneqq \frac{(x',1)}{(1 + |x'|^2)^{1/2}},
\end{align*}
which is independent of $\omega$.
Fix $s, t_0$. On the image of the set $5Q \cap \{cs/4 \le |y_n - t_0| \le 2s\}$, let $g_{s,t_0} \coloneqq |f \circ \Phi_{s,t_0}^{-1}|$, and extend it by zero outside this image. The function $g_{s,t_0}$ is independent of $x'$ and $\omega$. Choose a Borel measurable representative of $f$. By the inverse mapping formula, $g_{s,t_0}(Y)$ is jointly measurable in $(Y, t_0)$.
For $x = (x', t_0)$, define
\begin{align*}
D_s f(x) \coloneqq \sup_{|\omega_n| \ge c} \frac{1}{V_\delta}
\int_{\{x + t\omega + e : s/2 \le t \le s,\ |e| < \delta\}} |f(y)|\,\dd y.
\end{align*}
Fix $x$. By the local integrability of $f$ and the fact that the boundary of the thin tube has measure zero, the integral in the definition of $D_s f$ is continuous in $\omega$. Therefore, it suffices to take the supremum over a countable dense subset of $\{|\omega_n| \ge c\}$. Similarly, in the definition of $K_\delta$, take a countable dense family of tube centers; using the measurability of parameter-dependent integrals, we obtain that $K_\delta g_{s,t_0}(\vartheta(x'))$ is jointly measurable in $(x', t_0)$.
Fix $\omega$ satisfying $|\omega_n| \ge c$. By \eqref{eq:projective_identity}, the image of the integration region in the definition of $D_s f$ is contained in $T_{C_n\delta}(J)$, where $J$ is a line segment of length at most $C_n$ parallel to $\vartheta(x')$. By \eqref{eq:projective_jacobian} and \eqref{eq:tube_cover}, we obtain
\begin{align*}
\frac{1}{V_\delta} \int_{\{x + t\omega + e : s/2 \le t \le s,\ |e| < \delta\}} |f(y)|\,\dd y
\le
\frac{C_n s}{V_\delta} \int_{T_{C_n\delta}(J)} g_{s,t_0}(Y)\,\dd Y
\lesssim_n
s K_\delta g_{s,t_0}(\vartheta(x')).
\end{align*}
Taking the supremum over $\omega$ yields
\begin{align}\label{eq:slice_bound}
D_s f(x', t_0) \lesssim_n s K_\delta g_{s,t_0}(\vartheta(x')).
\end{align}
Integrating \eqref{eq:slice_bound} in $x'$ uses $\dd\sigma(\vartheta(x'))=(1+|x'|^2)^{-n/2}\,\dd x'\eqsim_n\dd x'$ on the cube. By \eqref{eq:projective_jacobian} and Tonelli's theorem,
\begin{align*}
\|D_s f\|_{L^n(Q)}^n
&\lesssim_n
s^n\|K_\delta\|_{L^n\to L^n}^n\int_{-1/2}^{1/2}\|g_{s,t_0}\|_n^n\,\dd t_0
\\&\lesssim_n
s^{n-1}\|K_\delta\|_{L^n\to L^n}^n
\int_{5Q}|f(y)|^n\int_{-1/2}^{1/2}\ind_{\{|y_n-t_0|\le2s\}}\,\dd t_0\,\dd y
\\&\lesssim_n
s^n\|K_\delta\|_{L^n\to L^n}^n\|f\|_{L^n(5Q)}^n,
\end{align*}
where the last inequality uses $|\{t_0\in[-1/2,1/2]:|y_n-t_0|\le2s\}|\le4s$.
Taking the $n$-th root on both sides yields
\begin{align}\label{eq:layer_bound}
\|D_s f\|_{L^n(Q)} \lesssim_n s \|K_\delta\|_{L^n \to L^n}\|f\|_{L^n(5Q)}.
\end{align}

\noindent\textbf{Summation.}

For a unit line segment passing through $x$, write a point $y$ in its $\delta$-neighborhood as $y = x + t\omega + e$, where $|t| \le 1$ and $|e| < \delta$. On each ray, take the interval $s/2 \le |t| \le s$, where $s = 2^{-j}$, $j \ge 0$. When $s \ge 4\delta/c$, choose a coordinate direction satisfying $|\omega_i| \ge c$, and apply \eqref{eq:layer_bound}.
The remaining points satisfy $|y-x|\le C_n\delta$. By $V_\delta\eqsim_n\delta^d$ and Minkowski's inequality,
\begin{align}\label{eq:near_tube_bound}
\biggl\|\frac{1}{V_\delta}\int_{B(x,C_n\delta)}|f(y)|\ind_{5Q}(y)\,\dd y\biggr\|_{L^n_x(Q)} &\le \frac{|B(0,C_n\delta)|}{V_\delta}\|f\|_{L^n(5Q)} \lesssim_n \delta\|f\|_{L^n(5Q)}.
\end{align}
Summing \eqref{eq:layer_bound} over $j$, the two signs and the $n$ coordinate choices, and using \eqref{eq:near_tube_bound}, we have
\begin{align*}
\|N_\delta f\|_{L^n(Q)} &\lesssim_n \Biggl(\delta+\|K_\delta\|_{L^n\to L^n} \sum_{j\ge0}2^{-j}\Biggr)\|f\|_{L^n(5Q)} \lesssim_n \|K_\delta\|_{L^n\to L^n}\|f\|_{L^n(5Q)}.
\end{align*}
The last inequality follows from \eqref{eq:kakeya_lower_bound} and $\delta\le1$.
The cubes $5Q$ have bounded overlap. Summing the $n$th powers over $Q$ gives \eqref{eq:projective_bound}.
\end{proof}

\appendix

\section{The periodic Dirichlet problem}\label{sec:periodic_dirichlet}

\subsection{Solvability}\label{ssec:solvability}~~
We study the periodic Dirichlet problem on the moving fibres of \Secref{sec:critical_kakeya}. For solvability on flat quaternionic quotients, see Ma and Zhu~\cite[Corollary~1.2 and Remark~5.2]{MaZhu}. We use the four-slot extension and the continuity method described by Xiangyu Wang~\cite[Theorem~2.5 and Appendix~A]{XWang}. To obtain the dependence on the parameters in \eqref{eq:holder_estimate}, we derive the global second-order H\"older bound directly from the weak Harnack inequality, the interior oscillation estimate and the boundary expansion of the tangential derivatives.

Fix $0<c_1<c_2$, $n\ge2$, $K\ge1$ and $0<h<1/(4K)$. As in \eqref{eqdf:fibre_coordinates}, write $a\coloneqq Kh$ and $\lambda\coloneqq h^{-30n}$. Let $z\coloneqq(T,\tau)\in\R\times\Ck$ with $a<s\coloneqq|\tau|<4$. Here $\Ck\coloneqq\R+\R k$, $ij=k$, $ki=j$, and $\Torus\coloneqq\R^n/(100\ZZ)^n$ carries Lebesgue measure on the period cell.

For $\zeta\coloneqq (X,P,Z)\in\Torus\times\Ck^d\times\Ck$, set
\begin{align}\label{eqdf:dirichlet_coordinates}
\begin{aligned}
Y
&\coloneqq
(\tau+Z)/\sqrt2,\quad y\coloneqq|Y|,\quad W\coloneqq P/Y,
\\\Phi
&\coloneqq
(Z-\tau)/\sqrt2+P\cdot P/(2Y),\quad Q\coloneqq\Phi/a,
\\r
&\coloneqq
100(|W|^2+|Q|^2)-1,\quad\Om_z\coloneqq\{Y\ne0,\ r<0\}.
\end{aligned}
\end{align}
The dot product is complex bilinear over $\Ck$. Write $e_0\coloneqq 1$, $e_1\coloneqq i$, $e_2\coloneqq j$ and $e_3\coloneqq k$. The three real slots of coordinate $l$ are $X_l$ and the coefficients of $(P,Z)_l i$ in the basis $i,j$. For a real function $v$, define
\begin{align*}
\begin{aligned}
G_{\fib}(v)_l
&\coloneqq
\sum_{\alpha=0}^2 e_\alpha\partial_{l\alpha}v,
\\H_{\fib}(v)_{lm}
&\coloneqq
\sum_{\alpha,\beta=0}^2 e_\alpha\bar e_\beta\partial_{l\alpha}\partial_{m\beta}v.
\end{aligned}
\end{align*}

Define $B_0\coloneqq \lambda|\Phi|^2$, $B_{\fib}\coloneqq H_{\fib}(B_0)$ and $R\coloneqq H_{\fib}(r)$. The determinant of a quaternionic Hermitian matrix is its Moore determinant, the product of its real eigenvalues.

Let $f$ be a periodic trigonometric polynomial with $\|f\|_2=1$ and $g_T\coloneqq e^{-iT|D|}f$. Normalize Fourier coefficients by $100^{-n}$.
In a fixed orthonormal frame write $\xi=(\xi_\perp,\xi_b)$ for $\xi\in(2\pi/100)\ZZ^n$. On the Fourier support of $f$, set $\kappa\coloneqq(|\xi|+\xi_b)/\sqrt2$ and $v\coloneqq\xi_\perp/\kappa$. Assume that $c_1\le h|\xi|\le c_2$, $\kappa>0$ and $|v|\le\gamma\le1/40$.
Set $m_\xi\coloneqq(\kappa/y)^{d/2}e^{-\kappa y|W-v|^2/2}$. The real symbols of $S_0,S_1$ on the support are, respectively,
\begin{align*}
\frac{1+\Rea W\cdot v/2}{\sqrt2}m_\xi,\qquad\frac{\operatorname{Im}_k W\cdot v}{2\sqrt2}m_\xi.
\end{align*}
Both symbols vanish off the support.

Let $J_h$ be the periodization of $c_n h^{-n}(1+|X/h|^2)^{-n-2}$, normalized to have mass one. Choose $g\in C^\infty(\Ck)$ with $0\le g\le1$, $g=1$ for $|Q|\le1/100$, and $g=0$ for $|Q|\ge1/20$. For $0\le t\le1$, define
\begin{align}\label{eqdf:path_densities}
\begin{aligned}
\mu
&\coloneqq
g(Q)J_h*_{X}(|S_0g_T|^2+|S_1g_T|^2)+h^{50n}\det R,
\\g_t
&\coloneqq
(1-t)\det(B_{\fib}+R)+t\lambda\mu.
\end{aligned}
\end{align}

\begin{theorem}\label{thm:periodic_dirichlet}
For each $z,t$ as in \eqref{eqdf:dirichlet_coordinates} and \eqref{eqdf:path_densities}, write $D_u\coloneqq B_{\fib}+H_{\fib}(u)$. The Dirichlet problem
\begin{align}\label{eq:dirichlet_problem}
D_u>0,\qquad\det D_u=g_t,\qquad u|_{\partial\Om_z}=0.
\end{align}
has a unique real solution smooth up to the lateral boundary. For fixed $h,K,f$ and orthonormal frame, the solution in fixed-domain coordinates is jointly smooth in $(z,t)$ and the spatial variables up to the lateral boundary. For fixed $n,c_1,c_2,h,K,g$ there are $\alpha\in(0,1)$ and $0<c<C$, uniform in $z,t,f$ and the frame, such that
\begin{align}\label{eq:holder_estimate}
\|u\|_{C^{2,\alpha}(\overline{\Om_z})}\le C,\qquad cI\le D_u\le CI.
\end{align}
\end{theorem}

\subsection{Proof of \Thmref{thm:periodic_dirichlet}}\label{ssec:dirichlet_proof}~~

Fix $h,K$. The chart, data and solution bounds are uniform in $z,t,f$ and the frame. The linear estimates at an individual solution may depend on its ellipticity and H\"older bounds. The estimates in \Thmref{thm:amplitude_bounds} use the explicit bounds in Section~\ref{sec:critical_kakeya}.

We extend the problem to four real slots and use comparison to obtain uniqueness. For fixed $z$, let $I_z$ be the set of parameters $t\in[0,1]$ for which \eqref{eq:dirichlet_problem} has a smooth admissible four-slot solution up to the lateral boundary. The isomorphism \eqref{eq:dirichlet_isomorphism} and regularity give relative openness of $I_z$. For closedness, we first obtain uniform second-derivative bounds. We then use \Lemref{lem:weak_harnack} to estimate the interior oscillation of the Hessian and the boundary slopes of tangential derivatives. The resulting estimate \eqref{eq:holder_estimate} gives compactness. Finally, we use \eqref{eq:dirichlet_isomorphism} on a fixed domain to obtain smooth dependence on $(z,t)$.

\subsubsection{Geometry and comparison}\label{sssec:geometry_comparison}~~

Let $U \coloneqq \{|W|^2 + |Q|^2 < 1/100\}$. The inverse of the change of variables in \eqref{eqdf:dirichlet_coordinates} is
\begin{align}\label{eqdf:inverse_chart}
\begin{aligned}
D_W &\coloneqq 1 + W \cdot W/2, \qquad Y = (\sqrt{2}\tau + aQ)/D_W, \\
\chi_\tau(W,Q) &\coloneqq (WY, \sqrt{2}Y - \tau).
\end{aligned}
\end{align}
When $a \le s \le 4$, on the closed ball $\overline{U}$ we have
\begin{align*}
0.995 \le |D_W| \le 1.005, \qquad 1 < \frac{\sqrt{2}-0.1}{1.005} \le \frac{y}{s} \le \frac{\sqrt{2}+0.1}{0.995} < 2.
\end{align*}
Therefore, $\chi_\tau$ and its inverse map \eqref{eqdf:dirichlet_coordinates} are smooth in a neighborhood of their respective closed domains, and
\begin{align*}
\Omega_z = \mathbb{T}_{100}^n \times \chi_\tau(U).
\end{align*}
Since $|\nabla_{W,Q}r| = 20$ on $\partial U$, the partial derivatives of $r$ with respect to the spatial variables are nowhere zero on the lateral boundary. Fixing $\tau$, differentiating \eqref{eqdf:inverse_chart} yields
\begin{align*}
D_W\,\dd Y = a\,\dd Q - YW \cdot \dd W, \qquad \dd P = Y\,\dd W + W\,\dd Y, \qquad \dd Z = \sqrt{2}\,\dd Y.
\end{align*}
Taking the exterior product of the $d$ components of $\dd P$ with $\dd Z$ yields
\begin{align*}
\det_{\Ck} D\chi_\tau = \frac{\sqrt{2}aY^d}{D_W}.
\end{align*}

Let $J \coloneqq \partial_{P,Z}(10W,10Q)$, and let $e_n'$ denote the last coordinate unit column vector. For a real-valued function $w$ depending only on $\omega = (P,Z)$, by the definition of $H_{\mathrm{fib}}$,
\begin{align*}
H_{\mathrm{fib}}(w)_{lm} = 4\partial_{\bar\omega_l}\partial_{\omega_m}w,
\end{align*}
where we used $i\bar j = -k$ and $j\bar i = k$. Let $M \coloneqq \lambda a^2/100$; then $B_0 = M|10Q|^2$. Therefore,
\begin{align*}
R = 4J^*J, \qquad B_{\mathrm{fib}} = 4MJ^*e_n'(e_n')^*J.
\end{align*}
The entries of these matrices all belong to $\Ck$. Unitarily diagonalizing them over the complex field also yields a unitary diagonalization in the quaternionic sense, with the same real eigenvalues. Since $J^{-1} = D\chi_\tau/10$, we have
\begin{align*}
\det R = 4^n \bigg| \det_{\Ck} J \bigg|^2 = \frac{4^n 10^{2n}|D_W|^2}{2a^2y^{2d}}.
\end{align*}
From $a \le s$ and $y \le 2s$, differentiating \eqref{eqdf:inverse_chart} gives $\|D\chi_\tau\|_{\mathrm{op}} \le C_n s$. Therefore,
\begin{align}\label{eq:background_hessian}
R = 4J^*J \ge 4\|J^{-1}\|_{\mathrm{op}}^{-2}I \ge c_n s^{-2}I.
\end{align}
The matrix $B_{\mathrm{fib}}$ has rank one. In particular, when $n \ge 2$, $\det B_{\mathrm{fib}} = 0$. For $b \ge 0$, factoring out $4J^*$ and $J$ in the complex determinant gives
\begin{align}\label{eq:determinant_polynomial}
\begin{aligned}
\det(B_{\mathrm{fib}} + bR) 
= 
(\det R)\det_{\Ck}(bI + Me_n'(e_n')^*) 
= 
(\det R)b^{n-1}(b+M).
\end{aligned}
\end{align}

To estimate the given data, using the relations on the Fourier support $|\xi|^2 = \xi_b^2 + |\xi_\perp|^2$ and $|v| \le 1/40$, we obtain
\begin{align*}
|\xi| = \frac{\kappa}{\sqrt{2}}(1 + |v|^2/2), \qquad \frac{\sqrt{2}c_1}{h(1+1/3200)} \le \kappa \le \frac{\sqrt{2}c_2}{h}.
\end{align*}
There are only finitely many lattice points in this annulus. By the Cauchy--Schwarz inequality, we have
\begin{align*}
|\hat{f}(\xi)| \le 100^{-n/2}.
\end{align*}
The moduli of the time phase factors are all $1$. By \eqref{eqdf:inverse_chart}, when $a \le |\tau| \le 4$, all derivatives of the given data with respect to the spatial variables and the parameter are uniformly bounded, and these bounds are also uniform with respect to the choice of orthonormal basis.

By \eqref{eqdf:path_densities}, we have $\lambda\mu \ge h^{20n}\det R$. Taking $b = 1$ in \eqref{eq:determinant_polynomial} yields
\begin{align*}
\frac{g_t}{\det R} = (1-t)(1+M) + t\frac{\lambda\mu}{\det R} \ge \min\{1+M, h^{20n}\} > 0.
\end{align*}
From the upper bound for $g_t$ and \eqref{eq:background_hessian}, we obtain
\begin{align*}
\frac{g_t}{\det R} \le C.
\end{align*}

\textbf{Extension to the four-slot setting and comparison principle.} Add one $k$-slot to each quaternionic coordinate, and extend the given data constantly along the new coordinate to
\begin{align*}
\widetilde{\Omega}_z \coloneqq \Omega_z \times (\mathbb{R}/\mathbb{Z})^n.
\end{align*}
Extend the range of summation in the definitions of the operators $H,G$ to $\alpha,\beta \le 3$, still denoting the resulting operators by $H,G$. For functions independent of the newly added slots, their Hessian matrix agrees with that in the three-slot setting. In particular,
\begin{align*}
H(r) = R, \qquad H(B_0) = B_{\mathrm{fib}}.
\end{align*}
In the four-slot setting, denote $D_u \coloneqq B_{\mathrm{fib}} + H(u)$. If $H(\psi) > 0$, then the potential function $\psi$ is called admissible.
For a real rank-one matrix $\xi\xi^{\mathsf T}$, denote
\begin{align*}
\widehat\xi_l \coloneqq \sum_\alpha e_\alpha\xi_{l\alpha}.
\end{align*}
Its quaternionic contraction is $\widehat\xi\widehat\xi^*$, and $|\widehat\xi| = |\xi|$. Hence, by spectral decomposition, this contraction preserves the positive semidefinite order in both the three-slot and four-slot settings.

Let $\psi_1,\psi_2$ be admissible $C^2$ potential functions satisfying $\psi_1 \le \psi_2$ on the lateral boundary, and
\begin{align*}
\det H(\psi_1) \ge \det H(\psi_2).
\end{align*}

If for some $\varepsilon > 0$ the maximum of the function $\psi_1 - \psi_2 + \varepsilon r$ is positive, then this maximum is attained in the interior. At this point we have
\begin{align*}
H(\psi_1) + \varepsilon R \le H(\psi_2).
\end{align*}
Since $R > 0$ by \eqref{eq:background_hessian}, by the monotonicity of the determinant,
\begin{align*}
\det H(\psi_1) < \det(H(\psi_1) + \varepsilon R) \le \det H(\psi_2),
\end{align*}
a contradiction. Letting $\varepsilon \to 0^+$, we obtain $\psi_1 \le \psi_2$. Since $r \le 0$ also holds on the boundary of relatively compact subdomains, the above argument applies equally to these subdomains.

In particular, \eqref{eq:dirichlet_problem} has at most one admissible solution. When translating along the newly added slots, the given data remain unchanged; hence by uniqueness, for any $\eta,\eta' \in (\mathbb{R}/\mathbb{Z})^n$, we have
\begin{align*}
u(X,P,Z,\eta+\eta') = u(X,P,Z,\eta).
\end{align*}
Therefore, the solution in the four-slot setting reduces to that of the three-slot problem. Conversely, extending the solution in the three-slot setting constantly along the new coordinate yields an admissible solution in the four-slot setting.

\subsubsection{The continuity method and openness}\label{sssec:continuity_method}~~

Fix $z$. By \eqref{eqdf:path_densities}, $g_0 = \det(B_{\fib} + R)$. Hence $u_0 = r$ and $0 \in I_z$. For $t \in I_z$, the inequality $D_{u_t} \ge 0$ extends to the boundary, and on the boundary one has $\det D_{u_t} = g_t > 0$. Therefore $D_{u_t} > 0$ on the entire closed region.
By \eqref{eq:determinant_polynomial}, the function $b^{n-1}(b+M)$ is strictly increasing from zero to infinity on $[0,\infty)$. Using the upper and lower bounds for $g_t/\det R$, choose constants $0 < b_- \le 1 \le b_+$ independent of $z,t,f$ and the chosen frame such that
\begin{align*}
\det(B_{\fib} + b_-R) \le g_t \le \det(B_{\fib} + b_+R).
\end{align*}
The potential functions $B_0 + b_-r$ and $B_0 + b_+r$ have the same boundary values. Define $\rho \coloneqq u_t/r$ in the interior of the region. By the comparison principle,
\begin{align}\label{eq:barrier_estimate}
b_- \le \rho \le b_+, \qquad b_+r \le u_t \le b_-r.
\end{align}
In coordinates $(\eta,r)$ near the lateral boundary, the zero boundary condition gives
\begin{align*}
\rho(\eta,r) = \int_0^1 \partial_r u_t(\eta,\theta r)\,\dd\theta.
\end{align*}
This formula extends $\rho$ smoothly to the lateral boundary and preserves the same upper and lower bounds. Since the spatial differential of $r$ is nonzero on the lateral boundary, and once the smooth dependence of $\partial_r$ on the parameter is known, this formula also applies to regions varying with the parameter.

\textbf{Linear Dirichlet isomorphism.} Denote $\psi \coloneqq B_0 + u_t$, $D \coloneqq H(\psi)$, and use $M : N \coloneqq \Rea\tr(MN)$ for the pairing between Hermitian matrices. In the real matrix representation, each eigenvalue occurs four times. Hence differentiating the determinant of a real matrix gives
\begin{align*}
\frac{\dd}{\dd\varepsilon}\log\det H(\psi + \varepsilon w)\Big|_{\varepsilon=0} &= \frac{1}{4}\tr(D_{\R}^{-1}H(w)_{\R}) = D^{-1}:H(w).
\end{align*}
The linearized operator and its symbol are, respectively,
\begin{align}\label{eqdf:linearization}
Lw \coloneqq D^{-1}:H(w), \qquad \sigma_L(\xi) \coloneqq \widehat\xi^*D^{-1}\widehat\xi.
\end{align}
Since $|\widehat\xi| = |\xi|$, the symbol satisfies
\begin{align*}
\lambda_{\max}(D)^{-1}|\xi|^2 \le \sigma_L(\xi) \le \lambda_{\min}(D)^{-1}|\xi|^2.
\end{align*}
Thus $L$ is a real elliptic operator of non-divergence type with no lower-order terms. When the solution is an admissible $C^{2,\alpha}$ solution, its coefficients belong to $C^{0,\alpha}$. When the solution is smooth, its coefficients are also smooth.

We use the Banach space
\begin{align*}
C_0^{j+2,\alpha}(\overline{\wt\Om_z}) \coloneqq \{w \in C^{j+2,\alpha}(\overline{\wt\Om_z}) : w|_{\partial\wt\Om_z} = 0\}.
\end{align*}
The subscript $0$ only prescribes that the trace of the function is zero. All derivatives with respect to the periodic variables are taken on the corresponding tori. We assert that the map
\begin{align}\label{eq:dirichlet_isomorphism}
L : C_0^{j+2,\alpha}(\overline{\wt\Om_z}) \longrightarrow C^{j,\alpha}(\overline{\wt\Om_z})
\end{align}
is an isomorphism in both of the following cases. When the solution is an admissible $C^{2,\alpha}$ solution, take $j = 0$. When the solution is a smooth admissible solution, one may take any integer $j \ge 0$.

For $0 \le \eta \le 1$, let $L_\eta \coloneqq (1-\eta)\Delta + \eta L$. Once a solution is fixed, these operators have common ellipticity bounds and $C^\alpha$ bounds. Cover the quotient space by finitely many flat interior coordinate charts and smooth boundary coordinate charts intersecting the lateral boundary. For $w \in C_0^{2,\alpha}(\overline{\wt\Om_z})$, the interior and boundary estimates \pubcite{Corollary~6.3}{GT} and \pubcite{Corollary~6.7}{GT} give
\begin{align*}
\|w\|_{C^{2,\alpha}} \lesssim \bigl(\|L_\eta w\|_{C^\alpha} + \|w\|_{C^0}\bigr).
\end{align*}
By \eqref{eq:background_hessian} and \eqref{eqdf:linearization},
\begin{align*}
\Delta r = \tr R > 0, \qquad Lr = D^{-1}:R \ge c_R\tr D^{-1} > 0.
\end{align*}
Hence $L_\eta r \ge c_* > 0$ on the entire closed region, and this estimate is uniform in $\eta$. Applying the maximum principle to $\pm w + c_*^{-1}\|L_\eta w\|_{C^0}r$ gives
\begin{align*}
\pm w \le -c_*^{-1}\|L_\eta w\|_{C^0}r, \qquad \|w\|_{C^0} \lesssim \|L_\eta w\|_{C^0}.
\end{align*}
Combining the two estimates above yields the uniform estimate in $\eta$:
\begin{align}\label{eq:linear_estimate}
\|w\|_{C^{2,\alpha}} &\lesssim \bigl(\|L_\eta w\|_{C^\alpha} + \|L_\eta w\|_{C^0}\bigr) \lesssim \|L_\eta w\|_{C^\alpha}.
\end{align}

When $\eta = 0$, take $F \in C^\alpha(\overline{\wt\Om_z})$, and take the product Fejér means of the variables on the two tori, denoted by $F_m$. By the nonnegativity and normalization of the averaging kernel,
\begin{align*}
\|F_m - F\|_{C^0} \to 0, \qquad \|F_m\|_{C^\alpha} \le \|F\|_{C^\alpha}.
\end{align*}
For $\xi \in (2\pi/100)\ZZ^n$ and $\kappa \in \ZZ^n$, take the Fourier mode
\begin{align*}
e^{i(X\cdot\xi + 2\pi\eta\cdot\kappa)}.
\end{align*}
For each mode of $F_m$, including the zero mode, solve on $\chi_\tau(U)$
\begin{align*}
(\Delta_{P,Z} - |\xi|^2 - 4\pi^2|\kappa|^2)w_{\xi,\kappa} = (F_m)_{\xi,\kappa}, \qquad w_{\xi,\kappa}|_{\partial\chi_\tau(U)} = 0.
\end{align*}
Since the region is smooth and bounded, the zeroth-order coefficient is nonpositive, and the given data belong to $C^{0,\alpha}$, one can apply \pubcite{Theorem~6.14}{GT} separately to the real and imaginary parts. 
Adding the solutions of all frequency modes yields a solution $w_m$ satisfying the zero boundary condition, namely $\Delta w_m = F_m$. When $F$ is real-valued, conjugate symmetry and the uniqueness of the solution imply that $w_m$ is also real-valued. By \eqref{eq:linear_estimate}, we obtain
\begin{align*}
\|w_m\|_{C^{2,\alpha}} \lesssim \|F_m\|_{C^\alpha} \lesssim \|F\|_{C^\alpha}.
\end{align*}
One can take a subsequence converging in $C^2$. Take any two points, consider the difference between the values of the functions in the subsequence at these two points, and then take the limit along the subsequence; this shows that the limiting function also satisfies the same Hölder estimate. Hence $\Delta$ is surjective, while \eqref{eq:linear_estimate} guarantees that it is injective.

If $L_\eta$ is invertible, then \eqref{eq:linear_estimate} gives
\begin{align*}
\|L_{\eta'} L_\eta^{-1} - I\| &= |\eta' - \eta|\,\|(L - \Delta)L_\eta^{-1}\| \lesssim |\eta' - \eta|\,\|L - \Delta\|.
\end{align*}

When $C|\eta' - \eta|\|L - \Delta\| < 1$, the Neumann series shows that $L_{\eta'}$ is invertible. Since the step size is independent of $\eta$, finitely many steps reach $L = L_1$.

For a smooth admissible solution and $j \ge 1$, the coefficients and boundary charts are smooth, and the trace of the function is zero. By the local boundary regularity conclusion at the end of the proof of \pubcite{Theorem~6.17}{GT} and \pubcite{Theorem~6.19}{GT}, if the given data belong to $C^{j,\alpha}$, then the resulting solution belongs to $C^{j+2,\alpha}$. By the mapping theorem, the inverse in \eqref{eq:dirichlet_isomorphism} is bounded. When the given data are independent of the added coordinate slot, translation invariance and uniqueness of the solution yield the isomorphism in the three-slot setting.

\textbf{Smoothness of solutions of the nonlinear equation from admissible $C^{2,\alpha}$ solutions.} Let $u \in C^{2,\alpha}$ be a solution of the four-slot problem, and assume $H(B_0 + u) > 0$ on the entire closed region. For a real symmetric matrix $M$ satisfying $\Hess(M) > 0$, define
\begin{align*}
\Hess(M)_{lm} \coloneqq \sum_{\alpha,\beta=0}^3 e_\alpha\bar e_\beta M_{l\alpha,m\beta}.
\end{align*}
Let $F(M) \coloneqq \log\det\Hess(M)$ and $f_0 \coloneqq \log g_t$. The equation is
\begin{align*}
F(D_x^2(B_0 + u)) = f_0(x).
\end{align*}
By \eqref{eqdf:linearization},
\begin{align*}
DF(M)[P] = A(M):P, \qquad \xi^{\mathsf T}A(M)\xi = \widehat\xi^*\Hess(M)^{-1}\widehat\xi.
\end{align*}
The pairing here is the pairing between real matrices, and $A(M)$ is positive definite.

Let $x = \Psi(y)$ be a smooth boundary coordinate chart defined on $B_2^+ \coloneqq B_2 \cap \{y_N > 0\}$, where $N \coloneqq 4n$. This chart maps the flat boundary to the lateral boundary. Write $v \coloneqq u \circ \Psi$, $E \coloneqq (D\Psi)^{-1}$, and let
\begin{align*}
C_\ell \coloneqq (D_x^2(\Psi^{-1})_\ell) \circ \Psi, \qquad B \coloneqq (D_x^2 B_0) \circ \Psi.
\end{align*}
For a real vector $p$ and a symmetric matrix $P$, define
\begin{align*}
\M(y,p,P) \coloneqq E(y)^{\mathsf T} P E(y) + \sum_{\ell=1}^N p_\ell C_\ell(y) + B(y).
\end{align*}
Then
\begin{align*}
(D_x^2(B_0 + u)) \circ \Psi = \M(y,Dv,D^2 v).
\end{align*}
Let $\F(y,p,P) \coloneqq F(\M(y,p,P))$. Then
\begin{align}\label{eq:flattened_equation}
\F(y,Dv,D^2 v) = f_0(\Psi(y)), \qquad v|_{y_N=0} = 0.
\end{align}

On $\Torus \times U \times (\R/\ZZ)^n$, choose finitely many coordinate charts defined on $B_2^+$, rescaled so that they extend smoothly across the flat boundary and so that the images of the flat disks of radius $1/4$ cover the entire lateral boundary. Compose these charts with the map
\begin{align*}
(X,W,Q,\eta) \mapsto (X,\chi_\tau(W,Q),\eta).
\end{align*}
By \eqref{eqdf:inverse_chart} and the compactness of the set $\{\tau : a \le |\tau| \le 4\}$, the resulting charts and their inverses have uniformly bounded derivatives of all orders on the upper half of the closed ball of radius $7/4$.
The images of the flat disks of radius $1/4$ have a uniform positive distance from the boundaries of the images of the corresponding disks of radius $1/2$. Therefore, any two sufficiently close points on the lateral boundary lie in the same disk of radius $1/2$ under these charts. Using the same distance lower bound, the portions $|y'| \le 1/2$ of the charts cover a uniform neighborhood of the lateral boundary.

Fix $i < N$ and $0 < |\varepsilon| < 1/4$. Let
\begin{align*}
y^+ \coloneqq y + \varepsilon e_i, \qquad q^+(y) \coloneqq q(y^+), \qquad \delta_\varepsilon q \coloneqq \frac{q^+ - q}{\varepsilon}.
\end{align*}
For each such $\varepsilon$, the function $w_\varepsilon \coloneqq \delta_\varepsilon v$ belongs to $C^{2,\alpha}(\overline{B_{3/2}^+})$ and has zero trace on the flat boundary.

Denote $p \coloneqq Dv$, $P \coloneqq D^2 v$, and $\M_y \coloneqq \M(y,p(y),P(y))$. By positive definiteness on the closed coordinate region and the linearity of $\Hess$, for $0 \le \theta \le 1$,
\begin{align*}
cI \le \Hess((1-\theta)\M_y + \theta\M_{y^+}) \le CI.
\end{align*}
Applying the fundamental theorem of calculus to \eqref{eq:flattened_equation} gives
\begin{align*}
\delta_\varepsilon(f_0\circ\Psi)=\delta_\varepsilon F(\mathcal M_y)=\overline A_\varepsilon:\delta_\varepsilon\mathcal M_y,
\end{align*}
where
\begin{align*}
\overline A_\varepsilon(y)\coloneqq\int_0^1 A((1-\theta)\mathcal M_y+\theta\mathcal M_{y^+})\,\dd\theta.
\end{align*}
Using $\delta_\varepsilon P=D^2w_\varepsilon$ and $\delta_\varepsilon p=Dw_\varepsilon$, the product rule gives
\begin{align*}
\delta_\varepsilon\mathcal M_y=E^{\mathsf T}D^2w_\varepsilon E+ \sum_{\ell=1}^N(\partial_\ell w_\varepsilon)C_\ell+\mathcal R_\varepsilon,
\end{align*}
where
\begin{align*}
\mathcal R_\varepsilon &\coloneqq (\delta_\varepsilon E)^{\mathsf T}P^+E^+ + E^{\mathsf T}P^+\delta_\varepsilon E + \sum_{\ell=1}^N p_\ell^+\delta_\varepsilon C_\ell+\delta_\varepsilon B.
\end{align*}
Let $a_\varepsilon \coloneqq E\overline A_\varepsilon E^{\mathsf T}$ and $b_{\varepsilon,\ell} \coloneqq \overline A_\varepsilon : C_\ell$. Then
\begin{align}\label{eq:difference_quotient}
a_\varepsilon : D^2 w_\varepsilon + \sum_{\ell=1}^N b_{\varepsilon,\ell}\partial_\ell w_\varepsilon = F_\varepsilon,
\end{align}
where $F_\varepsilon \coloneqq \delta_\varepsilon(f_0 \circ \Psi) - \overline A_\varepsilon : \mathcal R_\varepsilon$.

From the estimates along the line segment and the invertibility of $E$, we obtain $cI \le a_\varepsilon \le CI$. For any smooth coefficient or smooth datum $q$ in the coordinate chart,
\begin{align*}
\delta_\varepsilon q(y) = \int_0^1 \partial_i q(y+\theta\varepsilon e_i)\,\dd\theta, \qquad \|\delta_\varepsilon q\|_{C^\alpha} \le \|\partial_i q\|_{C^\alpha}.
\end{align*}
Since $v \in C^{2,\alpha}$, the $C^\alpha$ norms of $p^+$ and $P^+$ are bounded. By the estimates along the line segment and the smoothness of $A$, we obtain $\|\overline A_\varepsilon\|_{C^\alpha} \le C$. From \eqref{eq:difference_quotient} and the definitions of the coefficients and remainder terms, we have
\begin{align*}
\|a_\varepsilon\|_{C^\alpha} + \|b_\varepsilon\|_{C^\alpha} + \|F_\varepsilon\|_{C^\alpha} \le C.
\end{align*}
Moreover,
\begin{align*}
w_\varepsilon(y) = \int_0^1 v_i(y+\theta\varepsilon e_i)\,\dd\theta, \qquad \|w_\varepsilon\|_{C^{1,\alpha}} \lesssim \|v\|_{C^{2,\alpha}}.
\end{align*}

Let $L_\varepsilon \coloneqq a_\varepsilon : D^2 + b_\varepsilon \cdot D$. Choose a smooth cutoff function $\chi$ whose support is bounded away from the curved part of the boundary and which is identically $1$ on $B_1^+$. By \eqref{eq:difference_quotient}, we have
\begin{align*}
L_\varepsilon(\chi w_\varepsilon) &= \chi F_\varepsilon + 2(a_\varepsilon D\chi)\cdot Dw_\varepsilon + (a_\varepsilon : D^2\chi + b_\varepsilon \cdot D\chi)w_\varepsilon.
\end{align*}
The right-hand side is uniformly bounded in $C^\alpha$. Since $\chi w_\varepsilon$ has zero trace on the flat boundary, the boundary estimate \pubcite{Corollary~6.7}{GT} and the interior estimate \pubcite{Corollary~6.3}{GT} yield
\begin{align*}
\|w_\varepsilon\|_{C^{2,\alpha}(\overline{B_1^+})} \le C.
\end{align*}
Since $w_\varepsilon$ converges uniformly to $v_i$, using compactness in $C^2$ and passing the H\"older estimate to the limit yields $v_i \in C^{2,\alpha}(\overline{B_1^+})$. In interior coordinate charts, the same argument applies in each coordinate direction, thereby yielding $v \in C^{3,\alpha}$.

Since $v_i \in C^{2,\alpha}$ for $i < N$, all components of $(D^2 v)'$, obtained from $D^2 v$ by deleting $v_{NN}$, belong to $C^{1,\alpha}$. At any admissible second-order jet, we have
\begin{align*}
\frac{\partial\mathcal F}{\partial P_{NN}} = (EA(\mathcal M)E^{\mathsf T})_{NN} > 0.
\end{align*}
By the implicit function theorem, one can solve for $P_{NN}$ from \eqref{eq:flattened_equation}, expressing it as a smooth function $\mathcal G$ of $y,p,P',f_0 \circ \Psi$. By positive definiteness and the smooth extension of the coordinate chart, the second-order jet on the boundary also belongs to the open set of admissible jets. On a smaller coordinate chart,
\begin{align*}
v_{NN} = \mathcal G(y,Dv,(D^2 v)',f_0 \circ \Psi) \in C^{1,\alpha}.
\end{align*}
Therefore, $v$ has $C^{3,\alpha}$ regularity up to the flat boundary.

Assume $v \in C^{m,\alpha}$, where $m \ge 3$. Denote $A \coloneqq A(\mathcal M(y,Dv,D^2 v))$. For $i < N$, define
\begin{align*}
\mathcal R_i &\coloneqq (\partial_i E)^{\mathsf T} D^2 v\,E + E^{\mathsf T} D^2 v\,\partial_i E + \sum_{\ell=1}^N v_\ell\partial_i C_\ell + \partial_i B.
\end{align*}
Differentiating \eqref{eq:flattened_equation} yields
\begin{align}\label{eq:differentiated_equation}
(EAE^{\mathsf T}):D^2 v_i + \sum_{\ell=1}^N (A:C_\ell)\partial_\ell v_i = \partial_i(f_0 \circ \Psi) - A:\mathcal R_i.
\end{align}
This operator is strictly elliptic, and its coefficients and the right-hand side of the equation all belong to $C^{m-2,\alpha}$. Since the trace of $v_i$ on the flat boundary is zero, the local estimates in \pubcite{Theorem~6.17 and Theorem~6.19}{GT} yield $v_i \in C^{m,\alpha}$ on a smaller coordinate chart. Therefore,
\begin{align*}
(D^2 v)' \in C^{m-1,\alpha} \quad\Longrightarrow\quad v_{NN} = \mathcal G(y,Dv,(D^2 v)',f_0 \circ \Psi) \in C^{m-1,\alpha}.
\end{align*}
This proves $v \in C^{m+1,\alpha}$. In interior coordinate charts, take $E = I$ and $C_\ell = 0$, and apply \eqref{eq:differentiated_equation} in each direction. For each finite order, using a finite cover of the closed domain yields regularity up to the lateral boundary.

\noindent\textbf{Openness.} When $H(B_0+u)>0$ and $g_t>0$ on the closed domain, the map
\begin{align*}
(t,u) \longmapsto \log\det H(B_0+u) - \log g_t
\end{align*}
is smooth from the open set determined by the above conditions in $\R \times C_0^{2,\alpha}(\overline{\wt\Om_z})$ to $C^\alpha(\overline{\wt\Om_z})$. When $t \in I_z$, the derivative of this map with respect to $u$ is given by \eqref{eqdf:linearization}. Taking $j = 0$ in \eqref{eq:dirichlet_isomorphism} shows that this derivative is invertible. By the implicit function theorem, admissible $C^{2,\alpha}$ solutions exist for nearby parameter values. The regularity argument based on \eqref{eq:difference_quotient} and \eqref{eq:differentiated_equation} further yields smoothness of the solutions, so $I_z$ is relatively open in $[0,1]$.

\subsubsection{Second-derivative bounds}\label{sssec:second_derivatives}~~

For $t \in I_z$, denote $S \coloneqq \tr D^{-1}$. By the arithmetic-geometric mean inequality and \eqref{eq:dirichlet_problem} and \eqref{eq:background_hessian}, we have
\begin{align*}
S \ge n g_t^{-1/n} \ge c_0 > 0, \qquad Lr \ge c_R S.
\end{align*}
Fix a real unit vector $e$, and differentiate $\log\det D = \log g_t$ in the direction $e$. By \eqref{eqdf:linearization},
\begin{align*}
L\psi_e = (\log g_t)_e.
\end{align*}
Since $(D^{-1})_e = -D^{-1}D_e D^{-1}$, and $D^{-1/2}D_e D^{-1/2}$ is a Hermitian matrix, differentiating once more gives
\begin{align}\label{eq:second_directional}
L\psi_{ee} &= (\log g_t)_{ee} + \Rea\tr(D^{-1}D_e D^{-1}D_e) \notag \\
&= (\log g_t)_{ee} + \Rea\tr\bigl((D^{-1/2}D_e D^{-1/2})^2\bigr) \notag \\
&\ge (\log g_t)_{ee} \ge -C.
\end{align}
By the derivative bounds for $\log g_t$ and $Lr \ge c_R c_0$, take a uniform constant $C$ such that
\begin{align*}
L(\pm\psi_e + Cr) \ge 0, \qquad L(\psi_{ee} + Cr) \ge 0.
\end{align*}
By the maximum principle and $r = 0$ on the lateral boundary, we obtain
\begin{align}\label{eq:boundary_maximum}
|\psi_e(x)| &\le \sup_{\partial\wt\Om_z} |\psi_e| - Cr(x), \notag \\
\psi_{ee}(x) &\le \sup_{\partial\wt\Om_z} \psi_{ee} - Cr(x).
\end{align}
On the boundary, $\nabla u_t = \rho\nabla r$, and by \eqref{eq:barrier_estimate}, $b_- \le \rho \le b_+$. The first inequality in \eqref{eq:boundary_maximum} yields $\|\nabla\psi\|_\infty \le C$. Next, we estimate $D^2 u_t$ on the boundary.

\noindent\textbf{Tangential second derivatives and mixed second derivatives.} Perform the computation in a local Euclidean lift of $\wt\Om_z$, taking the chosen boundary point as the origin. Let $\nu$ be the outward unit normal vector, regard it as a quaternionic column vector, and denote by $P_{\mathrm{tan}}$ the real tangential projection. Since $u_t = \rho r$ near the boundary and $r = 0$ on the boundary, for real tangent vectors $e_1, e_2$, we have
\begin{align}\label{eq:tangent_identity}
D^2 u_t(e_1,e_2) = \rho D^2 r(e_1,e_2).
\end{align}

To estimate the mixed second derivatives, we adapt the tangential differentiation argument of Caffarelli, Nirenberg and Spruck~\cite[Section~2, (2.11)--(2.14)]{CNS1984}. For the quaternionic construction of the tangential vector field, see Xiangyu Wang~\cite[p.~39]{XWang}. For a real unit tangent vector $e$, define at the origin $v \coloneqq P_{\mathrm{tan}}D^2 r\,e / |\nabla r|$, and let
\begin{align*}
A \coloneqq v\nu^* - \nu v^* - \nu(\nu^* v)\nu^*.
\end{align*}
Write $X \coloneqq (e+Ax)\cdot\nabla$, where the dot product is the real Euclidean inner product and $Ax$ denotes left multiplication by the quaternion $x$. Since $\Rea(\nu^* v) = 0$, we have
\begin{align*}
A^* = -A, \qquad A\nu = v - \nu(v^*\nu + \nu^* v) = v.
\end{align*}
At the origin $Xr = 0$, and for any real tangent vector $w$,
\begin{align*}
\partial_w(Xr) &= D^2 r(w,e) + |\nabla r|\,\nu\cdot Aw = D^2 r(w,e) - |\nabla r|\,w\cdot v = 0.
\end{align*}
Applying Taylor's formula on the boundary gives $|Xu_t| = |\rho Xr| \le C|x|^2$.

For a real symmetric matrix $M$, denote by $\Hess(M)$ the four-slot contraction used in defining $H$. For $q \in \{1,i,j,k\}$, let $R_q$ be the real orthogonal matrix corresponding to right multiplication by $q$. Then
\begin{align}\label{eq:real_representation}
\Hess(M)_{\R} = \sum_q R_q M R_q^{\mathsf T}.
\end{align}
For a rank-one matrix $\xi\xi^{\mathsf T}$, apply both sides of the identity to a real column vector, and then use the identity $\sum_q q\,\Rea(\bar q z) = z$, valid for every quaternion $z$, to obtain the above formula. By linearity, this identity holds for every real symmetric matrix. The real representation $A_\R$ of left multiplication by $A$ commutes with each $R_q$. Since
\begin{align*}
D^2(X\psi) = X(D^2\psi) + A_\R^{\mathsf T} D^2\psi + D^2\psi\, A_\R,
\end{align*}
by \eqref{eq:real_representation} and $A^* = -A$, we obtain $H(X\psi) = XD + DA - AD$. Using the cyclic invariance of the real trace gives
\begin{align*}
L(X\psi) &= \Rea\tr(D^{-1}XD) + \Rea\tr(A - D^{-1}AD) = X\log g_t.
\end{align*}
Since $S \ge c_0$, the smoothness estimates for $B_0, \log g_t$ give
\begin{align*}
|L(Xu_t)| \le |X\log g_t| + |L(XB_0)| \le C(1+S) \le CS.
\end{align*}

Choose uniformly $r_0 > 0$ so that it is smaller than the radii of the coordinate charts and the injectivity radius of the two tori. On $B_{r_0} \cap \wt\Om_z$ in the Euclidean lift, let $b(x) \coloneqq C_1|x|^2 - C_2 r(x)$. Take $C_1$ sufficiently large so that it simultaneously controls the constant $C$ in the lateral-boundary estimate $|Xu_t| \le C|x|^2$ and the quantity
\begin{align*}
r_0^{-2} \sup_{B_{r_0} \cap \wt\Om_z} |Xu_t|
\end{align*}
controlled by \eqref{eq:boundary_maximum}.
Then $b\ge|Xu_t|$ on the boundary. Since $H(|x|^2)=8I$,
\begin{align*}
L(b\pm Xu_t)\le(8C_1+C-C_2c_R)S\le0
\end{align*}
for $C_2\ge(8C_1+C)/c_R$. The minimum principle gives $b\ge|Xu_t|$ in the intersection. Both sides vanish at the origin. As $\nabla u_t\cdot A\nu=\rho|\nabla r|\nu\cdot v=0$ there, differentiation along the inward normal gives
\begin{align}\label{eq:mixed_bound}
|D^2u_t(\nu,e)|
=
|\partial_\nu(Xu_t)(0)|
\le
C_2|\nabla r(0)|\le C.
\end{align}

\noindent\textbf{The pure normal derivative.}
Let $\nu^\perp\coloneqq\{w\in\mathbb H^n:\nu^*w=0\}$, a subspace of the real tangent space.
On the lateral boundary, applying the product rule to $u_t = \rho r$ yields
\begin{align*}
D = B_{\mathrm{fib}} + \rho R + G(r)G(\rho)^* + G(\rho)G(r)^*, \qquad G(r) = |\nabla r|\nu.
\end{align*}
When $D$ is compressed to $\nu^\perp$, the last two terms vanish. By \eqref{eq:barrier_estimate} and \eqref{eq:background_hessian}, we obtain
\begin{align*}
D|_{\nu^\perp} = (B_{\mathrm{fib}} + \rho R)|_{\nu^\perp} \ge b_- c_R I.
\end{align*}

Let
\begin{align*}
N_0 \coloneqq D^2\psi - \psi_{\nu\nu}\nu_{\mathbb{R}}\nu_{\mathbb{R}}^{\mathsf T}.
\end{align*}
In an orthonormal frame consisting of the real normal vector and real tangent vectors, since $B_0$ is smooth, each matrix entry of $N_0$ can be controlled using \eqref{eq:tangent_identity} and \eqref{eq:mixed_bound}. Hence, by \eqref{eq:real_representation}, we obtain $\|\mathcal{H}(N_0)\|_{\mathrm{op}} \le C$. In a standard quaternionic orthonormal basis with $\nu$ as the first basis vector,
\begin{align*}
D = \mathcal{H}(N_0) + \psi_{\nu\nu}\nu\nu^*.
\end{align*}
The determinant is an affine function of the first diagonal entry. By Schur's formula and extension by polynomial identity, the coefficient of this diagonal entry is $\det(D|_{\nu^\perp})$. Since $\det(D|_{\nu^\perp}) \ge (b_- c_R)^{n-1}$, \eqref{eq:dirichlet_problem} gives
\begin{align*}
|\psi_{\nu\nu}| &= \frac{|g_t - \det\mathcal{H}(N_0)|}{\det(D|_{\nu^\perp})} \le (b_- c_R)^{1-n}(g_t + |\det\mathcal{H}(N_0)|) \le C.
\end{align*}
Now, by the second inequality in \eqref{eq:boundary_maximum}, we have $D^2\psi \le CI$ on the entire fiber. 
Since $\Delta\psi=\tr D>0$, we have $D^2\psi\ge-(4n-1)CI$. By \eqref{eq:real_representation}, $D\le CI$, whence
\begin{align*}
\lambda_{\min}(D)\ge C^{1-n}\det D=C^{1-n}g_t\ge c>0.
\end{align*}
Combining these bounds with \eqref{eq:barrier_estimate} gives
\begin{align}\label{eq:uniform_hessian}
\|\psi\|_{C^2}\le C,\qquad cI\le D\le CI.
\end{align}

\subsubsection{The weak Harnack inequality}\label{sssec:weak_harnack}~~

For the weak Harnack inequality and the interior and boundary estimates let $N\coloneqq 4n$ and $L_0\coloneqq A(x):D^2$ in Euclidean coordinates. Assume that there are constants $0<\lambda_0\le\Lambda_0$ such that
\begin{align*}
\lambda_0 I\le A(x)\le\Lambda_0 I.
\end{align*}
The structural constants in the following lemma depend only on $N,\lambda_0,\Lambda_0$.

\begin{lemma}\label{lem:weak_harnack}
There exist $\theta\in(0,1/2)$, $\delta\in(0,1)$ and $C<\infty$ such that, for any smooth nonnegative $w$ in $B_R(x_0)$ with $L_0w\le B$ and $B\ge0$,
\begin{align}\label{eq:weak_harnack}
\biggl(\frac1{|B_{\theta R}|} \int_{B_{\theta R}(x_0)} w^\delta\,\dd x\biggr)^{1/\delta}\le C\left(\inf_{B_{\theta R}(x_0)}w+R^2B\right).
\end{align}
\end{lemma}

\begin{proof}
\emph{A contact-set estimate.} Let $Q_1$ be the cube of side length one centered at the origin. Suppose $w\ge0$ and $L_0w\le1$ in $B_{4\sqrt N}$, with $w(x_*)\le1$ for some $x_*\in3Q_1$. Take $\rho_0\coloneqq 1/16$, $R_0\coloneqq 3\sqrt N$ and $\ell>0$ with $(\ell+2)\lambda_0>N\Lambda_0$. Direct differentiation gives
\begin{align}\label{eq:radial_supersolution}
L_0|x|^{-\ell}
&=
\ell|x|^{-\ell-2}\bigl[(\ell+2)(x/|x|)^{\mathsf T}A(x)(x/|x|)-\tr A(x)\bigr]\notag
\\&\ge
\ell|x|^{-\ell-2}\bigl[(\ell+2)\lambda_0-N\Lambda_0\bigr]>0.
\end{align}

On the annulus $\rho_0\le|x|\le R_0$, the function
\begin{align*}
V(x)\coloneqq C_0(|x|^{-\ell}-R_0^{-\ell})
\end{align*}
satisfies $L_0V>1$ on the annulus and $V>1$ on $\rho_0\le|x|\le3\sqrt N/2$ for sufficiently large $C_0$.
If $|x_*| \le \rho_0$, take $y = x_*$. Otherwise, $w - V < 0$ at $x_*$, while $w - V \ge 0$ on the outer sphere. Since $L_0(w - V) < 0$, $w - V$ attains its minimum at some point $y$ on the inner sphere. In either case, $y\in\overline B_{\rho_0}$ and
\begin{align*}
w(y) \le C_1 \coloneqq \max\{1, C_0(\rho_0^{-\ell} - R_0^{-\ell})\}.
\end{align*}

For each $z \in B_{\rho_0}$, minimize $w(x) + A_1|x - z|^2$ on $\overline Q_1$. Choose $A_1 \ge 1$, depending only on the structural constants, such that
\begin{align*}
A_1(1/2 - \rho_0)^2 > C_1 + 4A_1\rho_0^2.
\end{align*}
The value of this function at $y$ is at most $M \coloneqq C_1 + 4A_1\rho_0^2$, while its values on the boundary are all greater than $M$. At any minimizer $x \in Q_1$, we have
\begin{align*}
w(x) \le M, \qquad D^2w(x) + 2A_1I \ge 0, \qquad z = x + \frac{\nabla w(x)}{2A_1}.
\end{align*}
On the set where the first two inequalities above hold, we have
\begin{align*}
\lambda_0 \tr(D^2w + 2A_1I) \le L_0w + 2A_1\tr A \le 1 + 2A_1N\Lambda_0.
\end{align*}
The map $x \mapsto x + \nabla w(x)/(2A_1)$ maps this set into a set containing $B_{\rho_0}$. By the arithmetic-geometric mean inequality, we obtain
\begin{align*}
0 \le \det \left( I + \frac{D^2w}{2A_1} \right) \le \left( \frac{1 + 2A_1N\Lambda_0}{2A_1N\lambda_0} \right)^N.
\end{align*}
The area formula gives $|B_{\rho_0}|\le C|\{w\le M\}\cap Q_1|$. Hence, for some $\eta\in(0,1)$,
\begin{align}\label{eq:contact_estimate}
|\{w\le M\}\cap Q_1|\ge\eta|Q_1|.
\end{align}

\emph{Decay of the level sets.} Let $E_j\coloneqq\{w>M^j\}\cap Q_1$ for $j\ge0$. Suppose a dyadic subcube $Q$ satisfies $|E_{j+1}\cap Q|>(1-\eta)|Q|$. By \eqref{eq:contact_estimate}, $Q\ne Q_1$. Let $l\le1/2$ be its side length and $x_Q$ its center. If the parent contained a point with $w\le M^j$, then
\begin{align*}
w_Q(x)\coloneqq M^{-j}w(x_Q+lx)
\end{align*}
would take a value at most one in $3Q_1$.
For $|x| < 4\sqrt{N}$, we have
\begin{align*}
|x_Q + lx| &\le \frac{1}{2}(1-l)\sqrt{N} + 4l\sqrt{N} < 4\sqrt{N}, \\
A(x_Q + lx) : D^2 w_Q(x) &\le l^2 M^{-j} \le 1.
\end{align*}
Applying \eqref{eq:contact_estimate} to $w_Q$ yields
\begin{align*}
|E_{j+1} \cap Q| = l^N|\{w_Q > M\} \cap Q_1| \le (1-\eta)|Q|,
\end{align*}
which gives a contradiction. Hence, apart from the boundary of the cube, the parent cube of $Q$ is contained in $E_j$.

By the dyadic differentiation theorem, the maximal dyadic cubes in which the density of $E_{j+1}$ is greater than $1-\eta$ cover all of $E_{j+1}$ except a null set. Among the parent cubes of these cubes, taking the maximal ones with respect to inclusion yields pairwise disjoint cubes. Up to a null set, they are all contained in $E_j$, and the density of $E_{j+1}$ in each such cube is at most $1-\eta$. Therefore,
\begin{align*}
|E_{j+1}| \le (1-\eta)|E_j|, \qquad |E_j| \le (1-\eta)^j|Q_1|.
\end{align*}
Choose $0 < \delta < 1$ such that $M^\delta(1-\eta) < 1$. Summing over the level sets yields
\begin{align*}
\int_{Q_1} w^\delta \,\dd x &\le |Q_1| + \sum_{j \ge 0} M^{(j+1)\delta}|E_j| \le |Q_1| \left( 1 + \frac{M^\delta}{1 - M^\delta(1-\eta)} \right).
\end{align*}

For the ball $B_R(x_0)$, let $\theta \coloneqq 1/(8\sqrt{N})$. Given $\epsilon > 0$, rescale as follows:
\begin{align*}
\widetilde{w}(x) \coloneqq \frac{w(x_0 + Rx/(4\sqrt{N}))}{\inf_{B_{\theta R}(x_0)} w + R^2 B + \epsilon}.
\end{align*}
On $B_{4\sqrt{N}}$, the rescaled operator has the same upper and lower ellipticity bounds, and
\begin{align*}
A(x_0 + Rx/(4\sqrt{N})) : D^2\widetilde{w}(x) \le \frac{R^2 B}{16N(\inf_{B_{\theta R}(x_0)} w + R^2 B + \epsilon)} \le 1.
\end{align*}
By the definition of the infimum, there exists a point $x \in B_{1/2} \subseteq Q_1$ such that $\widetilde{w}(x) \le 1$. Therefore,
\begin{align*}
\frac{1}{|B_{1/2}|}\int_{B_{1/2}} \widetilde{w}^\delta \,\dd x \le \frac{1}{|B_{1/2}|}\int_{Q_1} \widetilde{w}^\delta \,\dd x \le C.
\end{align*}
Restoring the original scale and then letting $\epsilon \to 0^+$ yields \eqref{eq:weak_harnack}.
\end{proof}

\subsubsection{Interior Hessian estimates}\label{sssec:hessian_oscillation}~~

Let $f_0 \coloneqq \log g_t$ and $A(x) \coloneqq A(D^2\psi(x))$. By \eqref{eq:dirichlet_problem} we have $F(D^2\psi) = f_0$. By \eqref{eqdf:linearization} and \eqref{eq:uniform_hessian}, the operator $L = A(x):D^2$ is uniformly elliptic. When $\mathcal{H}(M) > 0$,
\begin{align*}
D^2 F(M)[P,P] = -\operatorname{Re}\operatorname{tr}\big( (\mathcal{H}(M)^{-1/2}\mathcal{H}(P)\mathcal{H}(M)^{-1/2})^2 \big) \le 0.
\end{align*}
Hence, by concavity, we obtain
\begin{align}\label{eq:concavity_estimate}
f_0(x) - f_0(y) \le A(y):(D^2\psi(x) - D^2\psi(y)).
\end{align}

To estimate in each direction, we choose finitely many real unit vectors $e_1,\dots,e_m$ such that every matrix $A$ satisfying $\lambda_0 I \le A \le \Lambda_0 I$ can be represented as
\begin{align}\label{eq:finite_directions}
A = \sum_{j=1}^m a_j e_j e_j^{\mathsf T},
\end{align}
where $0 < \lambda_1 \le a_j \le \Lambda_1$ for each $j$ and where $m, \lambda_1, \Lambda_1$ and these directions depend only on $N, \lambda_0, \Lambda_0$. Fix a positive definite matrix $A$, let $u_i$ be its standard orthonormal eigenbasis with corresponding eigenvalues $\lambda_i$, and for $i < j$, denote $u_{ij}^\pm \coloneqq (u_i \pm u_j)/\sqrt{2}$. Then
\begin{align*}
u_{ij}^+ (u_{ij}^+)^{\mathsf T} + u_{ij}^- (u_{ij}^-)^{\mathsf T} = u_i u_i^{\mathsf T} + u_j u_j^{\mathsf T}.
\end{align*}
The orthogonal projections onto the lines spanned by $u_i$ and $u_{ij}^\pm$ generate the space of real symmetric matrices. When $0 < \epsilon < \min_i \lambda_i/(N-1)$,
\begin{align*}
A = \sum_i (\lambda_i - (N-1)\epsilon)u_i u_i^{\mathsf T} + \epsilon \sum_{i<j} \big( u_{ij}^+(u_{ij}^+)^{\mathsf T} + u_{ij}^-(u_{ij}^-)^{\mathsf T} \big).
\end{align*}
Taking a linear right inverse of the map sending coefficients to the linear combination of the aforementioned projections, one can select a set of positive coefficients for each matrix in a neighborhood of $A$.

Cover the set $\{(\lambda_0/2)I \le A \le 2\Lambda_0 I\}$ with finitely many such neighborhoods, and combine the direction sets corresponding to each neighborhood. For $A$ within the original range of values, we have
\begin{align*}
\frac{\lambda_0}{2}I \le A - \frac{\lambda_0}{2m}\sum_{j=1}^m e_j e_j^{\mathsf T} \le 2\Lambda_0 I.
\end{align*}
Choose a neighborhood containing the intermediate matrix, represent this matrix in the directions associated with that neighborhood, and then add back the previously subtracted matrix. This proves \eqref{eq:finite_directions}, with $a_j \ge \lambda_0/(2m)$. The upper bound on the coefficients follows from the trace estimate $\sum_j a_j \le N\Lambda_0$.

Let $w_j \coloneqq \psi_{e_j e_j}$. For concentric balls $B_R$ within the fiber, denote
\begin{align*}
M_j(R) \coloneqq \sup_{B_R} w_j, \qquad m_j(R) \coloneqq \inf_{B_R} w_j, \\
O(R) \coloneqq \sum_{j=1}^m (M_j(R) - m_j(R)).
\end{align*}
By \eqref{eq:second_directional}, $Lw_j \ge (\log g_t)_{e_j e_j} \ge -C$. Therefore, in $B_R$ we have $M_j(R) - w_j \ge 0$ and $L(M_j(R) - w_j) \le C$. Taking $b \coloneqq \theta R$, application of \eqref{eq:weak_harnack} yields
\begin{align*}
\bigg( \frac{1}{|B_b|}\int_{B_b} (M_j(R) - w_j)^\delta\,\dd x \bigg)^{1/\delta} \lesssim M_j(R) - M_j(b) + R^2.
\end{align*}
For $x,y \in B_b$, substituting \eqref{eq:finite_directions} into \eqref{eq:concavity_estimate}, and using the fact that $f_0$ satisfies a Lipschitz condition, yields
\begin{align*}
a_i(y)(w_i(y) - w_i(x)) &\le f_0(y) - f_0(x) + \sum_{j \ne i} a_j(y)(w_j(x) - w_j(y)) \lesssim R + \sum_{j \ne i} (M_j(R) - w_j(y)).
\end{align*}
Using $a_i(y) \ge \lambda_1$, letting $w_i(x)$ tend to $m_i(b)$, and then adding $M_i(R) - w_i(y)$ to both sides of the resulting inequality, we obtain
\begin{align*}
M_i(R) - m_i(b) \lesssim R + \sum_j (M_j(R) - w_j(y)).
\end{align*}
When $0 < R \le 1$, take the normalized $L^\delta$ quasi-norm in $y$. Using the subadditivity of the $\delta$-th power and \eqref{eq:weak_harnack}, we obtain
\begin{align*}
M_i(R) - m_i(b) &\lesssim R + \sum_j \bigg( \frac{1}{|B_b|}\int_{B_b} (M_j(R) - w_j)^\delta\,\dd y \bigg)^{1/\delta} \lesssim R + \sum_j (M_j(R) - M_j(b)).
\end{align*}
Summing over $i$ and using $m_i(R) \le m_i(b)$ and $M_i(b) \le M_i(R)$, we obtain
\begin{align*}
O(b) \lesssim O(R) - O(b) + R, \qquad O(\theta R) \le c_1' O(R) + CR,
\end{align*}
where $0 < c_1' < 1$. Choose $0 < \alpha_0 < 1$ such that $c_1' < \theta^{\alpha_0}$. Iterating gives
\begin{align*}
O(\theta^k R) \le (c_1')^k O(R) + CR\sum_{\ell=0}^{k-1}(c_1')^{k-1-\ell}\theta^\ell 
\lesssim \theta^{k\alpha_0}(O(R) + R).
\end{align*}
For $0 < t \le R$, choose $k$ such that $\theta^{k+1}R < t \le \theta^k R$. By monotonicity, we obtain
\begin{align}\label{eq:hessian_oscillation}
O(t) \lesssim (t/R)^{\alpha_0}(O(R) + R).
\end{align}

Take $x,y \in B_{R/2}$ and $0 < l \coloneqq |x-y| < R/4$. Then
\begin{align*}
x,y \in B_{2l}(x) \subseteq B_{R/2}(x) \subseteq B_R.
\end{align*}
Taking $x$ as the ball center and $R/2$ as the initial radius, and setting $t = 2l$ \eqref{eq:hessian_oscillation}, the projections in \eqref{eq:finite_directions} generate the space of real symmetric matrices; hence
\begin{align*}
\|D^2\psi(x) - D^2\psi(y)\|_{\mathrm{op}} \lesssim \sum_j |w_j(x) - w_j(y)| 
\lesssim (l/R)^{\alpha_0}(\operatorname{osc}_{B_R} D^2\psi + R).
\end{align*}
When $l \ge R/4$, the desired estimate follows directly from the total oscillation. Denote
\begin{align*}
\operatorname{osc}_{B_R} D^2\psi \coloneqq \sup_{x,y \in B_R} \|D^2\psi(x) - D^2\psi(y)\|_{\mathrm{op}},
\end{align*}
then for every interior ball $B_R$ satisfying $0 < R \le 1$, we have
\begin{align}\label{eq:interior_estimate}
[D^2\psi]_{\alpha_0,B_{R/2}} \lesssim R^{-\alpha_0}\big( \operatorname{osc}_{B_R} D^2\psi + R \big).
\end{align}
The constants in the estimates depend only on the bounds for the given data and on the estimates in \eqref{eq:uniform_hessian}, and are independent of the third-order derivatives of the solution.

\subsubsection{Boundary Hessian estimates}\label{sssec:boundary_hessian}~~

\begin{lemma}\label{lem:boundary_slope}
Let $w$ in $B_1^+\coloneqq B_1\cap\{x_N>0\}$ be smooth up to the flat boundary portion and vanish on $x_N=0$.
Suppose that in the half-ball
\begin{align*}
|\nabla w|\le C_0,\qquad|L_0w|\le C_0.
\end{align*}
Then for some $\beta\in(0,1)$ and $C<\infty$, and all $x\in B_{1/2}^+$,
\begin{align}\label{eq:boundary_slope}
|w(x)-\partial_N w(0)x_N|\le C |x|^\beta x_N.
\end{align}
The normal slope $\partial_N w$ has a uniform $C^\beta$ bound on the flat disk $\{(x',0):|x'|\le1/2\}$. The constants depend only on $C_0,N,\lambda_0,\Lambda_0$.
\end{lemma}

\begin{proof}
For $0<R\le1$, let $M(R)$ and $m(R)$ be the supremum and infimum of $w/x_N$ on $B_R^+$.
Set $E(R) \coloneqq M(R) - m(R)$, and define
\begin{align*}
v_1(x) \coloneqq \frac{w(Rx)}{R} - m(R)x_N, \qquad v_2(x) \coloneqq M(R)x_N - \frac{w(Rx)}{R}.
\end{align*}
On $B_1^+$, we have
\begin{align*}
v_1, v_2 \ge 0, \qquad v_1 + v_2 = E(R)x_N, \qquad |A(Rx) : D^2v_i(x)| \le C_0 R.
\end{align*}
Let $p_0 \coloneqq e_N/4$ and $\rho_* \coloneqq \theta/8$, where $\theta$ is taken from \Lemref{lem:weak_harnack}. On $B_{\rho_*}(p_0)$, $x_N \ge 1/8$; hence
\begin{align*}
v_1^\delta + v_2^\delta \ge (v_1+v_2)^\delta \ge \bigg( \frac{E(R)}{8} \bigg)^\delta.
\end{align*}
For at least one $i \in \{1,2\}$, applying \eqref{eq:weak_harnack} on $B_{1/8}(p_0)$ yields
\begin{align*}
c E(R)
\le
\bigg( \frac{1}{|B_{\rho_*}|}\int_{B_{\rho_*}(p_0)} v_i^\delta\,\dd x \bigg)^{1/\delta}
\lesssim
\bigg( \inf_{B_{\rho_*}(p_0)} v_i + R \bigg).
\end{align*}
Therefore, on $B_{\rho_*}(p_0)$, we have
\begin{align*}
v_i \ge c_2 E(R) - C_2 R.
\end{align*}

Denote $m_* \coloneqq c_2 E(R) - C_2 R$, and first assume $m_* > 0$. For $|x'| < \rho_*/4$, let $p \coloneqq (x', 1/4)$. 
The region $\rho_*/2 \le |y-p| \le 1/4$ is contained in the closed upper unit half-ball. Its inner sphere is contained in $B_{\rho_*}(p_0)$, and its outer sphere is tangent to the flat boundary. Take $\ell$ from \eqref{eq:radial_supersolution}, and define
\begin{align*}
V_*(y) \coloneqq m_* \frac{|y-p|^{-\ell} - 4^\ell}{(\rho_*/2)^{-\ell} - 4^\ell} - C_4 R y_N(1-y_N).
\end{align*}
For the rescaled operator $L_0$, \eqref{eq:radial_supersolution} yields $L_0|y-p|^{-\ell} \ge 0$, and
\begin{align*}
L_0[-y_N(1-y_N)] = 2A_{NN}(Ry) \ge 2\lambda_0.
\end{align*}
Choose $C_4$ so that $2\lambda_0 C_4 \ge C_0$. Then
\begin{align*}
L_0 V_* \ge C_0 R \ge L_0 v_i.
\end{align*}
On the inner sphere, $V_* \le m_* \le v_i$, while on the outer sphere, $V_* \le 0 \le v_i$. By the comparison principle, $V_* \le v_i$ on the annular region. For $y = (x', t)$, where $0 < t < \rho_*/4$, we have $|y-p| = 1/4 - t$. Since
\begin{align*}
(1/4 - t)^{-\ell} - 4^\ell \ge \ell 4^{\ell+1} t,
\end{align*}
we obtain
\begin{align*}
v_i(y) &\ge m_* \frac{(1/4 - t)^{-\ell} - 4^\ell}{(\rho_*/2)^{-\ell} - 4^\ell} - C_4 R t(1-t) \ge (c_4 m_* - C_4 R)t.
\end{align*}
Here
\begin{align*}
c_4 \coloneqq \frac{\ell 4^{\ell+1}}{(\rho_*/2)^{-\ell} - 4^\ell}.
\end{align*}
Let $c_3 \coloneqq \min\{c_2 c_4, 1/2\}$ and $C_3 \coloneqq C_2 c_4 + C_4$. Then for $x \in B_{\rho_*/4}^+$, we have
\begin{align*}
v_i(x) \ge (c_3 E(R) - C_3 R)x_N.
\end{align*}
When $m_* \le 0$, the same estimate follows from $v_i \ge 0$.

If $i = 1$, then
\begin{align*}
m(\rho_* R/4) \ge m(R) + c_3 E(R) - C_3 R.
\end{align*}
If $i = 2$, then
\begin{align*}
M(\rho_* R/4) \le M(R) - c_3 E(R) + C_3 R.
\end{align*}
In either case,
\begin{align*}
E(\rho_* R/4) \le (1 - c_3)E(R) + C_3 R.
\end{align*}
The gradient bound and the zero trace condition give $E(1) \le 2C_0$. Choose $0 < \beta < 1$ such that $1 - c_3 < (\rho_*/4)^\beta$.
Iterating as in \eqref{eq:hessian_oscillation} yields $E(R) \le CR^\beta$. Since $w(te_N)/t \to \partial_N w(0)$ as $t \to 0^+$, for $x \in B_R^+$ we obtain
\begin{align*}
\bigg| \frac{w(x)}{x_N} - \partial_N w(0) \bigg| \le E(R) \le CR^\beta.
\end{align*}
Taking $R = 2|x|$ gives \eqref{eq:boundary_slope}.

For two relatively close points $p, \widetilde p$ on the flat disk, let $l \coloneqq |p-\widetilde p|$ and $x \coloneqq p + l e_N$.
Applying \eqref{eq:boundary_slope} at both points on half-balls of radius $1/2$ gives
\begin{align*}
|\partial_N w(p)-\partial_N w(\widetilde p)|\lesssim\bigl(|x-p|^\beta+|x-\widetilde p|^\beta\bigr)\lesssim l^\beta.
\end{align*}
For separated pairs use $|\nabla w|\le C_0$.\qedhere
\end{proof}

Use the boundary charts $x=\Psi(y)$ of Subsubsection~\ref{sssec:continuity_method}. The uniform chart bounds follow from the finite covering and \eqref{eqdf:inverse_chart}. Set $v\coloneqq u_t\circ\Psi$. By \eqref{eq:uniform_hessian}, $v$ has a uniform $C^2$ bound.
For $i < N$, \eqref{eq:differentiated_equation} gives
\begin{align*}
|(EAE^{\mathsf T}) : D^2 v_i| 
\le |\partial_i(f_0 \circ \Psi)| + |A : \mathcal R_i| + \sum_{\ell=1}^N |A : C_\ell|\,|\partial_\ell v_i| 
\le C.
\end{align*}
The remainder $\mathcal R_i$ involves derivatives of $v$ of order at most $2$, and derivatives of the coordinate charts and background functions of order at most $3$. By \eqref{eq:uniform_hessian}, $EAE^{\mathsf T}$ is uniformly elliptic. Since $v_i = 0$ on the flat boundary and $\|Dv_i\|_\infty \le C$, \Lemref{lem:boundary_slope} applies after rescaling. On the portion of the flat boundary where $|p| \le 1/2$, the $C^\beta$ norms of the normal slopes $A_i(p) \coloneqq \partial_N v_i(p)$ are uniformly bounded. For each such $p$, in a fixed-size neighborhood of $p$, we have
\begin{align}\label{eq:tangential_expansion}
|v_i(y) - A_i(p)y_N| \lesssim |y - p|^\beta y_N.
\end{align}

For $|y'| \le 1/2$ and sufficiently small $l \coloneqq y_N > 0$, take $p \coloneqq (y', 0)$. The distance from the point $\Psi(y)$ to the lateral wall is comparable to $l$. There exists a uniform constant $0 < c < 1$ such that $\Psi(B_{cl}(y))$ is contained in the ball with the same center and half the radius of some interior ball whose radius is comparable to $l$. By \eqref{eq:interior_estimate}, \eqref{eq:uniform_hessian}, and the chain rule, we obtain
\begin{align*}
[Dv_i]_{\alpha_0, B_{cl}(y)} \lesssim l^{-\alpha_0}.
\end{align*}
For $0 < s < cl$ and $1 \le j \le N$, take the same $p$ and apply \eqref{eq:tangential_expansion} at $y$ and $y + se_j$, respectively. Since $|y + se_j - p| \le (1+c)l$, the fundamental theorem of calculus yields
\begin{align*}
|\partial_j v_i(y) - A_i(p)(e_N \cdot e_j)|
&\le \left| \frac{v_i(y + se_j) - v_i(y)}{s} - A_i(p)(e_N \cdot e_j) \right| \\
&\quad + \int_0^1 |\partial_j v_i(y + \theta se_j) - \partial_j v_i(y)|\,\dd\theta \\
&\lesssim \left( \frac{l^{1+\beta}}{s} + \frac{s^{\alpha_0}}{l^{\alpha_0}} \right).
\end{align*}
Take $s_* \coloneqq (c/2)l^{1+\beta/(1+\alpha_0)}$ and $\nu \coloneqq \beta\alpha_0/(1+\alpha_0)$. Summing over $j$ yields
\begin{align}\label{eq:gradient_difference}
|Dv_i(y) - A_i(p)e_N| \lesssim \left( \frac{l^{1+\beta}}{s_*} + \frac{s_*^{\alpha_0}}{l^{\alpha_0}} \right)  
\lesssim l^\nu.
\end{align}
Since $v_i=0$ on the flat wall for $i<N$, we have $Dv_i(p)=A_i(p)e_N$. Thus \eqref{eq:gradient_difference} controls every entry of $D^2v(y)-D^2v(p)$ except the $NN$ entry.

For $y,\widetilde y$ in the same closed chart, write $\mathcal M_y\coloneqq\mathcal M(y,Dv(y),D^2v(y))$ and define
\begin{align*}
\overline A\coloneqq\int_0^1 A((1-\theta)\mathcal M_y+\theta\mathcal M_{\widetilde y})\,\dd\theta.
\end{align*}
By \eqref{eq:uniform_hessian} and linearity of $\Hess$, $\lambda_0 I\le\overline A\le\Lambda_0 I$.
Integrating the derivative of $F$ along the line segment and using \eqref{eq:flattened_equation}, we obtain
\begin{align*}
f_0(\Psi(y)) - f_0(\Psi(\widetilde y)) &= \overline A : \bigl( \mathcal M_y - \mathcal M_{\widetilde y} \bigr) = \bigl( E(y)\overline A E(y)^{\mathsf T} \bigr) : \bigl( D^2v(y) - D^2v(\widetilde y) \bigr) + O(|y-\widetilde y|).
\end{align*}
The last equality follows from the smoothness of the coefficients in \eqref{eq:flattened_equation}, the Lipschitz estimate for $Dv$, and the uniform boundedness of $D^2v$ in \eqref{eq:uniform_hessian}. Since $f_0 \circ \Psi$ is a Lipschitz function and $(E(y)\overline A E(y)^{\mathsf T})_{NN}$ has a positive constant lower bound, we have
\begin{align*}
|v_{NN}(y) - v_{NN}(\widetilde y)|
\lesssim \Biggl(|y-\widetilde y| + \sum_{(i,j)\ne(N,N)} |v_{ij}(y) - v_{ij}(\widetilde y)|\Biggr).
\end{align*}
For $y,\widetilde y$ on the flat boundary, $Dv_i = A_i e_N$ when $i < N$. Therefore, from the $C^\beta$ estimate for $A_i$, we obtain $[D^2v]_{\beta,\mathrm{wall}} \le C$. Taking $\widetilde y = p$ and applying \eqref{eq:gradient_difference} to all components except the $NN$-component yields
\begin{align}\label{eq:local_hessian_trace}
\|D^2v(y) - D^2v(p)\|_{\op} \lesssim l^\nu.
\end{align}

\noindent\textbf{Global patching.} Two sufficiently close points on the lateral boundary lie in the same central disk. Using \eqref{eq:local_hessian_trace}, the $C^\beta$ estimate on the flat boundary, and the chain rule, one obtains boundary-trace estimates in each such coordinate chart. For points farther apart, use \eqref{eq:uniform_hessian}. Hence,
\begin{align*}
[D^2\psi]_{\beta,\partial\wt\Om_z} \le C.
\end{align*}
For a point $x = \Psi(y)$ near the lateral boundary, let $\delta_x \coloneqq \dist(x,\partial\wt\Om_z)$, and choose a boundary point $p_x$ nearest to $x$. From the uniform estimates for the coordinate charts and their inverse maps, we obtain $l \eqsim \delta_x$ and $|\Psi(p) - p_x| \le C\delta_x$. By \eqref{eq:local_hessian_trace} and the expression for $\mathcal M$, we have
\begin{align*}
\|D^2\psi(x) - D^2\psi(\Psi(p))\|_{\op}
= \|\mathcal M_y - \mathcal M_p\|_{\op} 
\lesssim (l^\nu + l).
\end{align*}
Using the $C^\beta$ estimate for the boundary trace gives
\begin{align}\label{eq:boundary_trace}
\|D^2\psi(x) - D^2\psi(p_x)\|_{\op}
\lesssim \bigl( l^\nu + l + |\Psi(p) - p_x|^\beta \bigr) 
\lesssim \delta_x^\nu.
\end{align}

Let $l \coloneqq |x-y| > 0$ be sufficiently small, and assume $\delta_x \le \delta_y$. If $l < \delta_x/4$, then from $\nu < \alpha_0$ we obtain
\begin{align*}
\|D^2\psi(x) - D^2\psi(y)\|_{\op}
\lesssim l^{\alpha_0}\delta_x^{\nu-\alpha_0} \lesssim l^\nu.
\end{align*}
If $l \ge \delta_x/4$, then $\delta_x \le 4l$, $\delta_y \le 5l$, and $|p_x-p_y| \le 10l$. By \eqref{eq:boundary_trace} and the $C^\beta$ estimate on the lateral boundary, we obtain
\begin{align*}
\|D^2\psi(x) - D^2\psi(y)\|_{\op}
\lesssim \bigl( \delta_x^\nu + |p_x-p_y|^\beta + \delta_y^\nu \bigr) \lesssim l^\nu.
\end{align*}
For points away from the lateral boundary, apply \eqref{eq:interior_estimate} at a fixed radius. For points farther apart, use \eqref{eq:uniform_hessian}. These estimates obtained in the flat coordinate charts transfer to the quotient space. Since $u_t = \psi - B_0$ and $B_0$ is smooth, taking $\alpha = \nu$ yields \eqref{eq:holder_estimate}.

\subsubsection{Closedness and parameter dependence}\label{sssec:closedness_smoothness}~~

Fix $z$, and take $t_j \in I_z$ such that $t_j \to t_\infty \in [0,1]$. By \eqref{eq:holder_estimate} and compactness, choose a subsequence such that
\begin{align*}
\|u_{t_j} - u\|_{C^2(\overline{\wt\Om_z})} \to 0, \qquad
[D^2 u]_{\alpha,\overline{\wt\Om_z}} \le \liminf_{j \to \infty} [D^2 u_{t_j}]_{\alpha,\overline{\wt\Om_z}} \le C.
\end{align*}
Taking differences of any two points and letting $j \to \infty$ yields the above seminorm estimate. By \eqref{eq:dirichlet_problem} and \eqref{eq:uniform_hessian},
\begin{align*}
\det D_u = g_{t_\infty}, \qquad u|_{\partial\wt\Om_z} = 0, \qquad D_u \ge cI.
\end{align*}

By the regularity argument using \eqref{eq:difference_quotient} and \eqref{eq:differentiated_equation}, $u$ is smooth up to the lateral boundary. Hence $I_z$ is relatively closed in $[0,1]$. Since $0 \in I_z$ and $I_z$ is relatively open in $[0,1]$, we have $I_z = [0,1]$.

To prove that the solution depends smoothly on the parameter, take the fixed domain
\begin{align*}
\Om_* \coloneqq \Torus \times U \times (\R/\ZZ)^n
\end{align*}
and the map
\begin{align*}
\Psi_z(X,W,Q,\eta) \coloneqq (X,\chi_\tau(W,Q),\eta).
\end{align*}
Fix $f,h,K$ and the spatial coordinate frame. Let $v_{z,t} \coloneqq u_{z,t} \circ \Psi_z$; then
\begin{align*}
\F_z(t,v_{z,t}) = 0,
\end{align*}
where
\begin{align*}
\F_z(t,v) \coloneqq \bigl[\log\det H(B_0 + v \circ \Psi_z^{-1}) - \log g_t\bigr] \circ \Psi_z.
\end{align*}
Denote
\begin{align*}
E_z \coloneqq (D\Psi_z)^{-1}, \qquad C_{\ell,z} \coloneqq (D_x^2(\Psi_z^{-1})_\ell) \circ \Psi_z, \qquad B_z \coloneqq (D_x^2 B_0) \circ \Psi_z.
\end{align*}
By the chain rule in \eqref{eq:flattened_equation}, we obtain
\begin{align*}
\F_z(t,v) &= \log\det\Hess\left(E_z^{\mathsf T} D^2 v E_z + \sum_{\ell=1}^N \partial_\ell v\,C_{\ell,z} + B_z\right) - \log(g_t \circ \Psi_z).
\end{align*}
All derivatives of $v$ are taken on $\Om_*$. By \eqref{eqdf:inverse_chart} and \eqref{eqdf:path_densities}, in every $C^{j,\alpha}$ norm, the coefficients and density depend smoothly on $(z,t)$. Since $C^{j,\alpha}$ is a Banach algebra and $\log\det$ is smooth on the cone of positive definite matrices, for every integer $j \ge 0$ the map
\begin{align*}
(z,t,v) \longmapsto \F_z(t,v) \in C^{j,\alpha}(\overline{\Om_*})
\end{align*}
is smooth on the open set consisting of $v \in C_0^{j+2,\alpha}(\overline{\Om_*})$ and the parameters. This open set is determined by the positive definiteness of the quaternionic Hessian matrix and the positivity of the density. By \eqref{eqdf:linearization}, we have
\begin{align*}
D_v\F_z(t,v_{z,t})w = \bigl[L(w \circ \Psi_z^{-1})\bigr] \circ \Psi_z.
\end{align*}
Conjugating the operator in \eqref{eq:dirichlet_isomorphism} by means of $\Psi_z$ yields the isomorphism
\begin{align*}
D_v\F_z(t,v_{z,t}) : C_0^{j+2,\alpha}(\overline{\Om_*}) \xrightarrow{\;\sim\;} C^{j,\alpha}(\overline{\Om_*}).
\end{align*}
By the implicit function theorem, one obtains a local $C^\infty$ map
\begin{align*}
(z,t) \longmapsto v_{z,t} \in C_0^{j+2,\alpha}(\overline{\Om_*}).
\end{align*}
At $t=0,1$, positivity of $g_t\circ\Psi_z$ persists on an open parameter neighbourhood by compactness of $\overline{\Om_*}$. The case $j=0$ gives a local admissible branch there after shrinking the neighbourhood. The regularity argument using \eqref{eq:difference_quotient} and \eqref{eq:differentiated_equation} makes each solution on the branch smooth up to the wall. Applying the implicit function theorem at each such solution for arbitrary $j$ and using comparison identifies the local branches with this same solution map. For each integer $m\ge0$, take $j+2\ge m$. Continuity of spatial derivative evaluation through order $m$ then gives joint $C^m$ regularity up to the wall.

Translation invariance in the added slots gives a smooth three-slot solution with \eqref{eq:holder_estimate} and the asserted parameter regularity. Comparison gives uniqueness. This proves \Thmref{thm:periodic_dirichlet}.\hfill$\square$

\medskip
\noindent{\bf Funding } Not applicable.
\medskip

\noindent{\bf Data Availability} This manuscript has no associated data.

\medskip
\noindent{\bf\Large Declarations}

\medskip
\noindent\textbf{Conflicts of Interest}\space The authors declare no conflicts of interest.

\medskip
\noindent{\bf AI disclosure} During the preparation of this manuscript, the authors used ChatGPT and Codex to discuss possible proof strategies, assist in drafting and checking parts of the mathematical arguments, organize references, and improve the clarity and readability of the exposition. All mathematical statements and proofs in the final manuscript were written, reviewed, and verified by the authors, who take full responsibility for the content of this manuscript.

\raggedbottom

\end{document}